\documentclass[11pt,a4paper,reqno]{amsart}
\usepackage[T1]{fontenc}
\usepackage{amsmath,amssymb,mathtools,booktabs,multirow,array}
\usepackage{newtxtext,newtxmath}
\usepackage[margin=28mm,top=26mm,bottom=26mm,headsep=13pt]{geometry}
\usepackage{microtype}
\usepackage{xcolor}
\definecolor{ink}{rgb}{0.09,0.22,0.36}
\usepackage[colorlinks=true,linkcolor=ink,citecolor=ink,urlcolor=ink,
  pdftitle={Finite-horizon win probabilities in Litt's game},pdfauthor={Vaios Laschos}]{hyperref}
\newtheorem{theorem}{Theorem}
\newtheorem{lemma}[theorem]{Lemma}
\newtheorem{proposition}[theorem]{Proposition}
\newtheorem{corollary}[theorem]{Corollary}
\theoremstyle{definition}
\newtheorem{example}[theorem]{Example}
\newtheorem{remark}[theorem]{Remark}
\usepackage{tikz}
\definecolor{al}{rgb}{0.85,0.42,0.27}
\definecolor{bo}{rgb}{0.18,0.56,0.69}
\newcommand{\repourl}{https://github.com/artnoage/litts-game-lean}
\newcommand{\filmurl}{https://youtu.be/QDGarA5hXto}
\newcommand{\cpi}{\uppi}
\newcommand{\Cor}{\operatorname{Cor}}
\newcommand{\wt}{\operatorname{wt}}
\newcommand{\PP}{\mathbb P}
\newcommand{\EE}{\mathbb E}
\newcommand{\pos}{\succ 0}
\newcommand{\nn}{\succeq 0}
\newcommand{\coef}[1]{[z^{#1}]}
\newcommand{\bits}[1]{\mathtt{#1}}
\newcommand{\aim}[1]{\par\smallskip\noindent\emph{#1}\enspace}
\numberwithin{equation}{section}
\allowdisplaybreaks[1]
\title[Finite-horizon win probabilities in Litt's game]{Finite-horizon win probabilities in Litt's game}
\author{Vaios Laschos}
\address{Kausable}
\date{}
\begin{document}
\subjclass[2020]{Primary 60C05; Secondary 05A15, 68R15}
\keywords{Litt's game, pattern occurrences, autocorrelation, overlapping words, necklaces, generating functions}
\begin{abstract}
Two players count overlapping occurrences of their respective words in the same random string. The words have equal length and the letters are independent and uniform on a finite alphabet. We prove that the word with smaller autocorrelation is strictly more likely to win at every string length from an explicit $n_0$ onwards, and that the two are equally likely to win before it. At length $n_0$ the winning counts differ by exactly one string. For unequal autocorrelations each player's chance of a strict win stays below one half. This proves Conjecture~2 of Basdevant, H\'enard, Maurel-Segala and Singh for fair coins and extends it to every finite uniform alphabet. The proof factors the generating functions of the lead and of the distance from one half, and shows that no factor has a negative coefficient. It treats all alphabets and word lengths at once, and its main tool writes the common denominator as a product over necklaces that contain neither word. For independent letters with an arbitrary positive law on a finite alphabet, and distinct words of the same length $\ell\ge2$ and equal probability, we prove that both win probabilities stay below one half at every string length; this proof is partly computer-assisted. In the same setting the lead can change hands several times, but at most $(100\ell)^{150}+\ell-1$ times for words of length $\ell$. As long as the lead has not changed hands, the player who wins less often wins by more, in the sense of the convex order. If the weighted self-overlaps differ, we determine the behavior for long strings for every such law. The main theorem has been formalized in Lean.
\end{abstract}
\maketitle

\section{The game and the results}\label{sec:intro}
Toss a fair coin $100$ times. Alice scores a point every time $\mathrm{HH}$ appears, Bob every time $\mathrm{HT}$ appears. Occurrences may overlap, so $\mathrm{HHH}$ gives Alice two points. Whoever has more points wins. Litt \cite{Litt} asked who is more likely to win.

Each pattern appears at any given pair of consecutive tosses with probability $1/4$, so both players expect $24.75$ points. Nevertheless Bob wins with probability $0.4858\ldots$ and Alice with probability $0.4576\ldots$. Three tosses already show the reason.
\begin{center}
\begin{tabular}{lcccccccc}
\toprule
string & HHH & HHT & HTH & HTT & THH & THT & TTH & TTT\\
\midrule
Alice ($\mathrm{HH}$) & 2 & 1 & 0 & 0 & 1 & 0 & 0 & 0\\
Bob ($\mathrm{HT}$) & 0 & 1 & 1 & 1 & 0 & 1 & 0 & 0\\
\bottomrule
\end{tabular}
\end{center}
Each player collects four points in total. Two of Alice's points fall on the same string $\mathrm{HHH}$, and a win by two counts no more than a win by one. So Alice wins on two strings and Bob on three. Alice's pattern overlaps itself and her points arrive in clumps. Bob's points are spread out in time. \emph{Both players have the same average score, and the one whose points are more spread out in time wins more often.} This paper turns the sentence into a theorem for all pairs of words of equal length.

\subsection{The main theorem}
Alice and Bob choose distinct words $A,B$ of length $\ell$ over an alphabet of $q\ge2$ letters. They read the same string of $n$ independent uniform letters. Each scores a point for every occurrence of their word, including overlaps. Write $N_A,N_B$ for their scores and
\[
 p_A(n)=\PP(N_A>N_B),\qquad p_B(n)=\PP(N_B>N_A).
\]
Self-overlaps are measured by borders. For a word $X$ let $\Cor(X)$ be the set of all $k\in\{1,\dots,\ell\}$ for which the prefix and the suffix of $X$ of length $k$ coincide, and put
\[
 [X\mid X]_q=\sum_{k\in\Cor(X)}q^k .
\]
This is the \emph{autocorrelation} of $X$. The largest border that one word has and the other lacks decides which autocorrelation is larger.

\begin{theorem}\label{thm:main}
Suppose $[A\mid A]_q>[B\mid B]_q$ and let $n_0=2\ell-\max\bigl(\Cor(A)\mathbin\triangle\Cor(B)\bigr)$. For $0\le n<n_0$ one has $p_A(n)=p_B(n)<1/2$. For every $n\ge n_0$,
\[
 p_A(n)<p_B(n)<\tfrac12<\PP(N_A\ge N_B).
\]
Moreover $p_B(n_0)-p_A(n_0)=q^{-n_0}$. If the autocorrelations are equal, then $p_A(n)=p_B(n)$ for every $n$.
\end{theorem}

The word with the larger autocorrelation is the underdog. The game is exactly even until a string can hold two occurrences of a word at the first shift where the two words behave differently. At that length $n_0$ Bob is ahead by one string. From then on he stays ahead, and still his chance never reaches one half. For $\mathrm{HH}$ against $\mathrm{HT}$ we get $n_0=4-1=3$, as in the table. The lead does not simply build up, and neither do the win probabilities. For $\bits{010}$ against $\bits{011}$ Bob's probability drops from $51/128$ at seven tosses to $50/128$ at eight. These two pairs, $\mathrm{HH}$ against $\mathrm{HT}$ and $\bits{010}$ against $\bits{011}$, accompany us through the paper.

\subsection{The idea of the proof}\label{sec:idea-short}
We count, for every length $n$ at once, the strings on which Bob wins minus those on which Alice wins, and collect these numbers in a power series. The difference of the two players' self-overlaps appears in it as one factor, and Bob's lead becomes $z^{n_0}$ times a product of a few series. If two series have no negative coefficients, neither has their product. So the proof consists in showing that, after a rearrangement, no factor has a negative coefficient, and the same is done for the distance of Bob's chance from one half. The polynomial $D$ recurs in both identities, and it has a simple meaning: $1/D$ counts collections of \emph{necklaces}, words written around a circle, in which neither player's word occurs. Most signs follow from this meaning. The remaining ones follow from a comparison, at a single point, with two words that never overlap.

\subsection{What was known}
For $\mathrm{HH}$ against $\mathrm{HT}$, Ramesh \cite{Ramesh} related the score difference to a delayed simple random walk, which yields both strict bounds from the third toss onwards \cite[pp.~978--979 and \S3]{BHMS}. Ekhad and Zeilberger \cite{EZ} developed symbolic methods for win probabilities. Segert \cite{Segert} proved the ordering for every $n\ge3$ and found its asymptotic size. Levin \cite{Levin} proved the ordering for every $n\ge3$ by recursions. Grimmett \cite{Grimmett} obtained ordering and asymptotics by reversal, coupling and renewal.

For binary words with equal autocorrelations, Basdevant, H\'enard, Maurel-Segala and Singh \cite[Theorem~1]{BHMS} proved that $(N_A,N_B)$ is exchangeable. Their argument extends to any finite uniform alphabet \cite[Remark~1.2]{JNS}. For unequal autocorrelations, the expansions of Janson, Nica and Segert \cite[Theorem~1.1]{JNS} imply both strict bounds for all sufficiently large $n$. Chi \cite{Chi} derives binary asymptotics by analyzing successive hits.

Theorem~\ref{thm:main} settles the finite-horizon conjecture \cite[Conjecture~2]{BHMS}, including the cutoff $n_0$. Geoffrey R.~Grimmett and Hugo Grimmett \cite[Theorems~2.2 and~2.3]{GG} independently proved the fair-coin case for words of length at least two. Both proofs use generating functions and counts of circular strings.

The same cutoff occurs in the comparison of the numbers of strings that avoid $A$ and that avoid $B$ \cite{CCM,Mansson}. There only the events $N_A=0$ and $N_B=0$ matter. Here both players may score.

\subsection{Letters of unequal probability}
The identities behind the proof hold for any letter law, provided $\PP(A)=\PP(B)$.
\begin{itemize}
\item \emph{The first difference.} The first length at which the two win probabilities differ, and the size of the difference, are determined for every law (Proposition~\ref{prop:first}).
\item \emph{Below one half.} Under every letter law and for words of length $\ell\ge2$, both win probabilities stay below $\frac12$ at every length (Theorem~\ref{thm:alllaws}). Section~\ref{sec:laws} outlines the argument. Appendix~\ref{gl:proof} gives the proof, including the computer-assisted steps.
\item \emph{Winning by a margin.} Bob wins more often, but Alice wins by more: if Bob has never been behind up to a given length, her winning margin at that length, counted as zero on a loss or a tie, is a mean-preserving spread of his (Theorem~\ref{thm:convex}).
\item \emph{Long strings.} If the weighted self-overlaps differ, we find the leading asymptotics for every letter law (Theorem~\ref{thm:long}).
\item \emph{Changes of the lead.} For a biased coin the advantage can change hands from one toss to the next. It can also change hands several times: for two words of length twelve and a suitable bias it changes hands exactly six times. The number of changes is bounded in terms of $\ell$ alone, but no bound holds for all $\ell$ at once (Section~\ref{sec:changes}).
\end{itemize}

\subsection{Proof, formalization and film}
One argument proves Theorem~\ref{thm:main} for all alphabets and lengths at once (Sections~\ref{sec:plan}--\ref{sec:short}). Theorem~\ref{thm:main} has been formalized in Lean~4; Section~\ref{sec:formal} states exactly what is formalized. The Lean source and the verification scripts for Appendix~\ref{gl:proof} are available at \url{\repourl}. A film that presents the proof in layers is at \url{\filmurl}.

\section{The proof in four layers}\label{sec:plan}
This section contains no proofs, and nothing in it is used later. It describes the proof of Theorem~\ref{thm:main} in four layers. Each layer opens up the one before it, and each names the section where the details are.

\subsection*{Layer 1: power series}
Count the strings of length $n$ on which Bob wins, subtract those on which Alice wins, and let the result be the coefficient of $z^n$ in a power series $W_B-W_A$. Power series suit strings, because writing one string after another adds the lengths and multiplies the counts. We use one elementary fact: \emph{if two power series have no negative coefficients, neither has their product.} Section~\ref{sec:renewal} reads the string from hit to hit, where a hit is a completed occurrence of either word, and finds
\[
 W_B-W_A=z^{\ell}\,\frac{a-b}{D}\,\frac RD\,K_0H .
\]
Here $a$ and $b$ are polynomials that list the self-overlaps of $A$ and $B$, the polynomials $R$ and $D$ also involve the overlaps between the two words, and $K_0H$ has nonnegative coefficients because it counts something. The question which word overlaps itself more sits in the single factor $a-b$. If $a=b$, the lead vanishes. Otherwise its first term gives $n_0$ and the lead of one string. A second identity of the same kind describes $1-2p_B(n)$, twice the distance of Bob's chance from one half.

\subsection*{Layer 2: four signs}
From here on assume $a\ne b$, with $A$ first as in Theorem~\ref{thm:main}. Dividing by $D$ may produce negative coefficients. We rearrange the two identities so that each denominator is $D$ times a factor whose reciprocal visibly has no negative coefficient (Section~\ref{sec:signs}). Then the following four statements suffice. Here $w=(a-b)/z^{n_0-\ell}$, the series $Q$ and $T$ are denominators of the margin, and $F$ is its main term; see \eqref{eq:lead2} and \eqref{eq:margin2} for the precise forms.
\begin{center}
\renewcommand{\arraystretch}{1.15}
\begin{tabular}{@{}lll@{}}
\toprule
statement & what it gives & where\\
\midrule
$J/Q$ has no negative coefficient & a term in the margin is $\ge0$ & Section~\ref{sec:circle}\\
$w/D$ has no negative coefficient & Bob's lead & Section~\ref{sec:lead}\\
$R/T$ has positive coefficients & strictness of the lead; the margin & Sections~\ref{sec:radius}--\ref{sec:short}\\
$F$ has positive coefficients & the margin & Sections~\ref{sec:radius}--\ref{sec:short}\\
\bottomrule
\end{tabular}
\end{center}
Section~\ref{sec:circle} also shows that $J/T$ has no negative coefficient. This auxiliary bound reduces the last two statements to simpler ones.

\subsection*{Layer 3: necklaces}
For uniform letters $1/D$ is the generating function of multisets of primitive necklaces in which neither word occurs (Section~\ref{sec:circle}). In particular $1/D$ has no negative coefficient. When $a\ne b$, at most one word is constant, so some letter $x$ has $x^\ell$ different from both words. Removing the one-bead necklace $x$ from the product shows that $(1-z)/D$ has no negative coefficient either. The first statement follows from this with one identity. For the lead we compare the number $N_k$ of avoiding indexed circles of length $k$, words read cyclically with rotations counted separately, with $\lambda^k$ for a suitable $\lambda\le2$. Each self-overlap of Bob that Alice lacks costs a factor $\lambda^{-1}$ per letter of delay, and a count of indexed circles shows that the budget is never exceeded (Section~\ref{sec:lead}).

\subsection*{Layer 4: one radius}
For the margin we compare $C_0$ with $GD_2$, where $D_2=1-qz+2z^\ell$ is the value of $C_0$ for two words that never overlap. If $D_2(r)\le0$ for some $r>0$, a single condition on partial sums at the radius $r$ suffices, and a test with four numbers, the values of the overlap polynomials at $r$, implies it (Section~\ref{sec:radius}). Overlaps exclude each other: two words that run into each other quickly in both directions must be periodic, and then few other overlaps are possible. This makes the test pass for all nonconstant words except short binary ones and one class of length five, which is checked directly (Section~\ref{sec:test}). Constant words have a direct proof (Section~\ref{sec:constant}). The short binary pairs fall into eleven classes with explicit quotients, plus one exceptional pair (Section~\ref{sec:short}).

\smallskip
The two running examples take the easy paths. For $\mathrm{HH}$ against $\mathrm{HT}$ Alice's word is constant. The pair $\bits{010}$ against $\bits{011}$ is short, and we also play it with three letters, where it passes the test at one point.

\section{Two identities}\label{sec:renewal}
This section turns the game into algebra. We read a string from one completed occurrence of a word to the next, sort the strings by the score, and obtain two identities: one for Bob's lead and one for the distance of his chance from one half. They hold for every letter law. Everything after this section is about the signs of the coefficients of the factors that appear in them.

In this section the letters are independent with any common law $(p_x)$ on a finite alphabet, $p_x>0$. Write $\PP(X)$ for the product of the probabilities of the letters of $X$. Let $A\ne B$ have length $\ell$ and $\PP(A)=\PP(B)=\pi$. Then both expected scores are $\pi\max(0,n-\ell+1)$.

Fix $\gamma>0$, and give a letter $x$ the weight $\gamma p_x$ and a string $X$ the weight $\wt(X)=\gamma^{|X|}\PP(X)$. For $\gamma=1$ weights are probabilities. For uniform letters and $\gamma=q$ they count strings. The total weight at length $n$ is $\gamma^n$. All power series are formal. We write $f\nn$ if no coefficient of $f$ is negative and $f\pos$ if every coefficient is positive, and $f\succeq g$, $f\succ g$ if $f-g\nn$, $f-g\pos$.

\subsection{Overlaps}
For $X,Y\in\{A,B\}$ and $1\le j<\ell$ we say that $Y$ follows $X$ at shift $j$ if the suffix of $X$ of length $\ell-j$ equals the prefix of $Y$ of that length. Then $Y$ can be completed $j$ letters after $X$, by appending the last $j$ letters $Y'$ of $Y$. Let $o_{XY}$ be the sum of the terms $\wt(Y')z^j$ over all such shifts, and put
\[
 a=o_{AA},\qquad b=o_{BB},\qquad u=o_{AB},\qquad v=o_{BA}.
\]
These are weighted versions of the correlation polynomials of Guibas and Odlyzko \cite{GO}. The following combinations occur throughout. We list them here for reference. Their roles appear below: $E$ enters the common denominator, $P$ the repetition of Alice's word, $R$ the fluctuation of the score, and $G$ and $J$ the margin.
\begin{align*}
 L&=1-\gamma z,& S&=\pi(\gamma z)^\ell,& R&=1+a+b-u-v,\\
 J&=1-a+b,& P&=a+ab-uv,& E&=1+a+b+ab-uv,\\
 &&&&G&=1+a+b+2ab-2uv=J+2P.
\end{align*}
When $a\ne b$ we write $a-b=cz^s+O(z^{s+1})$ with $c\ne0$. Thus $s$ is the first shift at which the self-overlaps differ. For uniform letters in the order of Theorem~\ref{thm:main}, $n_0=\ell+s$ and $c=(\gamma/q)^s>0$.

We follow two examples with a fair coin and $\gamma=2$, so that every overlap has weight one. For $\mathrm{HH}$ against $\mathrm{HT}$, either word can be completed one toss after $\mathrm{HH}$, and neither can overlap the end of $\mathrm{HT}$. So $a=u=z$ and $b=v=0$. The second pair is $A=\bits{010}$ against $B=\bits{011}$. Both words can follow $A$ at shift two, as the picture shows, and $B$ ends in $\bits1$, where neither word begins.
\[
\begin{array}{r|ccccc}
 A&\bits0&\bits1&\bits0\\
 A&&&\bits0&\bits1&\bits0
\end{array}
\qquad\qquad
\begin{array}{r|ccccc}
 A&\bits0&\bits1&\bits0\\
 B&&&\bits0&\bits1&\bits1
\end{array}
\]
So $a=u=z^2$ and $b=v=0$. In both examples $R=1$ and $P=a$.

\subsection{From hit to hit}
The overlap polynomials say where the next occurrence \emph{can} be. We now find where the next occurrence \emph{is}, which is what the score needs.
We decompose a string at its hits (compare \cite[\S\S3--4]{Chi}). Suppose the string read so far ends in $X$. Let $F_{XY}$ be the series, by length and weight, of the continuations up to the next hit of either word, where this next hit is $Y$. Put
\[
 U=F_{AA},\qquad V=F_{BB},\qquad Z=F_{AB}F_{BA}.
\]
Let $\mathbf F=(F_{XY})$ be the matrix of these series. They are not obvious, because the next hit must come before all others. The series of \emph{all} later hits is easy. At a shift $j<\ell$ the continuation is an overlap. At a shift $j\ge\ell$ the last $\ell$ letters are prescribed and the ones before are free, which gives the weight $\gamma^{j-\ell}\wt(Y)=\pi\gamma^j$. With the hit at shift zero included, the matrix of these series is
\[
 \mathcal R=\begin{pmatrix}1+a&u\\v&1+b\end{pmatrix}
          +\frac S L\begin{pmatrix}1&1\\1&1\end{pmatrix}.
\]
A continuation up to some later hit is either empty or passes a first hit. The piece up to that first hit is counted by $\mathbf F$, and the rest is again a continuation up to a later hit. So $\mathcal R=I+\mathbf F\mathcal R$. As $\mathcal R$ has constant term $I$, it is invertible, and $\mathbf F=I-\mathcal R^{-1}$. The common denominator is
\begin{equation}\label{eq:D}
 D=L\det\mathcal R=LE+S(1+R),
\end{equation}
and inverting the $2\times2$ matrix gives
\begin{align}
 D(1-U)&=L(1+b)+S,&D(1-V)&=L(1+a)+S,\label{eq:first}\\
 DF_{AB}&=Lu+S,& DF_{BA}&=Lv+S,\label{eq:cross}\\
 DU&=LP+SR,&D(U-V)&=L(a-b).\label{eq:du}
\end{align}
The last formula is where the self-overlaps enter. For $\mathrm{HH}$ against $\mathrm{HT}$ we have $a=u=z$ and $b=v=0$. This gives $D=1-z$, $U=F_{AB}=z$ and $V=F_{BA}=z^2/(1-z)$: after a hit of $\mathrm{HH}$ the very next toss is a hit, and after $\mathrm{HT}$ one waits for the next $\mathrm H$ and one more toss.

These formulas show what the advantage consists of. Take $\gamma=1$, so that $U(1)$ is the probability that a hit of Alice is followed by another hit of Alice, and $V(1)$ the same for Bob. At $z=1$ we have $L=0$ and $D(1)>0$ (Lemma~\ref{lem:one}), and \eqref{eq:du} gives $U(1)=V(1)$. So after a hit, whoever has just scored has the same chance to score the next point as well. The very first hit need not be equally likely for both. The lasting difference is in the timing. Differentiating \eqref{eq:du} at $z=1$ gives $U'(1)-V'(1)=-(a(1)-b(1))/D(1)$, so the player with the heavier self-overlaps repeats faster. For $\mathrm{HH}$ against $\mathrm{HT}$ both probabilities are $\frac12$. Given that the same player hits again, this takes one toss for Alice and three tosses on average for Bob. Alice's points come in quick succession, as the introduction said.

One more combination will be the denominator of Bob's margin, and Sections~\ref{sec:signs} and~\ref{sec:radius} study its sign. It is $C_0=D(1+UV-Z)$, and it is a polynomial. Indeed $D\bigl((1-U)(1-V)-Z\bigr)=L$ in general, and therefore
\begin{equation}\label{eq:C}
 C_0:=D(1+UV-Z)=L+DU+DV=LG+2SR.
\end{equation}

\subsection{Sorting by score}
The score $N_B-N_A$ moves by one at every hit. We now count the strings by length and score at the same time.
Let $t$ mark the score $N_B-N_A$ and set
\[
 K(t)=\frac{1}{1+UV-Z-Ut^{-1}-Vt},\qquad K_j=[t^j]K(t).
\]
\begin{lemma}\label{lem:score}
The series of all strings by length and score is
\begin{equation}\label{eq:score}
 \mathcal F(z,t)=\frac1L+\frac{SR}{LD}\,(t+t^{-1}-2)\,K(t).
\end{equation}
\end{lemma}
\begin{proof}
We use the marking step of the cluster method \cite{GJ}; see \cite[\S5.3]{BCN} for a multivariate form and \cite{EZ} for the score. The idea is that strings with prescribed hits \emph{and no others} are hard to count, while strings with prescribed hits \emph{and possibly others} are easy. Writing each mark as one plus a remainder passes from the first kind to the second. Write $t^{-1}=1+d_-$ and $t=1+d_+$. Expand the product of these factors over all hits. Then $\mathcal F$ is the sum over strings with a selected set of hits. A selected hit of $A$ has weight $d_-$, and a selected hit of $B$ has weight $d_+$. No selected hit gives $1/L$. Otherwise the string consists of a free prefix, the first selected word, steps from one selected hit to the next, counted by $\mathcal R-I$, and a free suffix. With $\Lambda=\operatorname{diag}(d_-,d_+)$ and $\mathbf1=(1,1)^{\mathsf T}$ the contribution is
\begin{equation}\label{eq:cluster}
 \frac{S}{L^2}\,\mathbf1^{\mathsf T}\Lambda
       \bigl(I-(\mathcal R-I)\Lambda\bigr)^{-1}\mathbf1 .
\end{equation}
By the adjugate formula its numerator is $d_-+d_++(u+v-a-b)d_-d_+=R\,(t+t^{-1}-2)$, as $d_-+d_+=-d_-d_+=t+t^{-1}-2$. Since $\mathcal R=(I-\mathbf F)^{-1}$, we have $I-(\mathcal R-I)\Lambda=\mathcal R\,(I-\mathbf F(I+\Lambda))$, and its denominator is $\det\mathcal R\,\det(I-\mathbf F(I+\Lambda))=D/(LK(t))$.
\end{proof}

The formula contains the whole distribution of the score. Since $t+t^{-1}-2=(t-1)^2/t$, its second term vanishes to second order at $t=1$. The first derivative at $t=1$ vanishes, which says again that both players have the same mean. As $K(1)=D/L$, the second derivative gives
\[
 \sum_{n\ge0}\gamma^n\,\EE\bigl[(N_B-N_A)^2\bigr]z^n=\frac{2SR}{L^2}.
\]
So $SR$ measures how much the score fluctuates. For $\mathrm{HH}$ against $\mathrm{HT}$ the variance of the score after $n\ge1$ tosses is $(n-1)/2$.

With two separate marks the same expansion gives the joint law of the scores.
\begin{proposition}\label{prop:exch}
If $a=b$, then $(N_A,N_B)$ and $(N_B,N_A)$ have the same law at every length.
\end{proposition}
\begin{proof}
Mark hits of $A$ by $t_A=1+d_A$ and hits of $B$ by $t_B=1+d_B$, and put $\Lambda=\operatorname{diag}(d_A,d_B)$ in \eqref{eq:cluster}. The numerator $d_A+d_B+(u+v-a-b)d_Ad_B$ is symmetric in $d_A,d_B$. With $e=S/L$ the denominator is
\[
 1-(a+e)d_A-(b+e)d_B+\bigl((a+e)(b+e)-(u+e)(v+e)\bigr)d_Ad_B ,
\]
which is symmetric if $a=b$. Hence the joint series is symmetric.
\end{proof}
For uniform letters this is \cite[Theorem~1]{BHMS} and \cite[Remark~1.2]{JNS}. For unequal letters the weights matter. If $\PP(\bits0)=2/3$ and $\PP(\bits1)=1/3$, the words $\bits{1001}$ and $\bits{0110}$ have the same probability and the same borders, but $a-b=\frac{2}{27}z^3$ for $\gamma=1$.

\begin{figure}[ht]
\centering
\begin{tikzpicture}
\node[font=\small] at (0.50,2.35) {$\mathrm H$};
\node[font=\small] at (1.00,2.35) {$\mathrm H$};
\node[font=\small] at (1.50,2.35) {$\mathrm H$};
\node[font=\small] at (2.00,2.35) {$\mathrm T$};
\node[font=\small] at (2.50,2.35) {$\mathrm H$};
\node[font=\small] at (3.00,2.35) {$\mathrm T$};
\node[font=\small] at (3.50,2.35) {$\mathrm T$};
\node[font=\small] at (4.00,2.35) {$\mathrm H$};
\node[font=\small] at (4.50,2.35) {$\mathrm H$};
\node[font=\small] at (5.00,2.35) {$\mathrm T$};
\fill[al] (1.00,0.90) circle (2pt);
\fill[al] (1.50,0.40) circle (2pt);
\fill[bo] (2.00,0.90) circle (2pt);
\fill[bo] (3.00,1.40) circle (2pt);
\fill[al] (4.50,0.90) circle (2pt);
\fill[bo] (5.00,1.40) circle (2pt);
\draw[gray!60,dotted] (0.25,1.4) -- (5.25,1.4);
\draw[thick] (0.25,1.4) -- (1.00,1.40) -- (1.00,0.90) -- (1.50,0.90) -- (1.50,0.40) -- (2.00,0.40) -- (2.00,0.90) -- (3.00,0.90) -- (3.00,1.40) -- (4.50,1.40) -- (4.50,0.90) -- (5.00,0.90) -- (5.00,1.40) -- (5.25,1.40);
\node[left,font=\scriptsize] at (0.2,1.4) {$0$};\node[left,font=\scriptsize] at (0.2,.9) {$-1$};\node[left,font=\scriptsize] at (0.2,.4) {$-2$};
\begin{scope}[xshift=9.6cm]
\fill[al] (-2.67,0) rectangle (-2.33,0.350);\node[below,font=\scriptsize] at (-2.50,0) {$-5$};
\fill[al] (-2.17,0) rectangle (-1.83,0.506);\node[below,font=\scriptsize] at (-2.00,0) {$-4$};
\fill[al] (-1.67,0) rectangle (-1.33,0.730);\node[below,font=\scriptsize] at (-1.50,0) {$-3$};
\fill[al] (-1.17,0) rectangle (-0.83,1.055);\node[below,font=\scriptsize] at (-1.00,0) {$-2$};
\fill[al] (-0.67,0) rectangle (-0.33,1.523);\node[below,font=\scriptsize] at (-0.50,0) {$-1$};
\fill[gray!60] (-0.17,0) rectangle (0.17,2.200);\node[below,font=\scriptsize] at (0.00,0) {$0$};
\fill[bo] (0.33,0) rectangle (0.67,1.406);\node[below,font=\scriptsize] at (0.50,0) {$1$};
\fill[bo] (0.83,0) rectangle (1.17,0.898);\node[below,font=\scriptsize] at (1.00,0) {$2$};
\fill[bo] (1.33,0) rectangle (1.67,0.575);\node[below,font=\scriptsize] at (1.50,0) {$3$};
\fill[bo] (1.83,0) rectangle (2.17,0.367);\node[below,font=\scriptsize] at (2.00,0) {$4$};
\fill[bo] (2.33,0) rectangle (2.67,0.235);\node[below,font=\scriptsize] at (2.50,0) {$5$};
\draw[gray] (-2.8,0) -- (2.8,0);
\node[al,font=\small] at (-1.75,1.75) {$\times\,x$};\node[bo,font=\small] at (1.55,1.75) {$\times\,y$};
\node[font=\small] at (.5,2.2) {$K_0$};
\end{scope}
\end{tikzpicture}
\caption{$\mathrm{HH}$ against $\mathrm{HT}$. Left: the score $N_B-N_A$ along a string moves by one at every hit, down for Alice and up for Bob. Right: the values $K_j(z)$ at $z=0.48$, with $x=0.692\ldots$ and $y=0.639\ldots$.}\label{fig:tent}
\end{figure}
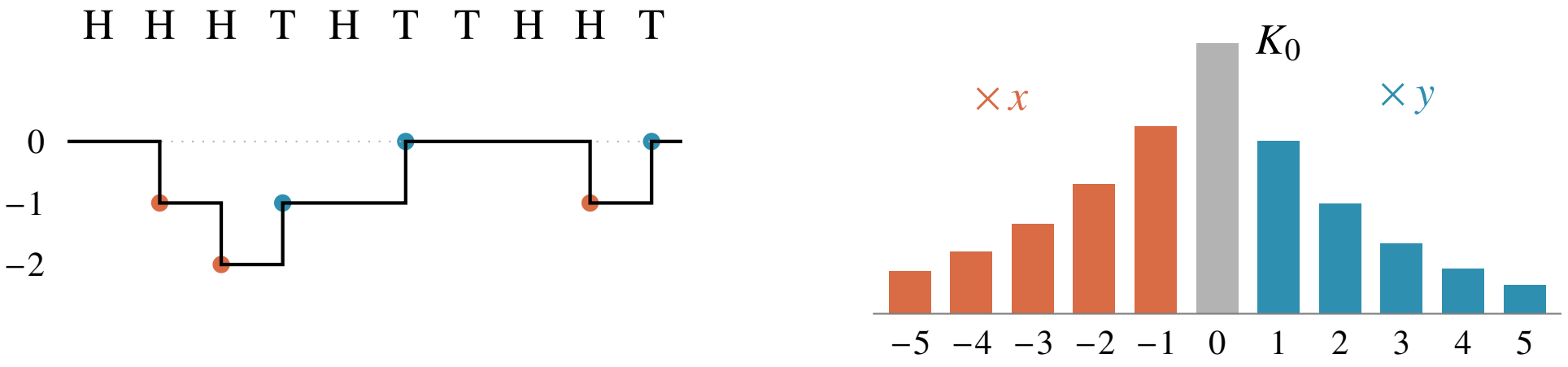

Next we find the shape of the sequence $K_j$. For this we factor the denominator of $K(t)$ into a factor in $t^{-1}$ and a factor in $t$. We need a series $H$ with constant term one and $1+UV-Z=H^{-1}+UVH$. Multiplied by $H$, this condition reads
\begin{equation}\label{eq:H}
 H-1=ZH+UVH(H-1).
\end{equation}
The equation determines the coefficients of $H$ one after the other, and they are nonnegative. Put
\[
 x=UH,\qquad y=VH,\qquad Q=C_0-2DUy .
\]
Then the denominator of $K(t)$ is $H^{-1}(1-xt^{-1})(1-yt)$, and
\[
 K(t)=\frac H{(1-xt^{-1})(1-yt)},\qquad K_0=\frac H{1-xy}=\frac DQ,\qquad K_j=y^jK_0,\quad K_{-j}=x^jK_0\quad(j\ge0).
\]
So the sequence falls off geometrically on both sides of score zero, with ratio $y$ on Bob's side and $x$ on Alice's side (Figure~\ref{fig:tent}). All these series are nonnegative, since $U,V,Z$ and $H$ are. Moreover $K_0$ and $H$ have constant term one.

The series $H$, $x$ and $y$ have a meaning, which explains the geometric decay. We describe it without using it. Start just after a hit by Bob and follow the score from there. Then $H$ lists the continuations that are empty or end with a hit at which the score is back at its starting value, without having been above it in between. Equation \eqref{eq:H} says how such a continuation begins: the score goes down and comes back for the first time, either directly, which gives $Z$, or with an excursion of the same kind one level lower. Consequently $y=VH$ lists the continuations up to the first moment at which the score has risen by one. To gain $j$ points, Bob needs $j$ such passages in succession, hence the factor $y^j$. For Alice and $x=UH$ the same holds downwards. For $\mathrm{HH}$ against $\mathrm{HT}$,
\[
 x=z+z^4+z^5+z^6+3z^7+\cdots,\qquad y=z^2+z^3+z^4+2z^5+3z^6+\cdots .
\]
The coefficient $2$ of $z^5$ in $y$ counts the continuations $\mathrm{TTTHT}$ and $\mathrm{HHTHT}$ after $\mathrm{HT}$. On the second one Alice scores first and Bob has to make up for it.

\subsection{The lead}
Let $W_A,W_B$ be the series of the strings won by Alice and by Bob, so that $\coef{n}W_B=\gamma^np_B(n)$. By \eqref{eq:score} the strings with score $j\ne0$ have the series $\frac{SR}{LD}(K_{j-1}-2K_j+K_{j+1})$. Second differences telescope. The sum over $j\ge1$ is $K_0-K_1=K_0(1-y)$, and on the other side $K_0-K_{-1}=K_0(1-x)$. With $K_0=D/Q$,
\begin{equation}\label{eq:wins}
 LW_B=\frac{SR(1-y)}{Q},\qquad LW_A=\frac{SR(1-x)}{Q}.
\end{equation}
Subtract and use $x-y=(U-V)H$ and \eqref{eq:du}. This gives the ordering identity
\begin{equation}\label{eq:order}
 \boxed{\displaystyle W_B-W_A=S\,\frac{a-b}{D}\,\frac RD\,K_0H.}
\end{equation}
If $a=b$ the lead vanishes at every length. Otherwise, as $D,R,K_0,H$ have constant term one, the first term on the right is $\pi\gamma^\ell c\,z^{\ell+s}$. For uniform letters and $\gamma=q$ this is $z^{n_0}$, a lead of exactly one string. So everything in Theorem~\ref{thm:main} about lengths up to $n_0$ is proved, except that $p_B(n)<\frac12$. In the two examples $R=1$, and $D=1-z$ for $\mathrm{HH}$ against $\mathrm{HT}$ and $D=(1-z)^2$ for $\bits{010}$ against $\bits{011}$. So the leads are
\[
 \frac{z^3}{(1-z)^2}\,K_0H\qquad\text{and}\qquad\frac{z^5}{(1-z)^4}\,K_0H .
\]
No factor has a negative coefficient, and Theorem~\ref{thm:main} on the ordering can be read off for both pairs. Table~\ref{tab:wins} gives the first numbers.
\begin{table}[ht]
\centering\small
\setlength{\tabcolsep}{4.2pt}
\begin{tabular}{@{}l@{\qquad}rrrrrrrrr@{\qquad}rrrrrrrrr@{}}
\toprule
 & \multicolumn{9}{c}{$\mathrm{HH}$ against $\mathrm{HT}$} & \multicolumn{9}{c}{$\bits{010}$ against $\bits{011}$}\\
$n$ & 0&1&2&3&4&5&6&7&8 & 0&1&2&3&4&5&6&7&8\\
\midrule
Alice wins &0&0&1&2&4&10&21&42&89 &0&0&0&1&4&10&21&41&80\\
Bob wins &0&0&1&3&6&13&28&56&113 &0&0&0&1&4&11&25&51&100\\
Bob's lead &0&0&0&1&2&3&7&14&24 &0&0&0&0&0&1&4&10&20\\
$2^n-2\,\cdot\,$Bob wins &1&2&2&2&4&6&8&16&30 &1&2&4&6&8&10&14&26&56\\
\bottomrule
\end{tabular}
\par\medskip
\caption{Numbers of strings of length $n$ for a fair coin. The third line contains the coefficients of $W_B-W_A$, the last line those of the margin $M_B$.}\label{tab:wins}
\end{table}

The identity \eqref{eq:order} says that the whole difference between the players is carried by the difference $a-b$ of their self-overlaps, multiplied by a series that is the same for both players. This is the precise form of the sentence in the introduction.

\subsection{The margin below one half}
Bob's lead alone does not show that his chance stays below one half. For this we need a second identity of the same kind. Let $M_B=\frac1L-2W_B$, so that $\coef nM_B=\gamma^n(1-2p_B(n))$. We call $M_B$ Bob's \emph{margin}. From \eqref{eq:C} and the definition of $Q$ we have $Q=LG+2SR-2DUy=LJ+2DU(1-y)$. With \eqref{eq:wins} and \eqref{eq:du},
\begin{equation}\label{eq:margin}
 M_B=\frac{G-2Py}{Q}=\frac G{C_0}+2S\,\frac R{C_0}\,\frac JQ\,y ,
\end{equation}
where the second equality uses $G\,DU-PC_0=SRJ$. In the same way
\begin{equation}\label{eq:alt}
 DU\,M_B=P+SR\,\frac JQ .
\end{equation}
Exchanging the words turns $J=1-a+b$ into $1+a-b$ and $y$ into $x$ and leaves $G,R,C_0,Q$ unchanged. So in the second expression of \eqref{eq:margin} Alice's margin differs from Bob's only through $J$ and $y$. The last line of Table~\ref{tab:wins} lists the first coefficients of $M_B$ for the two examples.

\subsection{The first difference, for every law}
Before turning to signs we record what \eqref{eq:order} gives at once for every letter law.
\begin{proposition}\label{prop:first}
Let the letters be independent with common law $(p_x)$, $p_x>0$, and let $A\ne B$ have length $\ell$ and probability $\pi$. Take $\gamma=1$. If $a=b$ then $p_A(n)=p_B(n)$ for all $n$. If $a-b=cz^s+O(z^{s+1})$ with $c\ne0$, then $p_A(n)=p_B(n)$ for $n<\ell+s$ and $p_B(\ell+s)-p_A(\ell+s)=c\,\pi$.
\end{proposition}
\begin{proof}
Take $\gamma=1$ in \eqref{eq:order}. The factors $D,R,K_0,H$ have constant term one.
\end{proof}
For uniform letters, in the ordering of Theorem~\ref{thm:main}, $c=q^{-s}$, and this is the part of Theorem~\ref{thm:main} about the lengths up to $n_0$. Here is an example in which the weights decide. Let the letters $0,1,2,3$ have probabilities $\frac13,\frac13,\frac16,\frac16$, and take $A=\bits{2002}$ and $B=\bits{0220}$, so $\pi=\frac1{324}$. Both words overlap themselves exactly at shift three. With equally likely letters the game would be even at every length. But now the new letters are $\bits{002}$ for $A$ and $\bits{220}$ for $B$, and they have different probabilities:
\[
 a=\tfrac1{54}z^3,\qquad b=\tfrac1{108}z^3,\qquad a-b=\tfrac1{108}z^3 .
\]
So the first difference occurs at length seven and has size $c\,\pi=\frac1{34992}$. A direct computation confirms it.
\[
\begin{array}{c@{\qquad}cccc}
\toprule
 n&6&7&8&9\\
\midrule
 p_A(n)&13/1458&406/34992&250/17496&2671/157464\\
 p_B(n)&13/1458&407/34992&251/17496&2684/157464\\
\bottomrule
\end{array}
\]

\section{Four signs suffice}\label{sec:signs}
The identities \eqref{eq:order} and \eqref{eq:margin} divide by $D$, $C_0$ and $Q$, and division can create negative coefficients. In this section we rewrite both identities with two new denominators $C$ and $T$. Each is $D$ times a factor $1-(\text{nonnegative series})$, so dividing by it is no worse than dividing by $D$. After this rewriting Theorem~\ref{thm:main} follows from four sign statements, which Sections~\ref{sec:circle}--\ref{sec:short} prove.

From now on until the end of Section~\ref{sec:short} the letters are uniform and we count strings: $\gamma=q$, so $L=1-qz$, $S=z^\ell$, every overlap has weight one, and coefficients are numbers of strings. Let $a\ne b$. We name the words so that $A$ has the first self-overlap that the other word lacks, and write
\[
 a-b=z^sw,\qquad w(0)=1 .
\]
The autocorrelation is $[X\mid X]_q=q^\ell\bigl(1+o_{XX}(1/q)\bigr)$, a number whose base-$q$ digits record the shifts. So $a=b$ exactly when the autocorrelations are equal, and otherwise $[A\mid A]_q>[B\mid B]_q$ and $n_0=\ell+s$, as in Theorem~\ref{thm:main}. Besides $C_0=D(1-Z+UV)$ we use
\[
 C=D(1-Z),\qquad T=D(1-Z-UV).
\]
Since $Z$ and $UV$ have nonnegative coefficients and no constant term, $1/C$ and $1/T$ are $1/D$ times series with nonnegative coefficients. The three denominators differ only in how pairs of consecutive hits are counted. Here are the two identities in the new form. The proof is algebra.

\begin{proposition}\label{prop:refined}
\begin{align}
 W_B-W_A&=z^{\ell+s}\,\frac wC\,\frac RT\,\bigl(1+UVH(H-1)\bigr)\bigl(1+2UV(H-1)K_0\bigr),\label{eq:lead2}\\
 M_B&=F+2S\,\frac RT\,\frac JQ\,V(H-1),\qquad F=\frac{G-2PV}T,\label{eq:margin2}\\
 F&=\frac G{C_0}+2S\,\frac R{C_0}\,\frac JT\,V,\qquad \frac RT=\frac R{C_0}\Bigl(1+\frac{2UV}{1-Z-UV}\Bigr),\label{eq:FC0}\\
 DU\,F&=P+SR\,\frac JT .\label{eq:DUF}
\end{align}
\end{proposition}
\begin{proof}
All four follow from \eqref{eq:order}, \eqref{eq:margin}, \eqref{eq:H} and the relation $G\,DU-PC_0=SRJ$. By \eqref{eq:H}, $H(1-Z)=1+UVH(H-1)$. Next $T=C_0-2DUV$ and $Q=C_0-2DUy$ with $y=V+V(H-1)$ give $Q=T-2DUV(H-1)$, so $K_0(1-Z-UV)=T/Q=1+2UV(H-1)K_0$. Insert these two products and $D^2=CT/((1-Z)(1-Z-UV))$ into \eqref{eq:order} to get \eqref{eq:lead2}. For \eqref{eq:DUF} note $DU(G-2PV)-PT=DU\,G-PC_0=SRJ$. For \eqref{eq:margin2},
\[
 (G-2Py)T-(G-2PV)Q=2(y-V)\bigl(DU(G-2PV)-PT\bigr)=2V(H-1)\,SRJ,
\]
and we divide by $QT$. Finally $(G-2PV)C_0-GT=2V(G\,DU-PC_0)=2VSRJ$ gives the first part of \eqref{eq:FC0}, and $C_0/T=(1-Z+UV)/(1-Z-UV)$ the second.
\end{proof}

The lead identity \eqref{eq:lead2} has two informative factors, $w/C$ and $R/T$. The last two factors count something and have constant term one. In the margin identity \eqref{eq:margin2}, $F$ is what \eqref{eq:margin} would give if after a hit of Bob only an immediate repetition $V$ were counted, instead of all of $y=VH$. The rest is a correction with a sign that is easy to control.

\begin{proposition}\label{prop:suffice}
Suppose that
\begin{enumerate}
\item[(A)] $J/Q\nn$,
\item[(B)] $w/D\nn$,
\item[(C)] $R/T\pos$ and $F\pos$.
\end{enumerate}
Then Theorem~\ref{thm:main} holds for the pair $A,B$. Moreover, if $J/T\nn$, then (C) follows from
\begin{enumerate}
\item[(C$_0$)] $G/C_0\pos$ and $R/C_0\pos$.
\end{enumerate}
\end{proposition}
\begin{proof}
We read the conclusions off \eqref{eq:lead2} and \eqref{eq:margin2}. By (B), $w/C=(w/D)\cdot1/(1-Z)$ is nonnegative with constant term one. Its product with $R/T\pos$ has every coefficient at least the corresponding one of $R/T$, so it is strictly positive. The last two factors in \eqref{eq:lead2} are nonnegative with constant term one. Hence the coefficients of $W_B-W_A$ vanish below $n_0=\ell+s$, equal one at $n_0$, and are positive from then on. By \eqref{eq:margin2} and (A), $M_B$ is at least $F$ coefficientwise, so $M_B\pos$ and $p_B(n)<\frac12$ for every $n$. Before $n_0$ we have $p_A(n)=p_B(n)$, and $\PP(N_A\ge N_B)=1-p_B(n)>\frac12$. The case of equal autocorrelations is \eqref{eq:order} with $a=b$. The last statement is \eqref{eq:FC0}.
\end{proof}

Here is where the hypotheses are proved.
\begin{center}
\small
\renewcommand{\arraystretch}{1.15}
\begin{tabular}{@{}lll@{}}
\toprule
statement & pairs & place\\
\midrule
(A), even $J/Q\succeq1$ and $J/T\succeq1$ & all & Section~\ref{sec:circle}\\
(B) & all & Section~\ref{sec:lead}\\
(C$_0$), hence (C) & no constant word; $q\ge3$, or $q=2$ and $\ell\ge5$ & Sections~\ref{sec:radius}--\ref{sec:test}\\
(C) & one constant word & Section~\ref{sec:constant}\\
(C$_0$) or (C) & $q=2$, no constant word, $\ell=3,4$ & Section~\ref{sec:short}\\
\bottomrule
\end{tabular}
\end{center}

For $\mathrm{HH}$ against $\mathrm{HT}$ we found $U=z$, $V=z^2/(1-z)$ and $D=1-z$, and \eqref{eq:cross} gives $Z=z^3/(1-z)$. So $C=1-z-z^3$ and $T=1-z-2z^3$, and the lead is
\[
 W_B-W_A=\frac{z^3}{(1-z-z^3)(1-z-2z^3)}\,\bigl(1+UVH(H-1)\bigr)\bigl(1+2UV(H-1)K_0\bigr).
\]
Both fractions are visibly positive: $1/(1-f)$ with $f\nn$. The margin begins $F=1+2z+2z^2+2z^3+4z^4+6z^5+8z^6+14z^7+\cdots$, while $M_B=\cdots+8z^6+16z^7+\cdots$. The correction in \eqref{eq:margin2} starts at degree seven. For $\bits{010}$ against $\bits{011}$ one finds $U=z^2/(1-z)$, $V=z^3/(1-z)^2$ and $Z=UV=z^5/(1-z)^3$, so $C=(1-z)^2-z^5/(1-z)$ and $T=(1-z)^2-2z^5/(1-z)$.

\section{Counting on a circle}\label{sec:circle}
In this section we show what the common denominator $D$ counts: $1/D$ is a product over necklaces in which neither word occurs. This holds for every letter law. It shows at once that $1/D$ has no negative coefficient, and with one identity it gives statement (A) of Proposition~\ref{prop:suffice}, even in the stronger forms $J/Q\succeq1$ and $J/T\succeq1$. In the next section the same formula, with a count of necklaces, gives statement (B).

\subsection{The circle formula}
For $k\ge1$ an \emph{indexed circle} of length $k$ is a word $x$ of length $k$ read cyclically, that is, the periodic sequence $\cdots xxx\cdots$. We say that $x$ \emph{contains} a word $Y$ if $Y$ occurs somewhere in this periodic sequence. The length $k$ may be smaller than $\ell$. For example the circle $\bits{0}$ contains $\bits{000}$, and the circle $\bits{01}$ contains $\bits{010}$. Let
\[
 N_k=\sum \wt(x)\qquad\text{over the indexed circles $x$ of length $k$ that contain neither $A$ nor $B$.}
\]
For uniform letters and $\gamma=q$, $N_k$ is the number of such circles. A \emph{primitive necklace} is a circle that is not a repetition of a shorter one, up to rotation.

\begin{theorem}\label{thm:circle}
For every letter law,
\begin{equation}\label{eq:circle}
 \frac1D=\exp\Bigl(\sum_{k\ge1}N_k\,\frac{z^k}k\Bigr)=\prod_c\frac1{1-\wt(c)\,z^{|c|}},
\end{equation}
where the product runs over the primitive necklaces $c$ that contain neither $A$ nor $B$.
\end{theorem}

For uniform letters \eqref{eq:circle} says that $\coef n(1/D)$ is the number of multisets of primitive necklaces, of total length $n$, in which neither word occurs. For $\mathrm{HH}$ against $\mathrm{HT}$ every $\mathrm H$ on a circle is followed by $\mathrm H$ or $\mathrm T$, so the only avoiding circles are $\mathrm{TT\cdots T}$, $N_k=1$, and $D=1-z$. For $\bits{010}$ against $\bits{011}$ a circle must avoid $\bits{01}$, so it is constant, $N_k=2$, and $D=(1-z)^2$. Both agree with Section~\ref{sec:renewal}.

\begin{proof}
The plan is inclusion and exclusion over hits, as in the proof of Lemma~\ref{lem:score}, but on a circle, where the inverse of a matrix becomes the logarithm of a determinant.

Fix $k$. A \emph{hit} of an indexed circle $x$ is a position $i\in\mathbb Z/k$ at which an occurrence of $A$ or $B$ ends in the periodic sequence. At most one word ends at a position, since the words are distinct and have equal length. As $\sum_{H\subseteq\mathcal H}(-1)^{|H|}$ is one if $\mathcal H$ is empty and zero otherwise,
\[
 N_k=\sum_x \wt(x)\sum_{H\subseteq\operatorname{hits}(x)}(-1)^{|H|}=\gamma^k+\sum_{m\ge1}\Sigma_m,\qquad \Sigma_m=(-1)^m\sum_{|H|=m}\wt(x),
\]
where the last sum is over pairs $(x,H)$ with $H$ a set of $m$ hits of $x$. To evaluate $\Sigma_m$ we mark one hit $h\in H$ and walk from it around the circle, from selected hit to selected hit, back to $h$. Such closed walks are counted by traces of powers of the matrix $\mathcal R-I$. So count triples $(x,H,h)$ with $h\in H$. Their total weight is $m\Sigma_m(-1)^m$. Such a triple is also described by the position $h\in\mathbb Z/k$ and by the $m$ steps from $h$ to the next element of $H$, from there to the next, and so on back to $h$. A step goes from a hit of a word $X$ to a hit of a word $Y$ at a distance $g\ge1$, and the distances add up to $k$. The step carries the weight of the $g$ letters that it adds. For $g<\ell$ the word $Y$ must follow $X$ at shift $g$, which gives the term of $o_{XY}$ at $z^g$. For $g\ge\ell$ the $g-\ell$ letters in between are free. The step records them, and the steps with given $X$, $Y$ and $g$ have total weight $\pi\gamma^g$. These are exactly the entries of the matrix $\mathcal R-I$ of Section~\ref{sec:renewal}.

Conversely, a position and a closed sequence of $m$ such steps with total distance $k$ determine the triple. Place the words periodically at the positions of the steps. Two consecutive words agree where they overlap. If two words further apart overlap, every word placed between them covers their common part, because all words have the same length, so they agree as well. The letters covered by no word are the ones recorded by the long steps. Thus the circle $x$ is determined together with its weight, also when $k<\ell$, and the selected positions are hits. Counting the triples both ways, $m\Sigma_m=k\,\coef k\operatorname{tr}\bigl((I-\mathcal R)^m\bigr)$. The matrix $I-\mathcal R$ has no constant term, and summing over $m$ and $k$,
\[
 \sum_{k\ge1}N_k\frac{z^k}k=\sum_{k\ge1}\frac{(\gamma z)^k}k+\sum_{m\ge1}\frac{\operatorname{tr}\bigl((I-\mathcal R)^m\bigr)}m
 =-\log L-\log\det\mathcal R=-\log D
\]
by \eqref{eq:D}. For the product form, each primitive necklace $c$ of length $d$ gives $d$ indexed circles of every length $k=jd$, each of weight $\wt(c)^j$, and $\sum_jd\,\wt(c)^jz^{jd}/(jd)=-\log(1-\wt(c)z^d)$.
\end{proof}

\begin{remark}
With marks the same argument gives the whole score on the circle. Mark each hit of $A$ by $t^{-1}$ and each hit of $B$ by $t$. Then $K(t)/D=\exp\bigl(\sum_kz^k/k\sum_x\wt(x)t^{c(x)}\bigr)$, where $c(x)$ is the score $N_B-N_A$ of one period of $x$ and the inner sum runs over all indexed circles of length $k$. We do not use this.
\end{remark}

\begin{corollary}\label{cor:circle}
For every letter law, $1/D\nn$. If some letter $x$ has $x^\ell\notin\{A,B\}$, then $(1-\gamma p_xz)/D\nn$. In particular, for uniform letters and $a\ne b$,
\[
 \frac{1-z}D\nn\qquad\text{and}\qquad \frac1D\pos .
\]
\end{corollary}
\begin{proof}
Every factor of the product in \eqref{eq:circle} has nonnegative coefficients. The circle of length one $x$ is a primitive necklace that avoids both words, so the factor $1/(1-\gamma p_xz)$ occurs and may be removed. If $a\ne b$, at most one of the two words is constant, since two constant words have equal self-overlaps. As $q\ge2$, some constant word of length $\ell$ is neither $A$ nor $B$. Finally $1/D=\frac{1-z}D\cdot\frac1{1-z}\pos$, as the first factor has constant term one.
\end{proof}

\subsection{Statement (A)}
\begin{proposition}\label{prop:J}
For uniform letters and $a\ne b$, the series $J/T-1$ and $J/Q-1$ have nonnegative coefficients and no constant term.
\end{proposition}
The plan is to write $J$ as $T$, or $Q$, plus terms whose quotients by $D$ are nonnegative by Corollary~\ref{cor:circle}. What makes this possible is that $J=1-a+b$ subtracts at most one overlap per shift, while the denominators carry a full factor $1-qz$.
\begin{proof}
We first express $T$ through $W=1+a+b$, and then compute $J-(LW+2S)$. The remainders will be the series $Z$ and nonnegative multiples of $1/D$ and $(1-z)/D$, which are nonnegative by Corollary~\ref{cor:circle}. Let $A_*=z+z^2+\dots+z^{\ell-1}$, so $A_*-a\nn$. Adding the two equations \eqref{eq:first} and subtracting $D((1-U)(1-V)-Z)=L$ gives
\[
 LW+2S=D(1-UV+Z),\qquad\text{hence}\qquad T=LW+2S-2DZ .
\]
On the other hand $J-LW-2S=qzW-2a-2S$, and using $(1-z)A_*=z-S$,
\[
 J-LW-2S=(q-2)zW+2zb+2(1-z)(A_*-a).
\]
Therefore
\[
 \frac JT=1+\frac1{1-Z-UV}\Bigl(\frac{(q-2)zW+2zb}D+2(A_*-a)\frac{1-z}D+2Z\Bigr),
\]
and every term in the bracket is nonnegative without constant term by Corollary~\ref{cor:circle}. For $Q$ use $Q=LW+2S-2D\bigl(Z+UV(H-1)\bigr)$, which follows from $Q=T-2DUV(H-1)$, and $1/Q=K_0/D$ with $K_0\nn$:
\[
 \frac JQ=1+K_0\Bigl(\frac{(q-2)zW+2zb}D+2(A_*-a)\frac{1-z}D+2Z+2UV(H-1)\Bigr).\qedhere
\]
\end{proof}
The proposition holds for every pair, including the short and the constant words, and needs no estimate. For $\mathrm{HH}$ against $\mathrm{HT}$ it reads $J/T=1+2z^3+2z^4+2z^5+6z^6+\cdots$, and for $\bits{010}$ against $\bits{011}$ it reads $J/T=1+2z+2z^2+2z^3+2z^4+4z^5+\cdots$.

\section{The lead}\label{sec:lead}
In this section we prove statement (B) of Proposition~\ref{prop:suffice}: $w/D\nn$ for every pair of words over a uniform alphabet with $a\ne b$. Together with $R/T\pos$ this gives Bob's lead. The negative coefficients of $w=(a-b)/z^s$ come from self-overlaps of Bob that Alice lacks. The circle formula lets us pay for them with necklaces: if there are at least $\lambda^k$ avoiding circles of every length $k$, a negative coefficient at $z^i$ costs only $\lambda^{-i}$.

\subsection{The reduction}
\begin{lemma}\label{lem:growth}
Let $\lambda>0$, and suppose $N_k\ge\lambda^k$ for all $k\ge1$. Let $I$ be the set of $i\ge1$ with $\coef iw<0$. If $\sum_{i\in I}\lambda^{-i}\le1$, then $w/D\nn$.
\end{lemma}
\begin{proof}
By \eqref{eq:circle}, $(1-\lambda z)/D=\exp\bigl(\sum_k(N_k-\lambda^k)z^k/k\bigr)\nn$. The polynomial $w$ has constant term $1$, and its other coefficients are $0$ or $\pm1$, so
\[
 \coef n\frac w{1-\lambda z}=\lambda^n\sum_{i\le n}\coef iw\,\lambda^{-i}\ge\lambda^n\Bigl(1-\sum_{i\in I}\lambda^{-i}\Bigr)\ge0,
\]
and $w/D$ is the product of the two nonnegative series.
\end{proof}
A negative coefficient of $w$ at $z^i$ is a shift $s+i$ that is a self-overlap of $B$ and not of $A$. So $I=\{j-s:\ j>s,\ \coef jb=1,\ \coef ja=0\}$. The lemma turns the lead into a budget: Alice's first extra self-overlap brings $1$, and each later extra self-overlap of Bob, $i$ letters later, costs $\lambda^{-i}$.

\emph{At most one negative coefficient.} Take $\lambda=1$. Then $N_k\ge1$ by the constant circle of Corollary~\ref{cor:circle}, and $\sum_{i\in I}1\le1$. This covers every pair with a constant word: a constant word overlaps itself at every shift, so it is $A$, and $I$ is empty. It also covers both running examples, where $I$ is empty.

\emph{Three or more letters.} Let $|I|\ge2$, so neither word is constant. A nonconstant word uses two letters or more, so it lies in the alphabet of at most one pair of letters. With $q\ge3$ there are at least three pairs, and some pair $\{x,y\}$ is such that neither word is written in $x,y$ alone. Every circle written in $x,y$ avoids both words, so $N_k\ge2^k$. With $\lambda=2$ the sum over $I$ is less than $\sum_{i\ge1}2^{-i}=1$.

So it remains to consider binary words with $|I|\ge2$. Both are nonconstant, and $\ell\ge6$: the only possibility with $\ell\le5$ would have $\ell=5$ and $s=2$, but then $A$ has the period four.

\subsection{Periods}
We call $n$ with $1\le n<\ell$ a \emph{period} of a word $X$ if any two letters of $X$ at distance $n$ agree. So $a$ and $b$ are the sums of $z^n$ over the periods $n$ of $A$ and of $B$. Period one means constant. For nonconstant binary words, period two means alternating, and the periods of an alternating word are the even numbers. The number $s$ is the least period that only one of the words has, and it belongs to $A$. Three facts are used here and in Section~\ref{sec:test}.
\begin{lemma}\label{lem:periods}
\begin{enumerate}
\item Let $\xi$ be a periodic sequence with least period $p$. If letters of $\xi$ at distance $d$ agree at $p-1$ consecutive places, then $p$ divides $d$. Hence, if $X$ has least period $p$, every period $n\le\ell-p+1$ of $X$ is a multiple of $p$.
\item If $n$ and $n+1$ are periods of $X$, then the first $\ell-n$ letters of $X$ are equal.
\item Let the shift $i$ occur in $u$ and $j$ in $v$, and let $t=i+j\le\ell$. Then $A$ and $B$ are windows of one sequence of period $t$, with $B$ starting $i$ places after $A$. In particular $t$ is not a multiple of $s$, and if $t<\ell$, then $t$ is a period of both words.
\end{enumerate}
\end{lemma}
\begin{proof}
(1) Compare a full period of $\xi$ with the $p$ letters $d$ places further. They contain each letter equally often and agree in $p-1$ places, so they agree in the last one too. Thus $d$ is a period of $\xi$, and so is its remainder modulo $p$, which must be zero. For the second claim extend $X$ to a sequence of period $p$. A period $n$ of $X$ compares $\ell-n\ge p-1$ consecutive places.

(2) For $m\le\ell-n-1$ we have $X[m]=X[m+n+1]=X[m+1]$, using first $n+1$ and then $n$.

(3) Write $A$, then $B$ shifted by $i$, then $A$ shifted by $t$. Where the two copies of $A$ overlap they both agree with $B$, so the three words fit into one string of length $\ell+t$ in which letters at distance $t$ agree. If $s$ divided $t$, the first $t$ letters of $A$ would repeat with period $s$, hence so would the whole sequence and its window $B$. But $s$ is not a period of $B$.
\end{proof}

\subsection{Long circles}
For binary words the budget $\sum_{i\in I}\lambda^{-i}\le1$ may force $\lambda$ close to $2$. So we need a lower bound for $N_k$ that is close to $2^k$. Long circles are compared with linear strings.
\begin{lemma}\label{lem:longcircles}
Let $q=2$, $\ell\ge6$, $\epsilon=2^{-\ell/2}$ and $\mu=2(1-\epsilon)$. Then $N_k\ge\mu^k$ for every $k\ge\ell$.
\end{lemma}
\begin{proof}
The plan is to count linear strings that avoid both words, and then to remove the few that wrap around to an occurrence. Put $b_*=(1-\epsilon)^{\ell-1}$. Then $b_*\ge(7/8)^5>\frac12$: indeed $1-\epsilon/\sqrt2\ge(1-\epsilon)^{1/\sqrt2}$ by the weighted AM--GM inequality, and $\ell/\sqrt2\le\ell-1$, so $b_*$ increases with $\ell$.

Let $f_n$ be the number of linear strings of length $n$ that avoid both words. Appending a letter to such a string and excluding the strings that now end in $A$ or $B$ gives $f_n\ge2f_{n-1}-2f_{n-\ell}$ for $n\ge\ell$. Since $\mu^{1-\ell}=2\epsilon^2/b_*\le\epsilon$, induction gives $f_n\ge\mu f_{n-1}$, starting with $f_j=2^j$ for $j<\ell$. Keeping the initial factor, $f_k\ge\mu^k/b_*$ for $k\ge\ell-1$.

For $k\ge\ell$, a linear avoiding string of length $k$, read as a circle, can only contain a word across the cut. For each of the two words and each of the $\ell-1$ ways to place it across the cut, the remaining $k-\ell$ consecutive letters form a linear avoiding string. Thus
\[
 N_k\ge f_k-2(\ell-1)f_{k-\ell}\ge f_k\bigl(1-2(\ell-1)\mu^{-\ell}\bigr)\ge\mu^k .
\]
The last step follows from $1-b_*\ge(\ell-1)\epsilon(1-\epsilon)^{\ell-2}\ge2(\ell-1)\mu^{-\ell}$, where the second inequality is $b_*^2\ge2\epsilon$.
\end{proof}

For short circles, $1\le k<\ell$, a word can only occur if it has period $k$, and then it excludes at most $k$ indexed circles, the rotations of its first $k$ letters. In particular $N_k\ge2^k-2k$, and for $k\ge5$ this is at least $(9/5)^k$.

\subsection{Binary words}
Let $p$ be the smallest period that occurs in either word, where $\ell$ counts as a period if there is no other. Then $p\le s$, as $s$ is a period of $A$. Let $M=\max I$.

The budget asks for a $\lambda$ with $\sum_{i\in I}\lambda^{-i}\le1$, and Lemma~\ref{lem:longcircles} supplies the growth $\mu$ on long circles. The two fit together when $\ell$ is large compared with $M$. We first treat two cases in which $\ell\ge2M+2$. In the remaining cases $p=s$ and one of the shifts $1,2$ is missing from $I$, and we split them by $p\ge4$, $p=3$ and $p=2$.

\emph{Case $p<s$, or $1,2\in I$.} We show $\ell\ge2M+2$, and that neither word has a period below $M+1$ while only $A$ can have the period $M+1$.
\begin{itemize}
\item If $p<s$, the two words have the common least period $p$, since they share all periods below $s$. By Lemma~\ref{lem:periods}(1) every period up to $\ell-p+1$ is a multiple of $p$, and all such multiples are common periods. Hence $s\ge\ell-p+2$, and $M\le\ell-1-s\le p-3$.
\item Otherwise $p=s$ and $1,2\in I$. Put $m=\ell-1-s$. The periods $s+1,s+2$ of $B$ give borders of lengths $m$ and $m-1$. The longer border has a border of length $m-1$, so it is constant. Its two copies at the ends of the nonconstant word $B$ cannot cover $B$, so $2m<\ell$ and $m\le s$. If $m=s$, then $2s=\ell-1$ is a period of $A$, so $s\notin I$. In all cases $M\le p-1$.
\end{itemize}
In both alternatives $M\le\ell-1-s$ and $M\le s-1$, so $\ell\ge2M+2$. Let $\lambda\in(1,2)$ be the solution of $\sum_{i=1}^M\lambda^{-i}=1$. Then $\sum_{i\in I}\lambda^{-i}\le1$, and $\lambda=2-\lambda^{-M}<2-2^{-M}\le\mu$, so Lemma~\ref{lem:longcircles} covers $k\ge\ell$. For $k\le M$ no word occurs and $N_k=2^k$. For $M<k<\ell$ the identity
\[
 2^k-\lambda^k=\lambda^{k-1-M}\sum_{j=0}^{k-1}(2/\lambda)^j
\]
gives $2^k-\lambda^k\ge k$ for $k=M+1$, where only $A$ can occur, and for $k\ge M+2$ the AM--GM inequality gives $2^k-\lambda^k\ge k\lambda(2/\lambda)^{(k-1)/2}\ge2k$. So $N_k\ge\lambda^k$ for all $k$, and Lemma~\ref{lem:growth} applies.

\emph{The remaining cases.} Now $p=s$, so only $A$ has the period $p$, and $1$ or $2$ is missing from $I$. In each case we choose $\lambda\le\mu$ and $\lambda\le9/5$, so that Lemma~\ref{lem:longcircles} and the bound for short circles cover $k\ge5$, and we check $k\le4$ by hand.
\begin{itemize}
\item $p\ge4$. Then $\ell\ge7$, since $|I|\ge2$ needs two shifts between $s+1$ and $\ell-1$, so $\lambda=9/5\le\mu$. No word occurs on circles shorter than four, and $N_4\ge12>(9/5)^4$. The sum over $I$ is at most $1/(\lambda-1)-\lambda^{-2}<1$.
\item $p=3$. Take $\lambda=5/3\le\mu$. We have $N_1=2$, $N_2=4$, $N_3\ge5$ and $N_4\ge12$, because by Lemma~\ref{lem:periods}(2) the word $A$ cannot have both periods three and four without being constant. Also $3\notin I$, since a shift six in range is a period of $A$. The sum is at most $1/(\lambda-1)-\lambda^{-2}-\lambda^{-3}<1$.
\item $p=2$. Take $\lambda=\sqrt2\le\mu$. We have $N_1=2$, $N_2=2$, $N_3\ge5$ and $N_4\ge8$. Since $A$ alternates, every element of $I$ is odd. If $1\notin I$, the sum is at most $2\lambda^{-3}<1$. Otherwise $B$ has period three, and by Lemma~\ref{lem:periods}(1) all its periods up to $\ell-2$ are multiples of three. If five is a period of $B$, then $\ell=6$ and $w=(1-z)(1+z^2)$, and the constant circle gives $w/D\nn$ directly. If seven is a period, then $\ell=8$ and $I\subseteq\{1,5\}$. In every other case the odd periods of $B$ after three are at least nine. In both cases the sum is at most $\lambda^{-1}+\lambda^{-5}<0.89$, as $2\lambda^{-7}=\lambda^{-5}$.
\end{itemize}
This proves the following theorem.
\begin{theorem}\label{thm:lead}
For uniform letters and $a\ne b$, $w/D\nn$.
\end{theorem}

\begin{example}
Let $A=\bits{00010001}$ and $B=\bits{00001000}$. Alice's word overlaps itself at shift four only, Bob's at the shifts five, six and seven, so
\[
 w=1-z-z^2-z^3,\qquad I=\{1,2,3\}.
\]
Alice has the first self-overlap, and Bob has all the later ones. Here $p=s=4$ and $1,2\in I$, and $\lambda=1.839\ldots$ is the root of $\lambda^{-1}+\lambda^{-2}+\lambda^{-3}=1$. The budget is used up exactly: $w=(1-\lambda z)\bigl(1+(\lambda-1)z+(\lambda^2-\lambda-1)z^2\bigr)$. It suffices that there are at least $\lambda^k$ avoiding circles of every length. For $k\le3$ all $2^k$ circles avoid both words, for $k=4$ only the four rotations of $\bits{0001}$ are lost and $12>\lambda^4=11.4\ldots$. For $5\le k\le7$ the bound $N_k\ge2^k-2k$ suffices, and for $k\ge8$ Lemma~\ref{lem:longcircles} with $\mu=1.875$.
\end{example}

\section{The margin at one radius}\label{sec:radius}
It remains to prove statement (C) of Proposition~\ref{prop:suffice}, the strict positivity of $R/T$ and $F$. For most pairs we prove the stronger statement (C$_0$), $G/C_0\pos$ and $R/C_0\pos$. In this section we reduce (C$_0$) to one condition on partial sums at a single radius, and then to a test with four numbers. Section~\ref{sec:test} checks the test.

Finitely many coefficients do not decide such questions. For instance
\[
 \frac1{1-2z+2z^3}=1+2z+4z^2+6z^3+8z^4+8z^5+4z^6-8z^7-32z^8-\cdots
\]
begins with seven positive coefficients, and then the sign changes. The idea is comparison. If the two words had no overlaps at all, $C_0$ would be
\[
 D_2=L+2S=1-qz+2z^\ell .
\]
We show that $1/D_2$ is positive with room to spare, and treat $C_0$ as a perturbation of $GD_2$.

\subsection{Partial sums}
Fix $r>0$. For a series $f=\sum f_jz^j$ put $f_{[n]}=\sum_{j=0}^nf_jr^j$. Since $\coef n\frac f{1-z/r}=r^{-n}f_{[n]}$, nonnegative partial sums mean that $f/(1-z/r)\nn$. A negative coefficient of $f$ does no harm if it is paid for by earlier positive ones, and the larger $r$ is, the more a late coefficient costs. Partial sums of a product satisfy
\begin{equation}\label{eq:prod}
 (fh)_{[n]}=\sum_{m=0}^nf_mr^m\,h_{[n-m]} .
\end{equation}
In inequalities between numbers a polynomial stands for its value at $r$.

\begin{lemma}\label{lem:onerad}
Let $\ell\ge2$ and $r>0$ with $qr\ge1+2r^\ell$. If
\begin{equation}\label{eq:RG}
 0\le\Bigl(\frac RG\Bigr)_{[n]}\le1\qquad\text{for all }n,
\end{equation}
then $G/C_0\pos$ and $R/C_0\pos$.
\end{lemma}
\begin{proof}
The plan is to factor $C_0=GD_2(1-\Gamma)$ with $\Gamma\nn$ and to show that division by $D_2$ preserves nonnegative partial sums at $r$. The reciprocal of $D_2$ has coefficients $e_0=1$ and $e_n=qe_{n-1}-2e_{n-\ell}$, with $e_j=0$ for $j<0$. We show $e_n>e_{n-1}/r$ by induction. First $e_1=q>1/r$. For $1<n<\ell$, $e_n=qe_{n-1}$. For $n\ge\ell$ the induction hypothesis gives $e_{n-\ell}<r^{\ell-1}e_{n-1}$, so $e_n>(q-2r^{\ell-1})e_{n-1}\ge e_{n-1}/r$. Hence $(1-z/r)/D_2\pos$, and
\begin{equation}\label{eq:rule}
 f_{[n]}\ge0\ \text{for all $n$}\quad\Longrightarrow\quad\frac f{D_2}=\frac f{1-z/r}\cdot\frac{1-z/r}{D_2}\nn,
\end{equation}
with strict positivity if moreover $f_0>0$. Now
\[
 C_0=LG+2SR=GD_2(1-\Gamma),\qquad \Gamma=\frac{2S}{D_2}\Bigl(1-\frac RG\Bigr).
\]
The partial sums of $1-R/G$ are nonnegative by \eqref{eq:RG}, so $\Gamma\nn$ by \eqref{eq:rule}, and $\Gamma$ has no constant term. Hence $\Sigma=1/(1-\Gamma)\nn$ with constant term one, and
\[
 \frac G{C_0}=\frac\Sigma{D_2}\pos,\qquad \frac R{C_0}=\frac{R/G}{D_2}\,\Sigma\pos,
\]
by \eqref{eq:rule} applied to $f=1$ and $f=R/G$.
\end{proof}
Nothing else about $G$ is needed: neither the sign of $1/G$ nor anything about $D$, $U$, $V$, $J$ or $w$. The condition $qr\ge1+2r^\ell$ says that $D_2(r)\le0$, so $r$ is at least the smallest positive zero of $D_2$. We take $r$ as small as possible, since then late coefficients are cheap.

\subsection{A test at one point}
The condition \eqref{eq:RG} is about all partial sums. The next proposition replaces it by two inequalities between numbers.
\begin{proposition}\label{prop:test}
Let $r>0$, and suppose that at $r$
\begin{equation}\label{eq:test}
 u+v+2ab\le1,\qquad a+b+2ab+m(u,v)\le1,\qquad m(u,v)=\frac{2uv}{u+v},\quad m(0,0)=0 .
\end{equation}
Then \eqref{eq:RG} holds.
\end{proposition}
\begin{proof}
The plan is to bound the partial sums $\sigma_n$ of $(G-R)/G=1-R/G$ by induction, and to show $0\le \sigma_n\le1$. Put $\kappa_n=(u+v+2ab)_{[n]}$. By the first inequality in \eqref{eq:test}, $0\le\kappa_n\le1$, and $\kappa_n$ is nondecreasing in $n$. Since $G-R=u+v+2ab-2uv$, multiplication by $G=1+(a+b+2ab)-2uv$ and \eqref{eq:prod} give
\begin{equation}\label{eq:weighted}
 \sigma_n=\kappa_n-\sum_{m=1}^n\coef m(a+b+2ab)\,r^m\sigma_{n-m}-2\sum_{m=1}^n\coef m(uv)\,r^m(1-\sigma_{n-m}).
\end{equation}
Suppose the earlier $\sigma_j$ lie in $[0,1]$. Then both sums are nonnegative, so $\sigma_n\le\kappa_n\le1$. For the lower bound we compare $uv$ with $u+v$. Both $u(r)v_{[n]}$ and $v(r)u_{[n]}$ are upper bounds for $(uv)_{[n]}$. If $u+v\ne0$, their average with weights proportional to $v(r)$ and $u(r)$ gives
\[
 (uv)_{[n]}\le\frac{u(r)v(r)}{u(r)+v(r)}\,(u+v)_{[n]}\le\tfrac12m(u,v)\,\kappa_n .
\]
This is trivial if $u=v=0$. As $\sigma_{n-m}\le\kappa_{n-m}\le\kappa_n$, \eqref{eq:weighted} yields $\sigma_n\ge\kappa_n\bigl(1-(a+b+2ab)-m(u,v)\bigr)\ge0$ by the second inequality in \eqref{eq:test}.
\end{proof}
The second inequality tolerates one heavy direction of cross-overlap as long as the other is light. We use $m(u,v)\le\sqrt{uv}\le(u+v)/2$, $m(u,v)\le2\min(u,v)$, and that $m$ is nondecreasing in each variable.

\begin{example}\label{ex:run}
Take $\bits{010}$ against $\bits{011}$ with three letters. Then $a=u=z^2$, $b=v=0$, $R=1$ and $G=1+z^2$. Any $r$ with $D_2(r)\le0$ will do. The smallest positive zero of $D_2=1-3z+2z^3$ is $(\sqrt3-1)/2$, and we take the simpler $r=\frac12$, where $D_2(\frac12)=-\frac14$. There $a=u=\frac14$, and both left sides of \eqref{eq:test} equal $\frac14$. The quotient in \eqref{eq:RG} is
\[
 \frac RG=\frac1{1+z^2}=1-z^2+z^4-z^6+\cdots .
\]
It has negative coefficients, so one cannot argue coefficient by coefficient. But its partial sums at $r$ are $1,1,\frac34,\frac34,\frac{13}{16},\frac{13}{16},\frac{51}{64},\dots$ and stay between $\frac34$ and $1$: each negative term is smaller than the positive one before it. Lemma~\ref{lem:onerad} gives $G/C_0\pos$ and $R/C_0\pos$, although $C_0=1-3z+z^2-z^3$ has two negative coefficients.
\end{example}

For a fair coin the test fails for constant words at every radius allowed in Lemma~\ref{lem:onerad} (for $q\ge3$ it can pass, e.g.\ for $\bits{00}$ against $\bits{01}$). If $A=\bits0^\ell$, $q=2$ and $D_2(r)\le0$, then $r<1$ and $r^\ell\le r-\frac12$, so $(1-r)a(r)=r-r^\ell\ge\frac12$ and $a(r)>1$. It also fails for the short binary words, for a simpler reason: for $q=2$ and $\ell\le4$ the polynomial $1-2z+2z^\ell$ has no positive zero. These two groups are treated in Sections~\ref{sec:constant} and~\ref{sec:short}.

\section{Checking the test}\label{sec:test}
In this section we verify \eqref{eq:RG}, at a radius allowed in Lemma~\ref{lem:onerad}, for every pair of nonconstant words with $a\ne b$, except binary words of length at most four. For all of them but one class of length five we do this through the test \eqref{eq:test} and Proposition~\ref{prop:test}. By Lemma~\ref{lem:onerad} this gives (C$_0$) for these pairs. The point is that heavy overlaps exclude each other. For three or more letters an overlap at shift $j$ is cheap enough that crude bounds suffice. For a fair coin all shifts together weigh about one, and we use the structure of periods.

\subsection{Three or more letters}
Nonconstant words of length two have no self-overlaps, so $a\ne b$ forces $\ell\ge3$.
\begin{lemma}\label{lem:radius3}
Let $q\ge3$, $\ell\ge3$, and let $r$ be the smallest positive zero of $1-qz+2z^\ell$. Then $r\le\kappa$, where $\kappa=\frac{37}{100}$ for $\ell=3$ and $\kappa=\frac{343}{1000}$ for $\ell\ge4$.
\end{lemma}
\begin{proof}
The polynomial is positive at zero, and $1-q\kappa+2\kappa^\ell\le1-3\kappa+2\kappa^\ell\le0$, by substitution for $\ell=3,4$ and since $\kappa^\ell$ decreases in $\ell$.
\end{proof}
So at this radius a shift $j$ contributes at most $\kappa^j$ to $a,b,u,v$, and $qr=1+2r^\ell$ as Lemma~\ref{lem:onerad} requires. The heavy shifts are the short ones, and few of them can occur together. A nonconstant word has no self-overlap at shift one. A nonconstant word with a self-overlap at shift two alternates between two letters and has no self-overlap at an odd shift. Finally, if $\ell\ge3$, then $u$ and $v$ do not both have a term of shift one. Otherwise $A$ and $B$ would be the two alternating words on two letters, which have the same self-overlaps.

Let $I_1,I_2$ be the two left sides of \eqref{eq:test}. Both are nondecreasing in $a,b,u,v$, so we may insert upper bounds. For $\ell=3$ the only shifts are one and two. A nonconstant word has no self-overlap at shift one, so $a,b\le\kappa^2$. At most one of $u,v$ has a term of shift one, so $u,v$ are at most $\kappa+\kappa^2$ and $\kappa^2$ in some order. Then $I_1<0.69$ and $I_2<0.64$. For $\ell\ge4$ put
\[
 \alpha=\frac{\kappa}{1-\kappa}<0.5221,\qquad \beta=\frac{\kappa^2}{1-\kappa}<0.1791 .
\]
Then
\[
 a,b\le\max\Bigl(\frac{\kappa^2}{1-\kappa^2},\frac{\kappa^3}{1-\kappa}\Bigr)<0.1334,
\]
and $u,v$ are at most $\alpha$ and $\beta$ in some order. So $I_1<0.74$ and $I_2<0.66$. This proves (C$_0$) for $q\ge3$ and nonconstant words.

\subsection{The fair coin, long words}
Let $q=2$, let neither word be constant, and let $\ell\ge5$. For a coin an overlap at shift $j$ weighs about $2^{-j}$, all shifts together weigh about one, and the crude bounds above fail. We use instead that \emph{if two words run into each other quickly in both directions, both must repeat with a short period, and a short period leaves room for few other overlaps.} For example, $A=\bits{010010}$ is followed by $B=\bits{100100}$ at shift one, and $B$ by $A$ at shift two:
\[
\begin{array}{r|ccccccccc}
 A&\bits0&\bits1&\bits0&\bits0&\bits1&\bits0\\
 B&&\bits1&\bits0&\bits0&\bits1&\bits0&\bits0\\
 A&&&&\bits0&\bits1&\bits0&\bits0&\bits1&\bits0
\end{array}
\]
The two copies of $A$ are three places apart, so the whole string has period three, and the shifts of all longer overlaps are prescribed modulo three. Here $u=z+z^4$ and $v=z^2+z^5$. This is Lemma~\ref{lem:periods}(3).

\emph{The radius.} Lemma~\ref{lem:onerad} needs $2r\ge1+2r^\ell$, and we want $r$ close to $\frac12$, so that late overlaps stay cheap. A convenient rational choice is
\[
 r=\frac{2^{\ell-1}}{2^\ell-3}>\frac12 .
\]
Since $2r-1=3r/2^{\ell-1}$ and $2r=(1-3/2^\ell)^{-1}$, we have $(2r-1)/r^\ell=3(1-3/2^\ell)^{\ell-1}$. This is at least $2$, by Bernoulli's inequality for $\ell\ge6$ and by substitution for $\ell=5$. Hence $2r\ge1+2r^\ell$, as Lemma~\ref{lem:onerad} requires. From now on $a,b,u,v$ denote values at $r$. We first let $\ell\ge8$, so that $r\le\frac{128}{253}<0.506$. All numerical bounds below are monotone in $r$, and $0.506$ is the worst value.

\emph{Self sums.} An alternating word has self sum at most $r^2/(1-r^2)<0.345$. Any other nonconstant word has least period at least three. If it is three, the periods up to $\ell-2$ are multiples of three by Lemma~\ref{lem:periods}(1), and $\ell-1\ge7$ may be a further one. So the self sum is at most
\[
 \max\Bigl\{\frac{r^3}{1-r^3}+r^7,\ \frac{r^4}{1-r}\Bigr\}<0.158 .
\]

\emph{Cross sums.} Let $i,j$ be the least shifts in $u$ and $v$, where the least shift of a zero polynomial is $+\infty$, and $t=i+j$. So $t=\infty$ if one direction has no overlap, and then $uv=0$. The inequalities below involving $i$, $j$ or $t$ hold also in this case. We prove \eqref{eq:test} in two cases.

\emph{One word is alternating.} The other one is not, since $a\ne b$. So the alternating word is $A$, and $s=2$. If $t<\ell$, then $t$ is even as a period of $A$, which contradicts Lemma~\ref{lem:periods}(3). Hence $t\ge\ell\ge8$. All shifts $n$ in $u$ have the same parity, because $A[n+1]=B[1]$. The same holds for $v$, because $A[\ell-n]=B[\ell]$. If $i$ or $j$ is one, the other is at least seven. Therefore
\[
 u+v\le\max\Bigl\{\frac{r+r^7}{1-r^2},\frac{2r^2}{1-r^2}\Bigr\}<0.70 .
\]
With $2ab<2\cdot0.345\cdot0.158<0.11$ and $m(u,v)\le(u+v)/2<0.35$, the two expressions in \eqref{eq:test} are below $0.81$ and $0.345+0.158+0.11+0.35<0.97$.

\emph{Neither word is alternating.} We claim
\begin{equation}\label{oe:cross}
 u+v<0.93 .
\end{equation}
Then $2ab<0.05$, and the expressions in \eqref{eq:test} are below $0.98$ and $0.316+0.05+0.465<0.84$.

First let $t\le4$. The sequence in Lemma~\ref{lem:periods}(3) has a least period dividing $t$ that is not one or two, so $t\in\{3,4\}$ and the least period is $t$. A shift $n\le\ell-t+1$ in $u$ makes letters at distance $n-i$ agree at $t-1$ consecutive places, so $n\equiv i$ modulo $t$: a copy of $B$ placed $n$ places after $A$ and one placed $i$ places after $A$ agree with the same part of $A$. In the same way $n\equiv j$ for $v$. At most the two shifts $\ell-2,\ell-1\ge6$ are not covered, and
\[
 u+v\le\frac{r^i+r^j}{1-r^t}+2(r^6+r^7)\le\frac{r+r^2}{1-r^3}+2(r^6+r^7)<0.93 .
\]
Now let $t\ge5$. If neither $u$ nor $v$ contains shift one, then $u+v\le(r^2+r^3)/(1-r)<0.79$. If one of them does, say $u$, then $u$ does not contain shift two. Otherwise $A[m+1]=B[m]$ and $A[m+2]=B[m]$ would make $A[2],\ldots,A[\ell]$ equal. Then $A=yx\cdots x$ and $B=x\cdots xy$ with $x\ne y$, and neither word has a period, against $a\ne b$. All shifts in $v$ are at least four, so
\[
 u+v\le\Bigl(r+\frac{r^3}{1-r}\Bigr)+\frac{r^4}{1-r}<0.91 .
\]
This proves \eqref{eq:test} for $\ell\ge8$.

\subsection{The fair coin, lengths five, six and seven}
Now $r$ is $\frac{16}{29}<0.552$, $\frac{32}{61}<0.525$ and $\frac{64}{125}=0.512$. Each overlap is heavier than before, but there are fewer of them. We repeat the steps above with finite sums. Exchanging $\bits0$ and $\bits1$ in both words changes none of $a,b,u,v$, and reversing both words only exchanges $u$ and $v$. The test is symmetric in $u$ and $v$, so we list pairs up to these two operations.

\emph{Self sums.} As before, the periods of a word that is neither constant nor alternating are either multiples of three and possibly $\ell-1$, or at least four. This gives the second and third columns of
\begin{equation}\label{oe:table}
\begin{array}{c|ccc}
 \ell&\text{alternating}&\text{not alternating}&\beta_\ell:=r+r^3+2(r^4+\cdots+r^{\ell-1})\\ \hline
 5&r^2+r^4<0.398&r^3+r^4<0.262&<0.906\\
 6&r^2+r^4<0.352&r^3+r^5<0.185&<0.902\\
 7&r^2+r^4+r^6<0.349&r^3+r^6<0.153&<0.891
\end{array}
\end{equation}
For $\ell=5$ the possible values in the third column are $0,r^4,r^3,r^3+r^4$. The largest one belongs only to $\bits{00100}$ and its complement, and $r^3<0.169$, $r^4<0.093$.

\emph{Neither word alternating, $t\ge4$.} We claim $u+v\le\beta_\ell$. Suppose first that shift one occurs, say in $u$. Then shift two does not occur in $u$, as before, and $v$ starts at shift three or later. If it starts at four or later, the claim is clear. Otherwise $t=4$. Suppose next that shift one does not occur. If shift two occurs at most once, use $r^2+r^3\le r$. Otherwise again $t=4$. So let $t=4$, with $(i,j)=(1,3)$ or $(2,2)$. For $\ell\ge6$ Lemma~\ref{lem:periods}(1) applies to shift three as before. This shift does not occur in $u$, and for $(2,2)$ it does not occur in $v$ either. The claim follows, in the second case from $2r^2\le r+r^3$. For $\ell=5$ both words have period four. Since $a\ne b$, one of them also has period three and is $\bits{00100}$. The other one is a further window of the same sequence, $\bits{01000}$, $\bits{00010}$ or $\bits{10001}$. The cross polynomials are $z+z^4$ and $z^3+z^4$ for the first two, with sum $\beta_5$, and twice $z^2$ for the third.

The self sums are bounded by \eqref{oe:table}, and for $\ell=5$ the smaller one by $0.169$. So the first expression in \eqref{eq:test} is below $0.995$, $0.971$, $0.938$ for $\ell=5,6,7$, and the second one, with $m(u,v)\le\beta_\ell/2$, is below $0.973$, $0.890$, $0.799$.

\emph{Neither word alternating, $t\le3$.} Then $t=3$, since $t=2$ would make both words alternating. Both words are windows of the sequence $\ldots\bits{001001}\ldots$. For $\ell=7$ all its windows have the periods three and six, so $a=b$, which is excluded. For $\ell=6$ the windows $\bits{001001},\bits{010010},\bits{100100}$ have the periods $\{3\},\{3,5\},\{3\}$. So we have the pair in the picture above, with self sums $r^3+r^5$ and $r^3$. Here $u+v=r+r^2+r^4+r^5<0.917$ and $2ab<0.054$, and the two expressions in \eqref{eq:test} are below $0.971$ and $0.843$.

For $\ell=5$ the windows $\bits{00100},\bits{01001},\bits{10010}$ have the periods $\{3,4\},\{3\},\{3\}$. This leaves the pair $A=\bits{00100}$, $B=\bits{01001}$, with
\[
 a=z^3+z^4,\quad b=z^3,\quad u=z+z^4,\quad v=z^2,\qquad G=1+z^4+2z^7,\quad R=1-z-z^2+2z^3 .
\]
Up to the two symmetries, it is the only pair for which \eqref{eq:test} fails: $u+v+2ab=1.036\ldots$. We verify \eqref{eq:RG} directly, with a division lemma that is also useful elsewhere.
\begin{lemma}\label{lem:divide}
Let $A_1,B_1\nn$ be polynomials without constant term and $B_1(r)<1$. Let $f$ be a series with $m\le f_{[n]}\le M$ for all $n$, where $M\ge0$ and $A_1(r)M\le m(1-B_1(r))$. Then the partial sums of $f/(1+A_1-B_1)$ lie in $[0,M/(1-B_1(r))]$.
\end{lemma}
\begin{proof}
Let $\sigma_n$ be these partial sums. Multiplying by the denominator and using \eqref{eq:prod},
\[
 \sigma_n=f_{[n]}-\sum_{j=1}^n(\coef jA_1)r^j\sigma_{n-j}+\sum_{j=1}^n(\coef jB_1)r^j\sigma_{n-j}.
\]
Put $\tau=M/(1-B_1)$ and suppose the earlier $\sigma_j$ lie in $[0,\tau]$. Then $\sigma_n\le M+B_1\tau=\tau$ and $\sigma_n\ge m-A_1\tau\ge0$.
\end{proof}
For the pair, $(G-R)/z=1+z-2z^2+z^3+2z^6$. Its partial sums at $r$ are at least $1+r-2r^2>0.94$ and at most $1+r<1.552$, because $r^3+2r^6<2r^2$. The polynomial $G-1=z^4+2z^7$ has nonnegative coefficients and weight below $0.13$ at $r$. As $0.13\cdot1.552<0.94$, Lemma~\ref{lem:divide} with $A_1=G-1$ and $B_1=0$ shows that the partial sums of $(G-R)/(zG)$ lie in $[0,1.552]$. Those of $(G-R)/G$ are $r$ times these and lie in $[0,0.86]$, which is \eqref{eq:RG}.

\emph{One word alternating.} This word is again $A$. As before $t\ge\ell$, all shifts in $u$ have the same parity, and so have all shifts in $v$. If $\ell=5$ and $B$ is $\bits{00100}$ or its complement, then $B$ begins and ends with a repeated letter. So only overlaps of length one occur, $u,v\le r^4<0.093$, and the two expressions in \eqref{eq:test} are below $0.395$ and $0.962$. In all other cases $a+b<0.57$ and $2ab<0.135$. If $i$ or $j$ is one, the other is at least $\ell-1$. Then $u+v<0.814$, and $m(u,v)\le2\min(u,v)\le2r^{\ell-1}<0.19$. If not, one of them is at least three. Then $u+v<0.57$ and $m(u,v)<0.285$. So the two expressions are below $0.949$ and $0.99$.

This proves \eqref{eq:RG}, and with Lemma~\ref{lem:onerad} the statement (C$_0$), for every pair of nonconstant binary words of length $\ell\ge5$ with $a\ne b$. An independent computation in exact rational arithmetic, for all $7908$ pairs (each unordered pair counted once) of lengths five, six and seven, confirms \eqref{eq:RG}.

\section{Constant words}\label{sec:constant}
In this section one word is constant, and we prove statement (C) of Proposition~\ref{prop:suffice} directly, for every alphabet. For a fair coin the test of Section~\ref{sec:radius} fails for constant words, because they overlap themselves at every shift, and (C$_0$) can be false: it fails for $\bits{000}$ against $\bits{011}$. What helps is that everything is explicit. The self-overlap of a constant word is a geometric sum, and multiplication by $1-z$ collapses it to two terms.

A constant word has the largest possible autocorrelation, so it is Alice's: $A=\bits0^\ell$ with $\ell\ge2$, and $B$ is not constant. Then
\[
 a=z+z^2+\dots+z^{\ell-1},\qquad (1-z)a=z-S .
\]
Call a series $f$ \emph{covered} if $f/(1-z)\nn$, that is, if $f_0+\dots+f_n\ge0$ for all $n$. Sums of covered series are covered, and so is the product of a covered and a nonnegative series. For $1\le i\le j$ the polynomial $z^i-z^j$ is covered: the loss at degree $j$ is paid for by the gain at degree $i$.

The overlaps between $A$ and $B$ are runs of zeros at the ends of $B$. If $B$ begins with $i$ zeros and ends with $k$ zeros, then $u=z^{\ell-i}+\dots+z^{\ell-1}$ and $v=z^{\ell-k}+\dots+z^{\ell-1}$. Let $g$ be the longer and $h$ the shorter of these two sums, so that $u+v=g+h$ and $uv=gh$.
\begin{lemma}\label{lem:overlaps}
$a-z-b\nn$, $a-g\nn$ and $b-h\nn$. Hence $R-1=(a-g)+(b-h)\nn$ and $P-z=(a-z)+(a-g)b+g(b-h)\nn$.
\end{lemma}
\begin{proof}
As $B$ is not constant, $b$ has no term of shift one, and $a$ contains every power $z,\dots,z^{\ell-1}$. If $z^j$ occurs in $h$, then $B$ begins and ends with $\ell-j$ zeros, so $z^j$ occurs in $b$. The two identities follow from $R=1+a+b-g-h$ and $P=a+ab-gh$.
\end{proof}

To get $F$ from \eqref{eq:DUF} we shall divide by $DU$. So we need to know that $DU$, up to a power of $z$, has a positive reciprocal. Write $DU=zD_*$. By \eqref{eq:du} and the lemma, $D_*$ is a polynomial with constant term one.
\begin{lemma}\label{lem:Dstar}
The polynomial $(1-z)-D_*$ is covered. Hence $1/D_*\pos$.
\end{lemma}
\begin{proof}
The plan is to expand $z(1-z)-DU$ into terms that are each covered. Insert $L=(1-z)-z-(q-2)z$ and $(1-z)a=z-S$ in $DU=LP+SR$. After cancellation
\[
 z(1-z)-DU=z(a-z-b)+(zb-S)(a-g)+zg(b-h)+Sh+(1-z)gh+(q-2)zP .
\]
Suppose $b\ne0$, and let $z^j$ be a term of $b$, $j\le\ell-1$. Then $zb-S=z(b-z^j)+(z^{j+1}-z^\ell)$ is covered, and all six terms are covered by Lemma~\ref{lem:overlaps}. If $b=0$, then $h=0$ and $P=a$, and since $a-z=z(a-z^{\ell-1})$ the right side becomes
\[
 (z^2-S)(a-z^{\ell-1})+S(g-z^{\ell-1})+(q-2)za .
\]
The first term is covered, because $z^2-S=z^2(1-z^{\ell-2})$ is covered and $a-z^{\ell-1}\nn$. For $q=2$ the second term is nonnegative. Indeed, if the first and the last letter of $B$ were equal, $B$ would overlap itself at shift $\ell-1$, against $b=0$. So they differ, one of them is $\bits0$, and $z^{\ell-1}$ occurs in $g$. For $q\ge3$ the term $(q-2)z^2$ of $(q-2)za$ pays for $-Sz^{\ell-1}$. So $z\bigl((1-z)-D_*\bigr)$ is covered, and we may cancel $z$. Finally let $\psi=\bigl((1-z)-D_*\bigr)/(1-z)$. Then $\psi\nn$ has no constant term, and $1/D_*=\frac1{1-z}\cdot\frac1{1-\psi}\pos$.
\end{proof}

\begin{proposition}\label{prop:constant}
If one word is constant, then $R/T\pos$ and $F\pos$.
\end{proposition}
\begin{proof}
By Lemma~\ref{lem:overlaps}, $R\succeq1$, and $1/T=\frac1D\cdot\frac1{1-Z-UV}\pos$ by Corollary~\ref{cor:circle}. So $R/T\pos$. Dividing \eqref{eq:DUF} by $DU=zD_*$ gives
\[
 F=\frac1{D_*}\Bigl(\frac Pz+z^{\ell-1}R\,\frac JT\Bigr).
\]
The bracket is nonnegative with constant term one, as $P/z\succeq1$ and $J/T\succeq1$ by Proposition~\ref{prop:J}. So $F\pos$ by Lemma~\ref{lem:Dstar}.
\end{proof}
For $\mathrm{HH}$ against $\mathrm{HT}$ we have $D_*=1-z$, $P=z$ and $R=1$, so $F=\frac1{1-z}\bigl(1+z\,J/T\bigr)$. With $J/T=1+2z^3+2z^4+\cdots$ this is $1+2z+2z^2+2z^3+4z^4+6z^5+\cdots$, the margin of Table~\ref{tab:wins} up to degree six.

\section{Short binary words, and the end of the proof}\label{sec:short}
In this section $q=2$, neither word is constant, and $\ell\in\{3,4\}$. For $\ell\le2$ two nonconstant words have no self-overlaps and the autocorrelations are equal. Here no radius exists for Lemma~\ref{lem:onerad}, but there are only finitely many pairs, and for each of them the quotients in (C$_0$) are explicit. One pair is a true exception and needs one more term of the margin.

Complementing both words, or reversing both, changes neither the counts nor $a$, $b$ and the set $\{u,v\}$, and $G$, $R$ and $C_0$ depend only on these. A nonconstant word of length three or four has at most one proper self-overlap. So we may take $A=\bits{010}$ for $\ell=3$ and $A\in\{\bits{0010},\bits{0110},\bits{0101}\}$ for $\ell=4$. Table~\ref{tab:short} lists all opponents with smaller autocorrelation, grouped by the overlap polynomials, which agree within each row. We use the abbreviations
\[
 d=(1-z)^2,\quad e=1-z-2z^3,\quad Y=1-z-z^2-2z^4,\quad c=(1-z)^3-z^3(1-2z+2z^2).
\]
\begin{table}[ht]
\centering\small
\renewcommand{\arraystretch}{1.25}
\setlength{\tabcolsep}{4pt}
\begin{tabular}{@{}llll@{}}
\toprule
$A$ & $B$ & $G/C_0$ & $R/C_0$\\
\midrule
$\bits{010}$&$\bits{001},\bits{100}$&$(1+z+2z^2)/e$&$1/e$\\
$\bits{010}$&$\bits{011},\bits{110}$&$(1+z^2)/d$&$1/d$\\
\midrule
$\bits{0010}$&$\bits{0001}$&\multirow{2}{*}{$(1+z+z^2+2z^3)/Y$}&\multirow{2}{*}{$1/Y$}\\
$\bits{0110}$&$\bits{0011},\bits{1100}$&&\\
$\bits{0010}$&$\bits{0011},\bits{0111},\bits{1110}$&\multirow{2}{*}{$\dfrac{1+z^3}{(1-z)(1-z-z^2)}$}&\multirow{2}{*}{$\dfrac1{(1-z)(1-z-z^2)}$}\\
$\bits{0110}$&$\bits{0111},\bits{1110}$&&\\
$\bits{0010}$&$\bits{1000}$&$\dfrac{1+z}{1-z}+\dfrac{2z^2(1+z)}{(1-z)Y}$&$\dfrac1{1-z}+\dfrac zY+\dfrac{2z^4}{(1-z)Y}$\\
$\bits{0010}$&$\bits{1100}$&$((1-z)+z^2)/c$&$(1-z)/c$\\
$\bits{0110}$&$\bits{0001},\bits{1000}$&$\dfrac{1+z+z^2+2z^3+2z^4}{1-z-z^2-2z^5}$&$\dfrac{1+z}{1-z-z^2-2z^5}$\\
\midrule
$\bits{0101}$&$\bits{0001},\bits{0111}$&$(1+z^2)/((1-z)e)$&$1/((1-z)e)$\\
$\bits{0101}$&$\bits{0010},\bits{1011}$&$\dfrac{1+z^2+z^3+2z^5}{d-z^3-2z^6}$&$\dfrac{(1-z)+z^2}{d-z^3-2z^6}$\\
$\bits{0101}$&$\bits{0011}$&\multicolumn{2}{l}{exception, see below}\\
$\bits{0101}$&$\bits{0100},\bits{0110},\bits{1001},\bits{1101}$&$(1+z^2+z^3)/(d-z^3)$&$1/(d-z^3)$\\
$\bits{0101}$&$\bits{1000},\bits{1100},\bits{1110}$&$(1+z)(1+2z^2+2z^4)/e$&$(1+z+2z^2)/e$\\
\bottomrule
\end{tabular}
\par\medskip
\caption{The quotients of (C$_0$) for nonconstant binary words of length three and four.}\label{tab:short}
\end{table}

\begin{lemma}\label{lem:short}
In every row of Table~\ref{tab:short} except $\bits{0101}$ against $\bits{0011}$, both quotients are strictly positive.
\end{lemma}
\begin{proof}
Each entry is checked by substituting the overlap polynomials into $G$, $R$ and $C_0=LG+2SR$. Positivity can then be read off. A denominator of the form $1-f$ with $f\nn$ without constant term has a nonnegative reciprocal with constant term one, and $1/(1-z)$, $1/d$, $1/e$, $1/Y$ and $1/(1-z-z^2)$ are strictly positive. This covers every row except three. For $c$ write $1/c=(1-z)^{-3}/(1-z^3m)$ with $m=(1-2z+2z^2)/(1-z)^3=1/(1-z)+z^2/(1-z)^3\nn$, so that $(1-z)/c=(1-z)^{-2}/(1-z^3m)\pos$. For $d-z^3-2z^6$ expand around $d$: $1/(d-z^3-2z^6)=d^{-1}/\bigl(1-(z^3+2z^6)/d\bigr)$, and $(1-z)/d=1/(1-z)\pos$. The same expansion around $d$ handles $1/(d-z^3)=d^{-1}/(1-z^3/d)$.
\end{proof}

\subsection{The exception: \texorpdfstring{$\bits{0101}$}{0101} against \texorpdfstring{$\bits{0011}$}{0011}}
This is the most delicate pair. Here $a=P=z^2$, $b=u=v=0$ and $G=R=1+z^2$. Put $\eta=1-z-z^3$. Then $D=\eta^2$, so $R/D\pos$ and $R/T=(R/D)/(1-Z-UV)\pos$. But $G/C_0=R/C_0=1/(1-2z+2z^4)$ has negative coefficients, the first at degree $18$. So (C$_0$) is false, and we prove $F\pos$ directly. Direct substitution gives $DV=z^4G$, $DU=z^2((1-z)^2+z^4)$ and $D^2Z=z^8$. Hence $\Theta=UV+Z=z^6/D+2z^8/D^2\nn$ and $T=D(1-\Theta)$. In $F/G$ the numerator $1-2z^6/D$ is the obstruction. We split off the visibly positive part $5/(6D)$. What remains is a bracket whose second summand has just six negative coefficients, and the first summand $1/D$ pays for them:
\begin{equation}\label{eq:last}
 \frac FG=\frac{1-2z^6/D}{D(1-\Theta)}
 =\frac{5}{6D}+\frac{1}{6(1-\Theta)}
 \left(\frac1D+z^6\frac{-7+10z^2/D}{D^2}\right).
\end{equation}
To check the last step, multiply by $6D(1-\Theta)$. Both sides become $6-12z^6/D$. We show that the bracket is nonnegative. Put $T_j=(-7+10z^2/D)/\eta^j$. As $\eta T_j=T_{j-1}$, each row of the following table arises from the row above by adding the entries one and three places back in the current row.
\[
\begin{array}{c|rrrrrrrrr}
j\backslash n&0&1&2&3&4&5&6&7&8\\ \hline
0&-7&0&10&20&30&60&110&180&300\\
1&-7&-7&3&16&39&102&228&447&849\\
2&-7&-14&-11&-2&23&114&340&810&1773\\
3&-7&-21&-32&-41&-39&43&342&1113&2929\\
4&-7&-28&-60&-108&-175&-192&42&980&3717
\end{array}
\]
Row $0$ is nonnegative from degree one on. Every other row ends in three positive entries, so the recurrence keeps it positive from there on. Thus $T_4$ has exactly the six negative coefficients shown. In the bracket they occur at degrees six to eleven, where $1/D=\eta^{-2}$ has the coefficients $30,50,81,130,208,330$. These are larger in absolute value. So \eqref{eq:last} is strictly positive, and $F=G\cdot(F/G)\pos$.

\subsection{Proof of Theorem~\ref{thm:main}}
For equal autocorrelations \eqref{eq:order} gives $p_A(n)=p_B(n)$ at every length. Otherwise we verify the hypotheses of Proposition~\ref{prop:suffice}. Statement (A) is Proposition~\ref{prop:J}, and (B) is Theorem~\ref{thm:lead}, for every pair. For (C) there are three cases. If one word is constant, use Proposition~\ref{prop:constant}. If neither word is constant and $q\ge3$, or $q=2$ and $\ell\ge5$, Section~\ref{sec:test} gives \eqref{eq:RG} at a radius allowed in Lemma~\ref{lem:onerad}, hence (C$_0$), and (C) follows with $J/T\nn$ from Proposition~\ref{prop:J}. If $q=2$ and $\ell\in\{3,4\}$, use Lemma~\ref{lem:short} and the exception above.\qed

\smallskip
For $\bits{010}$ against $\bits{011}$ the second row of the table gives $G/C_0=(1+z^2)/(1-z)^2$ and $R/C_0=1/(1-z)^2$, so Bob's margin satisfies $M_B\succeq F\succeq G/C_0=1+2z+4z^2+6z^3+\cdots$.

\section{Every letter law: both chances stay below one half}\label{sec:laws}
For letters of unequal probability the ordering in Theorem~\ref{thm:main} can fail (Section~\ref{sec:changes}). The bound one half survives. This section states the result and outlines its proof. Appendix~\ref{gl:proof} gives the full proof. Section~\ref{gl:scripts} links to the programs for the finite checks and gives the commands to run them.

\begin{theorem}\label{thm:alllaws}
Let the letters be independent with any common law on a finite alphabet, all letter probabilities positive. Let $A\ne B$ be words of equal length $\ell\ge2$ and equal probability. Then $p_A(n)<\frac12$ and $p_B(n)<\frac12$ for every $n$.
\end{theorem}
For $\ell=1$ the statement fails for two letters of probability $\frac12$ each: then $A=x$ and $B=y$ give $p_A(1)=p_B(1)=\frac12$. For uniform letters and unequal autocorrelations the theorem follows from Theorem~\ref{thm:main}. In the equal case exchangeability and a positive tie probability suffice, as in the reduction below.

\subsection{Why the general case is harder}
In the uniform case an overlap at shift $j$ weighs $q^{-j}$ relative to the word. Under a biased law a likely letter makes overlaps heavy. A long run of a likely letter $\mathtt T$ is the worst case: if $A=\mathtt T^iY$ and $B=Y\mathtt T^i$, then $B$ follows $A$ after $i$ letters $\mathtt T$, and this cross-overlap weighs nearly one when $\mathtt T$ is very likely. Such pairs are called \emph{slides}. The proof divides the pairs according to how close they are to these bad configurations, and for each class it finds a version of the comparison at one radius that has room.

\subsection{Tools}
The proof uses the identities of Section~\ref{sec:renewal} with $\gamma=1$, and five tools.

\emph{Reduction.} By \eqref{eq:margin}, $M_B=G/C_0+2S(R/C_0)(J/Q)y$. Moreover $1/Q=(1/C_0)(1-Z+UV)K_0$, and \eqref{eq:H} gives $(1-Z+UV)K_0=(1+UVH^2)/(1-UVH^2)\nn$. So it suffices to prove the \emph{$C_0$ signs}
\[
 \frac G{C_0}\pos,\qquad \frac R{C_0}\nn,\qquad \frac{1-a+b}{C_0}\nn,\qquad \frac{1+a-b}{C_0}\nn,
\]
the last two for Bob's and Alice's margin. If $a=b$ the theorem is trivial: the win probabilities are equal by Proposition~\ref{prop:exch}, and a tie has positive probability. Indeed both scores vanish on a constant string $x^n$ with $x^\ell\notin\{A,B\}$, and, if both words are constant, on a string that alternates their two letters. From now on $a\ne b$.

\emph{Lemma P: $G$ comes for free.} If $R/C_0\nn$ has infinitely many positive coefficients, then $G/C_0\pos$. Indeed, the identity $C_0=LG+2SR$ says $(1-z)\,G/C_0=1-2S\,R/C_0$, so the coefficients of $G/C_0$ never increase. By Lemma~\ref{lem:one}, $D$ has no zero in the closed unit disc. There also $|Z-UV|\le(1-\theta)^2+\theta^2<1$ by the same lemma, so $C_0=D(1-Z+UV)$ has no zero either. Hence these coefficients tend to zero, and as they never increase, they stay nonnegative. They are strictly positive because the decrease never stops.

\emph{Lemma E: one radius.} This is Lemma~\ref{lem:onerad} with more freedom. If $C_0=LG_0+2S\Psi$ with $G_0(0)=1$, and the partial sums of $\Psi/G_0$ at a radius $r$ are at most some $\hat Y>0$, where $r\ge1+2\pi\hat Yr^\ell$, then $f/C_0\nn$ for every $f$ for which $f/G_0$ has nonnegative partial sums at $r$. With $G_0=G$, $\Psi=R$ and $\hat Y=1$ this is the comparison of Section~\ref{sec:radius}. For slides a different $G_0$ makes the small number $1-t^i$, with $t$ the probability of $\mathtt T$, appear as an explicit factor.

\emph{Extension.} Letters that occur in neither word only lower the weights. If both words use letters of total probability $\sigma<1$, let $C_0'$ be $C_0$ for the law renormalized on these letters, taken in the variable $\sigma z$. Then $C_0=C_0'-(1-\sigma)zG$, so $f/C_0=(f/C_0')/\bigl(1-(1-\sigma)z\,G/C_0'\bigr)$, and as $G/C_0'\pos$ is one of the $C_0$ signs, every $C_0$ sign carries over from the renormalized law, although the win probabilities themselves need not be those of the renormalized game. For example, $\bits{010}$ and $\bits{011}$ have equal probability only if $p_0=p_1$, and then their $C_0$ signs are those of the fair coin.

\emph{The key fact.} The following estimate is what makes biased letters manageable: however likely a letter is, a nonconstant word cannot accumulate much self-overlap.
\begin{lemma}\label{lem:third}
If $X$ is not constant, then $o_{XX}(1)\le\frac13$ under every letter law.
\end{lemma}
\begin{proof}[Idea of the proof]
Let $d_1<d_2<\cdots$ be the shifts of $X$. The weight at $d_{i+1}$ is the weight at $d_i$ times the weight of the last $d_{i+1}-d_i$ letters of the border of length $\ell-d_i$. If these letters are all equal, the border is a constant run. A word with two different letters weighs at most $\frac14$. So the weights decrease at least by the factor $\frac14$ from one shift to the next. The only exception is a final stretch of borders that are constant runs. A separate estimate shows that this whole stretch weighs at most a quarter of the weight before it, or at most $\frac14$ if it is everything. Hence $o_{XX}(1)\le\frac14+\frac1{16}+\cdots=\frac13$.
\end{proof}
Constant words need a separate bound. For words with a single exceptional letter and for slides, the self-overlap bound alone does not control the cross-overlaps. These words form the special classes below.

\subsection{The classes}
Every pair with $a\ne b$ falls into exactly one of the following classes, by successive exclusion. Here a \emph{slide} is a cross-overlap whose new letters are all equal. It is \emph{pure} if $A=\mathtt T^iY$ and $B=Y\mathtt T^i$. In the table, \emph{the one-point test} is the test of Proposition~\ref{prop:test} at a radius $r>1$ with $1-r+2\pi r^\ell\le0$, together with a third inequality $a+b+ab+uv+\max(a,b)\le1$ that controls the quotients $(1\mp(a-b))/D$. These serve as well as the last two $C_0$ signs, since $J/Q=(J/D)K_0$ with $K_0\nn$. Section~\ref{gl:transfer} proves this form of the test.
\begin{center}
\small
\renewcommand{\arraystretch}{1.2}
\begin{tabular}{@{}>{\raggedright\arraybackslash}p{3.1cm}>{\raggedright\arraybackslash}p{7.7cm}>{\raggedright\arraybackslash}p{3.2cm}@{}}
\toprule
class & method & proof\\
\midrule
(C) one constant word & Multiply by $1-p_xz$ to reduce the geometric sum. Use Lemma E with $\hat Y=1$ and $J/Q\succeq1$ as in Proposition~\ref{prop:J}. For short words see Sections~\ref{gl:diffcounts} and~\ref{gl:shortC}. & hand, exact fractions\\
(O) $\ell-1$ copies of $\mathtt T$ in at least one word, in both if $\ell\le6$ & For two words of the form $\mathtt T^iX\mathtt T^m$, $X\ne\mathtt T$ a letter, the overlaps are geometric sums in $tz$. Choose $\beta$ with $(1-\beta z)/C_0\nn$ and count. For other opponents use the one-point test. & hand\\
(P) pure slide, $\ell\ge4$ & Factor out $1-t^i$ and use Lemma E. The shifts control the remaining overlaps. Check the final inequalities in $t$ on intervals. & hand and computer\\
(I) impure slide, $\ell\ge7$ & Since $t\le\frac12$, apply the argument for $\mathrm N_0$ or split the one-point test by period. & hand, exact fractions\\
($\mathrm N_0$) none of these, $\ell\ge7$ & Small $\pi$ keeps $r$ close to one. Lemma~\ref{lem:third} and its refinements then give the one-point test. & hand\\
$\ell\le6$, remaining pairs & Reduce to a coin or subdivide boxes of letter probabilities. & computer, partly hand\\
\bottomrule
\end{tabular}
\end{center}

\subsection{What the computer does}
The four main computer checks are listed below. They use exact rational arithmetic or fixed-point arithmetic with rigorous error bounds.
\begin{itemize}
\item \emph{Pure slides.} The reduction leaves inequalities in one variable, the probability of $\mathtt T$. For $15$ classes, cells covering $(0,1)$ certify these inequalities at each length $9\le\ell\le40$ and in one run for all $\ell\ge41$ ($49{,}622$ cells). For $4\le\ell\le8$ the check runs pattern by pattern ($838$ classes, $33{,}538$ cells).
\item \emph{The biased coin, $\ell=4,5,6$, without slide.} The one-point test is checked on intervals of the bias in exact arithmetic. On the few intervals it leaves open, a root estimate with Taylor models in the bias and outward rounding certifies the required signs. The pair $\bits{0011}$ against $\bits{0101}$ near the fair coin has an exact factorization by hand.
\item \emph{Two letters with different counts.} Such words have equal probability only if the two letters are equally likely, so any $C_0$ signs established together for the fair coin carry over by the extension. For such nonconstant pairs up to length six, the program certifies the $C_0$ signs except for three pairs treated by hand. Section~\ref{gl:diffcounts} adapts the argument of Section~\ref{sec:constant} to constant words.
\item \emph{Three or more letters, $\ell\le6$.} A branch-and-bound over boxes of letter probabilities checks the one-point test for every pattern not covered by the classes above, about $1.4$ million patterns at $\ell=6$. None fails.
\end{itemize}
Smaller checks in exact rational arithmetic, by the scripts \texttt{implib.py} and \texttt{constshort.py}, verify the constants for impure slides and for short constant words. Section~\ref{gl:complete} lists the cases and where each is proved.

\section{Winning by a margin}\label{sec:margin}
Bob wins more often. As both players have the same mean score, Alice's average margin, given that she wins, is then larger than Bob's. In this section we prove a stronger statement for every letter law: as long as Bob has not been behind, Alice's winning margin $(N_A-N_B)^+$, which is zero on a loss or a tie, is a mean-preserving spread of Bob's $(N_B-N_A)^+$. The proof needs only \eqref{eq:wins} and the nonnegativity of $x$ and $y$. We work in the setting of Section~\ref{sec:renewal}. For $m\ge0$ let
\[
 g_m(n)=\EE(N_A-N_B-m)^+-\EE(N_B-N_A-m)^+
\]
compare the expected excess of the two winning margins over $m$, where a loss or a smaller win counts as zero. Thus $g_0(n)=\EE N_A-\EE N_B=0$, and $g_1(n)=p_B(n)-p_A(n)$, because $(k-1)^+=k^+-\mathbf1_{k\ge1}$ for integers $k$.

\begin{lemma}\label{lem:excess}
For every letter law and every integer $m\ge1$,
\begin{equation}\label{eq:excess}
 \sum_{n\ge0}\gamma^ng_m(n)z^n=(W_B-W_A)\sum_{i=0}^{m-1}x^iy^{m-1-i}.
\end{equation}
\end{lemma}
\begin{proof}
As in \eqref{eq:wins}, the strings with $N_B-N_A\ge k$, $k\ge1$, have the series $\frac{SR}{LD}(K_{k-1}-K_k)=\frac{SR}{LQ}y^{k-1}(1-y)$. Since $(j-m)^+$ is the number of $k$ with $m<k\le j$, we sum over $k>m$. The sum telescopes once more, and $\EE(N_B-N_A-m)^+$ has the series $\frac{SR}{LQ}\,y^m$. For Alice we get $\frac{SR}{LQ}\,x^m$. The difference is $\frac{SR}{LQ}(x-y)\sum_{i}x^iy^{m-1-i}$, and $\frac{SR}{LQ}(x-y)=W_B-W_A$.
\end{proof}

\begin{theorem}\label{thm:convex}
Let $p_A(i)\le p_B(i)$ for every $i\le n$. Then
\begin{equation}\label{eq:stoploss}
 \EE(N_A-N_B-m)^+\ \ge\ \EE(N_B-N_A-m)^+\qquad(\text{integers }m\ge0),
\end{equation}
with equality for $m=0$. Equivalently, $\EE f((N_A-N_B)^+)\ge\EE f((N_B-N_A)^+)$ for every convex $f$ on $\{0,1,2,\dots\}$. In particular
\[
 \EE\bigl[(N_A-N_B)^2;\,N_A>N_B\bigr]-\EE\bigl[(N_B-N_A)^2;\,N_B>N_A\bigr]\ \ge\ 2\bigl(p_B(n)-p_A(n)\bigr).
\]
\end{theorem}
\begin{proof}
The series $x=UH$ and $y=VH$ are nonnegative. So by \eqref{eq:excess}, $\gamma^ng_m(n)$ is a combination of the numbers $\gamma^i(p_B(i)-p_A(i))$, $i\le n$, with nonnegative coefficients. This is \eqref{eq:stoploss}. For convex $f$ we write $f$ as a linear function plus a nonnegative combination of the hinge functions $(k-j)^+$, because convexity means that the second differences are nonnegative. We may assume $f(0)=0$. Then $f(k)=f(1)\,k+\sum_{j\ge1}c_j(k-j)^+$ with $c_j=f(j+1)-2f(j)+f(j-1)\ge0$. As $g_0=0$, the difference of the two expectations is $\sum_{j\ge1}c_jg_j(n)\ge0$. For $f(k)=k^2$ all $c_j=2$, and $g_1=p_B-p_A$. Conversely, $f(k)=(k-m)^+$ is convex.
\end{proof}

In other words, Alice's winning margin is then a mean-preserving spread of Bob's. For $\bits{000}$ against $\bits{010}$ in four tosses, Bob wins on the four strings $\bits{0010},\bits{0100},\bits{0101},\bits{1010}$, always by one point. Alice wins only on $\bits{0000},\bits{0001},\bits{1000}$, but on the first by two. The distributions of the two margins are as follows.
\begin{center}
\small
\begin{tabular}{lccccc}
\toprule
 & $0$ & $1$ & $2$ & mean & second moment\\
\midrule
Alice, $(N_A-N_B)^+$ & $13/16$ & $2/16$ & $1/16$ & $4/16$ & $6/16$\\
Bob, $(N_B-N_A)^+$ & $12/16$ & $4/16$ & $0$ & $4/16$ & $4/16$\\
\bottomrule
\end{tabular}
\end{center}
Take the mass $2/16$ from the value $1$ in Bob's line, and put one half of it at $0$ and the other half at $2$. The mean stays the same, and the result is Alice's line. This is what \emph{spread} means.

The hypothesis on all lengths $i\le n$ is needed. Let $A=\mathrm{HTTTTH}$, $B=\mathrm{TTHHTT}$ and $\PP(\mathrm H)=\frac15$. After Alice has led at ten tosses, Bob wins more often at fourteen, and there only Bob can win by three points. If Bob leads from the start, large wins come to Alice first.

\begin{corollary}\label{cor:convex}
Assume the hypotheses of Theorem~\ref{thm:main} with unequal autocorrelations, and put $n_0=\ell+s$. Let $d\ge1$ be the smaller of the orders of $U$ and $V$, the length of the shortest continuation in which the same word is hit twice in a row.
\begin{enumerate}
\item For integers $m\ge1$ we have $g_m(n)=0$ if $n<n_0+(m-1)d$ and $g_m(n)>0$ otherwise.
\item For integers $k\ge2$, winning by at least $k$ points is equally likely for both players if $n<n_0+(k-2)d$, and strictly more likely for Alice if $n_0+(k-2)d\le n<n_0+(k-1)d$.
\end{enumerate}
\end{corollary}
\begin{proof}
(1) The coefficients of $W_B-W_A$ vanish below $n_0$ and are positive from $n_0$ on. The second factor in \eqref{eq:excess} is nonnegative and has order exactly $(m-1)d$, as it contains $x^{m-1}$ and $y^{m-1}$.
(2) From $\mathbf1_{j\ge k}=(j-k+1)^+-(j-k)^+$ we get $\PP(N_B-N_A\ge k)-\PP(N_A-N_B\ge k)=g_k(n)-g_{k-1}(n)$. Use (1).
\end{proof}

Table~\ref{tab:onset} shows the second part for $\bits{010}$ against $\bits{011}$. Here $n_0=5$ and $d=2$, because $\bits{010}$ can be hit again after two letters. A new line starts every two letters, and it starts with a win for Alice. Her advantage at a fixed margin need not last: from eleven tosses on Bob is ahead also in wins by two or more, as far as the table goes. Every column adds up to zero, because both players have the same mean.
\begin{table}[ht]
\centering\small
\begin{tabular}{crrrrrrrr}
\toprule
$n$ & $5$ & $6$ & $7$ & $8$ & $9$ & $10$ & $11$ & $12$\\
\midrule
$k=1$ & $1$ & $4$ & $10$ & $20$ & $35$ & $59$ & $105$ & $204$\\
$k=2$ & $-1$ & $-4$ & $-9$ & $-14$ & $-14$ & $-3$ & $21$ & $52$\\
$k=3$ & $0$ & $0$ & $-1$ & $-6$ & $-20$ & $-49$ & $-97$ & $-164$\\
$k=4$ & $0$ & $0$ & $0$ & $0$ & $-1$ & $-7$ & $-28$ & $-84$\\
$k=5$ & $0$ & $0$ & $0$ & $0$ & $0$ & $0$ & $-1$ & $-8$\\
\bottomrule
\end{tabular}
\par\medskip
\caption{The number of strings on which Bob wins by at least $k$ points, minus the number on which Alice does, for $\bits{010}$ against $\bits{011}$ and a fair coin.}\label{tab:onset}
\end{table}

\section{Long strings}\label{sec:long}
At the first length where the game is uneven only the first differing overlap matters. In the long run all overlaps count, each with its full weight. This section finds the leading asymptotics of both win probabilities and of the lead, for every letter law. They show that the bound one half has room in the long run, and they decide who leads eventually, which Section~\ref{sec:changes} needs. Let $\gamma=1$ and write $a(1)$, $R(1)$, and so on for values at $z=1$. We keep the standing assumptions of Section~\ref{sec:renewal}: positive letter probabilities and $\PP(A)=\PP(B)=\pi$. No further condition on the letter law is needed. We write $\cpi=3.14\ldots$ for the circle constant, since $\pi$ is the word probability.

\begin{theorem}\label{thm:long}
Let $a\ne b$. Then $R(1)>0$ and $|a(1)-b(1)|<1$, and as $n\to\infty$
\begin{equation}\label{eq:long}
 \tfrac12-p_B(n)=\frac{1-a(1)+b(1)}{4\sqrt{\cpi\,\pi R(1)\,n}}+O\bigl(n^{-3/2}\bigr),\qquad
 \tfrac12-p_A(n)=\frac{1+a(1)-b(1)}{4\sqrt{\cpi\,\pi R(1)\,n}}+O\bigl(n^{-3/2}\bigr).
\end{equation}
If $a-b$ has a zero of order $m\ge0$ at $z=1$, then
\begin{equation}\label{eq:longm}
 p_B(n)-p_A(n)=\binom{2m}{m}\frac{(a-b)^{(m)}(1)}{4^{m}\cdot2\sqrt{\cpi\,\pi R(1)}}\;n^{-m-1/2}+O\bigl(n^{-m-3/2}\bigr).
\end{equation}
\end{theorem}

The formulas have a simple reading. The score behaves like a random walk whose variance grows like $2\pi R(1)\,n$, so a tie has probability about $1/(2\sqrt{\cpi\,\pi R(1)\,n})$. This is exactly the sum of the two leading terms in \eqref{eq:long}. The players share the loss from ties, and they share it in the ratio $1-a(1)+b(1)$ for Bob to $1+a(1)-b(1)$ for Alice. The player with the heavier self-overlaps bears the larger part.

So for every letter law both win probabilities are below $\frac12$ for all large $n$, and the probability of a tie is of order $n^{-1/2}$. The lead eventually has the sign of $a(1)-b(1)$, or of the first nonzero derivative of $a-b$ at $1$. So it changes sign only finitely often; Section~\ref{sec:changes} bounds the number of changes in terms of $\ell$. By Proposition~\ref{prop:first} it starts with the sign of $c$, so the number of changes is odd if the two signs differ and even if they agree. For uniform letters $a(1)-b(1)=q^{-\ell}([A\mid A]_q-[B\mid B]_q)$, in accordance with Theorem~\ref{thm:main}, and the leading terms in \eqref{eq:long} are due to Janson, Nica and Segert \cite[Theorem~1.1]{JNS}. For $\mathrm{HH}$ against $\mathrm{HT}$ the lead is $1/(2\sqrt{\cpi n})+O(n^{-3/2})$, as in \cite[\S4.1]{Segert}. For $100$ tosses the leading terms in \eqref{eq:long} give $0.4859$ for Bob and $0.4577$ for Alice. The exact values in the introduction differ from them by less than $10^{-3}$.

\smallskip
The proof determines the singularity of $M_B$ that is closest to the origin. We show that it is the point $z=1$, where $M_B$ behaves like $(1-z)^{-1/2}$, and that there is no other singularity on the unit circle. The four lemmas prepare this. Throughout $a\ne b$.

\begin{lemma}\label{lem:one}
The series $U,V,F_{AB},F_{BA}$ are analytic on a disc $|z|<1+\varepsilon$. There is $0<\theta<1$ with $U(1)=V(1)=\theta$ and $F_{AB}(1)=F_{BA}(1)=1-\theta$. Moreover $D(1)\theta=\pi R(1)$, $D(1)>0$ and $R(1)>0$.
\end{lemma}
\begin{proof}
The coefficients are probabilities. The next $\ell$ letters spell $A$ with probability $\pi>0$, independently of the past, so a further hit occurs almost surely. Hence $U(1)+F_{AB}(1)=1$ and $V(1)+F_{BA}(1)=1$. The series are rational and bounded on $|z|<1$, so they have no pole in $|z|\le1$. In the string $AB$ some hit of $A$ is followed by a hit of $B$, so $F_{AB}\ne0$, and likewise $F_{BA}\ne0$.

The function $\nu=(1-U)(1-V)-Z$ satisfies $D\nu=1-z$ and $\nu(1)=0$. So $\nu=(1-z)\nu_1$ and $D\nu_1=1$ near the closed disc, and $D$ has no zero there. As $D(0)=1$, $D(1)>0$. Now $U-V=(1-z)(a-b)/D$ vanishes at $1$, and $DU=LP+SR$ gives $D(1)\theta=\pi R(1)$. If $\theta$ were zero, then $U=V=0$ and $a=b$.
\end{proof}

\begin{lemma}\label{lem:aper}
$|U(z)V(z)|^{1/2}+|Z(z)|^{1/2}<1$ for $|z|\le1$, $z\ne1$.
\end{lemma}
\begin{proof}
We have $|F_{XY}(z)|\le F_{XY}(1)$, so the left side is at most $\theta+(1-\theta)$, with strict inequality if one of the four bounds is strict. For $|z|<1$ this is clear. Let $|z_0|=1$, $z_0\ne1$, and suppose that all four are equalities. Then for each pair $XY$ the number $z_0^g$ is the same for all gaps $g$ that occur between a hit of $X$ and a next hit of $Y$. We contradict this with strings in which one gap grows while all other hits stay where they are.

Some letter $y$ satisfies $y^\ell\notin\{A,B\}$, since otherwise $A$ and $B$ are constant and $a=b$. Consider the strings $A\,y^mB$ with $m\ge\ell$. A hit lies in $Ay^{\ell-1}$ or in $y^{\ell-1}B$. So the sequence of hits does not depend on $m$, and neither do the gaps, except for one, which grows by one if $m$ does. The product of the numbers $z_0^g$ over all gaps is $z_0^{\ell+m}$, and by assumption it does not depend on $m$. Hence $z_0=1$, a contradiction.
\end{proof}

\begin{lemma}\label{lem:closed}
Put $Q_+=L\bigl(2G-1+(a-b)^2\bigr)+4SR$. Then $Q^2=L\,Q_+$, and $Q_+$ has no zero in $|z|\le1$. Moreover $Q_+(0)=1$ and $Q_+(1)=4\pi R(1)$.
\end{lemma}
\begin{proof}
Let $P'=b+ab-uv$, so $DV=LP'+SR$ and $G=1+P+P'$. From $K_0=H/(1-xy)$ and \eqref{eq:H} one finds $K_0^{-2}=(1+UV-Z)^2-4UV$. With $Q=D/K_0$ and \eqref{eq:C},
\[
 Q^2=C_0^2-4\,DU\cdot DV=(LG+2SR)^2-4(LP+SR)(LP'+SR)=L\bigl[L(G^2-4PP')+4SR\bigr],
\]
and $G^2-4PP'=1+2(P+P')+(P-P')^2=2G-1+(a-b)^2$. If $\sigma^2=UV$ and $\tau^2=Z$ at a point, then
\[
 K_0^{-2}=(1-UV-Z)^2-4UVZ=\bigl(1-(\sigma+\tau)^2\bigr)\bigl(1-(\sigma-\tau)^2\bigr),
\]
which is not zero for $|z|\le1$, $z\ne1$, by Lemma~\ref{lem:aper}. As $LQ_+=D^2K_0^{-2}$ and $D$ has no zero in the closed disc, $Q_+(z)\ne0$ there. The values at $0$ and $1$ are clear.
\end{proof}

\begin{lemma}\label{lem:a1}
$|a(1)-b(1)|<1$.
\end{lemma}
\begin{proof}
Both numbers are nonnegative, so it suffices to show $a(1)<1$. The same proof applies to $b$. If $A=x^\ell$ and $p_x>\frac12$, then every other word of length $\ell$ has smaller probability than $A$. So $p_x\le\frac12$ and $a(1)=\sum_{j<\ell}p_x^j<1$. Let $A$ not be constant and let $d\ge2$ be its least period; if there is none below $\ell$, then $a=0$. All blocks of $d$ consecutive letters of $A$ contain the same letters with the same multiplicities, and at least two different ones. If $t$ is the largest probability of a letter in a block, the probability of a block is
\[
 \vartheta\le t^{d-1}(1-t)\le\frac1d\Bigl(1-\frac1d\Bigr)^{d-1}\le\frac1{2d}\le\frac14 .
\]
A self-overlap at shift $j$ has $j\ge d$ and weighs at most $\vartheta^{\lfloor j/d\rfloor}$. So $a(1)\le d\sum_{i\ge1}\vartheta^i=d\vartheta/(1-\vartheta)\le\frac23$.
\end{proof}

\begin{proof}[Proof of Theorem~\ref{thm:long}]
The proof has three steps. We continue $M_B$ to a disc of radius larger than one, cut along a segment at $z=1$. Then we read off its singular term at $z=1$. Finally we do the same for the lead $W_B-W_A$. The transfer theorems of singularity analysis turn the singular terms into the asymptotics.

By Lemma~\ref{lem:closed} there is $\eta>0$ such that $Q_+$ has no zero in $|z|<1+\eta$. Let $\Delta_\eta$ be this disc without the segment $[1,1+\eta)$. Then $\varrho=(1-z)^{1/2}\sqrt{Q_+}$, with the branch $\varrho(0)=1$, is analytic without zeros on $\Delta_\eta$, and $Q$ is its Taylor series.

\smallskip\noindent\emph{Continuation.} By \eqref{eq:alt}, on the open unit disc
\begin{equation}\label{eq:altq}
 (LP+SR)\,M_B=P+\frac{SRJ}{\varrho}.
\end{equation}
At $z=1$ the polynomial $LP+SR$ equals $\pi R(1)\ne0$. After decreasing $\eta$ it has no zero with $1<|z|<1+\eta$, and \eqref{eq:altq} continues $M_B$ to a meromorphic function on $\Delta_\eta$. Its poles can only lie on $|z|=1$, $z\ne1$. To exclude them we bound $M_B=(G-2Py)/\varrho$ inside the disc. The series $y=VH$ satisfies $0\preceq y\preceq K_1\preceq\sum_jK_j=D/L$, so it converges for $|z|<1$. From $Q=LJ+2DU(1-y)$ we see that $y(z)\to1$ as $z\uparrow1$, because $Q\to0$ and $DU\to\pi R(1)>0$. Hence the coefficients of $y$ add up to one, $|y|\le1$ on the disc, and $M_B$ is bounded near every $z_0\ne1$ on the unit circle. So $M_B$ is analytic on $\Delta_\eta$.

\smallskip\noindent\emph{The singularity.} Near $z=1$, \eqref{eq:altq} gives $M_B=f_B+g_B(1-z)^{-1/2}$ with analytic functions
\[
 f_B=\frac P{LP+SR},\qquad g_B=\frac{SRJ}{(LP+SR)\sqrt{Q_+}},\qquad
 g_B(1)=\frac{1-a(1)+b(1)}{2\sqrt{\pi R(1)}} .
\]
The transfer theorem \cite[Theorem~VI.3]{FS} and $\coef n(1-z)^{-1/2}=4^{-n}\binom{2n}n=(\cpi n)^{-1/2}(1+O(1/n))$ give the first formula of \eqref{eq:long}. Exchanging the words gives the second, with $f_A=P'/(LP'+SR)$ and $g_A=SR(1+a-b)/((LP'+SR)\sqrt{Q_+})$.

\smallskip\noindent\emph{The lead.} We have $W_B-W_A=\frac12(M_A-M_B)$. By \eqref{eq:C} and \eqref{eq:du},
\[
 (1+a-b)(LP+SR)-(1-a+b)(LP'+SR)=(a-b)(L+DU+DV)=(a-b)\,C_0 .
\]
So near $z=1$ the singular part of $W_B-W_A$ is $h\,(1-z)^{-1/2}$ with
\[
 h=\frac{SR\,(a-b)\,C_0}{2\,(LP+SR)(LP'+SR)\sqrt{Q_+}}=(1-z)^mh_0,\qquad h_0(1)=\frac{(-1)^m(a-b)^{(m)}(1)}{m!\cdot2\sqrt{\pi R(1)}},
\]
since $C_0(1)=2\pi R(1)$. After subtracting a polynomial of degree at most $m$ and $h_0(1)(1-z)^{m-1/2}$, what remains is $O(|1-z|^{m+1/2})$. By \cite[Theorems~VI.1 and VI.3]{FS}, $p_B(n)-p_A(n)=h_0(1)\,n^{-m-1/2}/\Gamma(\frac12-m)+O(n^{-m-3/2})$. Now \eqref{eq:longm} follows from $1/\Gamma(\frac12-m)=(-1)^m(2m)!/(4^mm!\sqrt{\cpi})$.
\end{proof}

The same proof applies to even games.
\begin{corollary}\label{cor:even}
Let $a=b$, and suppose that $R(1)>0$ and that some letter $y$ satisfies $y^\ell\notin\{A,B\}$. Then
\[
 \tfrac12-p_A(n)=\tfrac12-p_B(n)=\frac1{4\sqrt{\cpi\,\pi R(1)\,n}}+O\bigl(n^{-3/2}\bigr).
\]
\end{corollary}
\begin{proof}
The two probabilities are equal by Proposition~\ref{prop:exch}. Lemmas~\ref{lem:one}, \ref{lem:aper} and~\ref{lem:closed} and the first two steps of the proof of Theorem~\ref{thm:long} use $a\ne b$ only to obtain $R(1)>0$ and the letter $y$, which are now assumed, and $J(1)>0$. Here $J=1$.
\end{proof}
The first assumption is needed. For $\mathrm{HT}$ against $\mathrm{TH}$ we have $R(1)=0$. The hits alternate between the players, the score never leaves $\{-1,0,1\}$, and the probability of a tie does not tend to zero.

\section{Changes of the lead}\label{sec:changes}
For uniform letters the lead never changes sign (Theorem~\ref{thm:main}). For other letter laws it can. Proposition~\ref{prop:first} says that the first sign is that of the first difference $c$ of the self-overlaps, while Theorem~\ref{thm:long} says that the eventual sign is that of $a(1)-b(1)$, which weighs all overlaps. In this section we show that the lead can change hands once, twice and up to six times, and then prove that the number of changes is bounded in terms of $\ell$ alone and that no bound holds for all $\ell$ at once. Throughout $\gamma=1$, and \emph{the lead} is $p_B(n)-p_A(n)$.

\subsection{At least one change}
In the examples below no overlap has shift one, so $R$ and $K_0H$ are $1+O(z^2)$ and $D=1-z+O(z^2)$, and \eqref{eq:order} gives
\[
  W_B-W_A=\pi z^\ell(a-b)\bigl(1+2z+O(z^2)\bigr).
\]

\smallskip\noindent\emph{Five letters.}
Let $0,1,2,3,4$ have probabilities $(100,100,10,1,89)/300$. For $A=\bits{01301}$ and $B=\bits{20102}$ both words have probability $\pi=1/24300$, and their only proper borders are $\bits{01}$ and $\bits2$. Hence
\[
 a-b=\frac{z^3}{2700}-\frac{z^4}{810},\qquad
 W_B-W_A=\pi\left(\frac{z^8}{2700}-\frac{z^9}{2025}+O(z^{10})\right).
\]
Bob leads at length eight and Alice at length nine, although no letter has probability above $\frac13$.

\smallskip\noindent\emph{A biased coin.}
Let $h$ and $t=1-h$ be the probabilities of heads and tails, and take $A=\mathrm{HTTTTH}$ and $B=\mathrm{TTHHTT}$. Then $\pi=h^2t^4$ and $a-b=-h^2t^2z^4+ht^3(t-h)z^5$, so
\[
 p_B(10)-p_A(10)=-\pi h^2t^2,\qquad
 p_B(11)-p_A(11)=\pi ht^2\bigl(t(t-h)-2h\bigr).
\]
For $0<h<(5-\sqrt{17})/4$ the first number is negative and the second positive. The favored player changes after one more toss.

The two formulas remain valid if $\mathrm H$ and $\mathrm T$ are two letters of a larger alphabet, with $h+t<1$. For any $0<t\le\frac13$ take $h=t^2/4$ and give all other letters probability at most $t$. Then $t(t-h)-2h=t^2(\frac12-\frac t4)>0$. So reversals occur however small the letter probabilities are.

Theorem~\ref{thm:long} explains these reversals. For the five letters $c>0$ but $a(1)<b(1)$, so Alice leads at all large lengths. For the coin $a(1)-b(1)=ht^2(t(t-h)-h)$. This is positive for $h<1-1/\sqrt2$, where $c<0$, so the lead must change its sign. The change can come late. If $\mathrm H$ and $\mathrm T$ are two of three letters, with probabilities $\frac16$ and $\frac12$, then $a(1)=b(1)$ and $m=1$ in \eqref{eq:longm}. By exact computation for $n\le3000$, Alice leads for $10\le n\le484$ and Bob for $485\le n\le3000$.

\subsection{Several changes}
\emph{Two changes.} Let $0,1$ have probabilities $\frac29,\frac79$, and take $A=\bits{1111001111}$ and $B=\bits{0111111011}$. Both words contain two zeros. The proper borders of $A$ are $\bits1,\bits{11},\bits{111},\bits{1111}$, and the only proper border of $B$ is $\bits{011}$. Counting all strings gives $p_A(n)=p_B(n)$ for $n\le15$ and
\[
\begin{array}{c@{\qquad}rrrrrr}
\toprule
 n&16&17&18&19&20&21\\
\midrule
 10^6\,(p_B(n)-p_A(n))&119.5&6.6&-33.9&-18.3&-2.6&3.3\\
\bottomrule
\end{array}
\]
Bob leads at lengths $16$ and $17$, Alice at $18,19,20$, and Bob from $21$ on, as far as exact computation goes ($n\le600$). The reason is visible in \eqref{eq:order}. When $\pi$ is small, the factor of $S(a-b)$ is close to $(1-z)^{-2}$, so the lead is roughly a double running sum of the coefficients of $a-b$. The longest border of $A$ comes first. The border of $B$ contains a zero, hence has a smaller probability and a larger weight in $b$, and it overtakes. The remaining borders of $A$ follow, and in the end their sum decides.

\emph{Three changes.} Let $0,1,2$ have probabilities $0.32385$, $0.625$ and $0.05115$, and take
\[
 A=\bits{1111110000111111},\qquad B=\bits{0111011111101110},
\]
both with four zeros and twelve ones. Bob leads at $26$ and $27$, Alice at $28$ and $29$, Bob at $30$, and Alice from $31$ on, as far as exact computation goes ($n\le800$). The third letter occurs in neither word. The borders of $A$ are runs of ones, and $B$ begins and ends with $\bits{01110}$. The window of laws with three changes is narrow.

\emph{Five and six changes.} Take the coin and $A=\bits{100111111100}$, $B=\bits{111100001111}$. For $p_0=281/815$ the leader is $A$ from $n=20$, then $B$ at $26$, $A$ at $28$, $B$ at $29$, $A$ at $30$, and $B$ from $34$ on: exactly five changes. For $p_0=6182/17929$ the leader is $A$ from $20$, then $B$ at $26$, $A$ at $27$, $B$ at $29$, $A$ at $30$, $B$ from $2216$ and $A$ from $4778$ on: exactly six changes. Both laws are close to the law $p_0\approx0.3448$ at which $a(1)=b(1)$. There the term that decides the long run vanishes, and terms of lower order decide, which makes the late changes possible.

That there are no further changes is proved in Remark~\ref{rem:examples} at the end of this section, by the method of Section~\ref{sec:changes-bound} with explicit numbers.

All these values were computed in exact integer arithmetic. For the examples with two, three and five changes this was done by two independent programs, and the first terms were compared with \eqref{eq:order}.

\subsection{How many times can the lead change hands?}\label{sec:changes-bound}

Moving a letter probability a little can move a change of leader a long way
out. So looking for a time by which the last change must have happened
would ask too much. We count the changes still possible after a fixed time.

\begin{theorem}\label{thm:changes-bound}
For two distinct words of length $\ell$ and equal probability under any
i.i.d.\ letter law, omit the zeros of $p_B(n)-p_A(n)$. From
$n=(100\ell)^{150}$ onwards there are at most $\ell-1$ changes of sign.
In particular the total is at most $(100\ell)^{150}+\ell-1$.
\end{theorem}

We make no attempt to optimize the exponent. The point is that even the
alphabet size and the smallest letter probability have disappeared.
In this subsection $h$, $t$, $c$ and $A_*$ are local symbols, defined
below: a small number, a real variable, an exceptional point and a
quadratic expression. They are unrelated to the probabilities $h,t$ of
heads and tails above, the first difference $c$ and the $A_*$ of
Section~\ref{sec:circle}.

The proof has two parts. First we move the coefficient contour onto a
short real cut and a circle (Lemma~\ref{lem:changes-contour}). A few
forward differences make the integrand on the cut nonnegative, and on a
tail of lengths this integral beats the error from the circle. Then we
undo the differences and count how many changes of sign they can hide.

\subsubsection*{Why count differences?}
A mixture of positive exponentials $t^{-n}$ is positive at every time.
Our lead is almost such a mixture, except that some weights are negative.
Taking the difference $f_{n+1}-f_n/x$ multiplies the weight at $t$ by
$1/t-1/x$. This is precisely the factor we want if the weight changes
sign at $x$. And we can afford to take differences. Each costs at most
one change of sign when we go back to the original sequence.

Indeed, for $x>0$ the difference has the sign of the increment of
$x^nf_n$. Between consecutive witnesses of opposite signs there must be
an increment with the sign of the second witness. So $k$ changes imply
at least $k-1$ changes of the difference on the same tail. This argument
allows zeros, and works for any finite list of witnesses.

\subsubsection*{Where the mixture comes from}
Use probability weights. The cases $\pi=0$ and $a=b$ have zero lead, so
assume $\pi>0$, $a\ne b$ and consequently $\ell\ge2$. Divide $a-b$ by
the largest absolute value of its coefficients and call the result $d$.
Divide the lead by the same positive number, giving a sequence $f_n$.
This normalization keeps the argument valid even arbitrarily close to
$a(1)=b(1)$. Write
\[
 A_*=(1+a+b)^2-4uv=2G-1+(a-b)^2,\quad
 Q_+=LA_*+4SR,\quad Q^2=LQ_+,\quad Q(0)=1.
\]
Recall $L=1-z$, $S=\pi z^\ell$, $C_0=LG+2SR$. The ordering identity gives
\begin{equation}\label{eq:changes-F}
 \mathcal F(z)=\sum_{n\ge0}f_nz^n=\frac{2SRd}{Q(C_0+Q)}.
\end{equation}
Indeed $K_0=D/Q$ and the root of the quadratic for $H$ with constant
term one is $2D/(C_0+Q)$, since $Q^2=C_0^2-4(DU)(DV)$.

The square root at $1$ suggests opening the coefficient contour along
the real axis. We first explain what information we need from this
deformation. Set
\[
 K=100\ell,\qquad M=\max(2^{32\ell},\pi^{-1}),\qquad h=M^{-64}.
\]
In particular $M\ge K^8$, since $2^{4\ell}\ge100\ell$ for $\ell\ge2$.
We will prove the following description.

\begin{lemma}\label{lem:changes-contour}
There is a circle of radius $r>1$ on which
$|\mathcal F|\le M^{50}$, including the two limiting values if needed.
For $\pi\ge2^{-32\ell}$ we have $r\ge1+K^{-140}$.
Otherwise $r=M^{1/(4\ell)}$.
Inside, the only cut needed runs from $1$ to $b_0$ with
$1+h\le b_0\le\min(2,r)$. On the open cut $Q_+>0$, $R>0$,
and $C_0$ is positive or strictly decreasing. The upper value of $Q$ is
$-i\sqrt{(t-1)Q_+(t)}$.

There may be one exceptional point $c$ with $b_0\le c<r$, $c\le2$.
In that case $C_0$ stays positive on the open cut. The factor
$1/z-1/c$ removes the possible pole at $c$ or makes the endpoint
bounded if $c=b_0$. All remaining endpoint singularities have at worst
inverse square-root growth.
\end{lemma}

\begin{proof}[Proof of Theorem~\ref{thm:changes-bound} from the lemma]
List the distinct roots at which $P_*=R d C_0$ changes sign in the open
cut, adding $c$ if present. When $C_0(b_0)=0$ the point $c=b_0$ is an
endpoint root and has not been counted in the open cut.
There are at most $\ell-2$ contributions
from $d$, as $d(0)=0$ and $\deg d\le\ell-1$. There is room for at most
one more, from $C_0$ or the exceptional point. Denote the list by
$t_1,\dots,t_m$ and choose the sign in
\[
 J_*(X)=\pm\prod_{j=1}^m(X-1/t_j)
 \quad\text{so that}\quad P_*(t)J_*(1/t)\ge0
\]
on the cut. For the forward shift $(\mathcal E f)_n=f_{n+1}$,
Cauchy's formula for $(J_*(\mathcal E)f)_n$ inserts exactly $J_*(1/z)$
in the integral. Move the contour to the cut and the circle. Putting
$s(t)=\sqrt{(t-1)Q_+(t)}$, the imaginary part on the upper side gives
\begin{equation}\label{eq:changes-integral}
 (J_*(\mathcal E)f)_n=
 \int_1^{b_0} t^{-n-1}
 \frac{2\pi t^\ell P_*(t)J_*(1/t)}
      {\cpi\,s(t)(C_0(t)^2+s(t)^2)}\,dt+e_n,\qquad
 |e_n|\le M^{51}r^{-n}.
\end{equation}
Here $\cpi$ is the circle constant. The small arcs vanish by the lemma,
and $|J_*(1/z)|\le2^m\le M$ on the circle.

We need a little positive mass that the error cannot hide. Even if all
the roots crowd near $1$, there is space between them. In
$[1+h/4,1+h/2]$ remove intervals of radius $\alpha=h/(100\ell)$ about
the real parts of all roots of $P_*$. As $\deg P_*\le4\ell$, at least
$h/8$ of length remains. There $|t-w|\ge(\alpha/5)(1+|w|)$ for every
root $w$, by construction for $|w|\le4$ and by the triangle inequality
otherwise. For a polynomial with leading coefficient $a_0$, every
coefficient has modulus at most $|a_0|\prod_w(1+|w|)$ with multiplicity.
Each of $R,d,C_0$ has a coefficient of modulus at least one. Applying
this observation to them separately gives
\[
 |P_*(t)|\ge(\alpha/5)^{\deg P_*},\qquad
 |J_*(1/t)|\ge(\alpha/4)^m.
\]
For the latter use $t,t_j\le2$ and $c-t\ge h/2$ if $c$ is present.
The product is at least $M^{-325\ell}$ since $M\ge500\ell$.
Here $s(t),|C_0(t)|\le M$ by the elementary polynomial bounds below,
$\pi\ge M^{-1}$ and $h/8\ge M^{-65}$. The integral is therefore at least
\[
                     M^{-600\ell}(1+h/2)^{-n}.
\]
This beats the error for $n\ge K^{150}$. Indeed in the first case of
the lemma $((1+h/2)/r)^n\le\exp(-K^{10}/4)\le M^{-700\ell}$
since $h\le K^{-512}$ and $M=2^{32\ell}$. In the second case
$(1+h/2)/r\le M^{-1/(8\ell)}$ and $n\ge5600\ell^2$ suffices.
Thus the transformed sequence is strictly positive on the tail.
Undoing the $m$ differences gives at most $\ell-1$ changes there.
The earlier indices can contribute at most $K^{150}$ more.
\end{proof}

\begin{proof}[Proof of Lemma~\ref{lem:changes-contour}]
The difficulty is that another singularity may follow $1$ very closely.
We first keep singularities away from the rest of the unit circle, then
show that the ones close to $1$ must lie on the real axis. For extremely
rare words we can do better and take a large circle directly.

\smallskip\noindent\emph{Sizes at one.}
We first record crude bounds near $1$ and lower bounds for the values
at $1$ of the quantities that appear in $\mathcal F$.
On $|z|\le1+1/\ell$ the moduli of $S,R,d,D,G,A_*,C_0,Q_+,Q^2,z^\ell R$
and their first derivatives are at most $K^3$. Indeed each overlap and
$d$ have sum of absolute coefficients weighted at this radius at most
$3\ell$. Substitution gives at most $4096\ell^2$ for the listed
polynomials, and differentiation costs a factor at most $2\ell$.
Put $\tau=\pi R(1)$ and $\delta=K^{-12}$. We claim
\begin{equation}\label{eq:changes-tau}
  \tau\ge\pi^2\ge M^{-2},\qquad C_0(1)=2\tau,\qquad Q_+(1)=4\tau .
\end{equation}
The next hit exists almost surely by independent trials on disjoint
blocks. The next-hit series are thus continuous on the closed unit disc.
From $D(1)(1-U(1))=\pi$ we get $D(1)\ge\pi$ and from
$D(U-V)=L(a-b)$ we get $U(1)=V(1)$. At the first differing shift of
$a,b$ at least one of $U,V$ has a positive coefficient. Such a return
prescribes just one continuation, a suffix with probability at least
$\pi$. Hence $\tau=D(1)U(1)\ge\pi^2$.

\smallskip\noindent\emph{How far from zero on the unit circle?}
This paragraph and the next three show that the denominators $Q$ and
$C_0+Q$ of $\mathcal F$ stay away from zero on the unit circle, by an
amount polynomial in $|1-z|$.
Write $\rho=|1-z|$, $f=F_{AB}$, $g=F_{BA}$ and
$\sigma_z=\sqrt{|UV|}+\sqrt{|fg|}\le(|U|+|V|+|f|+|g|)/2$.
The identity $D((1-U)(1-V)-fg)=1-z$ gives $|D|\ge \rho/5$.
For any square roots $\xi^2=UV$, $\eta^2=fg$ we have
\[
  Q^2/D^2=(1-(\xi+\eta)^2)(1-(\xi-\eta)^2).
\]
In the open disc $\sigma_z<1$. Both factors have real part at least
$1-\sigma_z^2$, so their product avoids the nonpositive real axis.
The continued $Q/D$ has positive real part, and
$\Re(C_0/D)\ge1-\sigma_z^2$. The same holds on the boundary wherever
$\sigma_z<1$. Thus
$\min(|Q|,|C_0+Q|)\ge(\rho/5)(1-\sigma_z)$.
We show on $|z|=1$ that
\begin{equation}\label{eq:changes-circle}
                  \min(|Q|,|C_0+Q|)\ge \rho^3 K^{-25}.
\end{equation}

For $\pi\ge K^{-4}$ it suffices to find two consecutive possible gaps
of appreciable weight. Take a letter $x$ of probability at least
$\pi^{1/\ell}$ with $x^\ell$ neither target. If both words are
nonconstant, take the most probable letter in $A$. If one is constant,
the other must use a different letter at least as probable, by equality
of word probabilities. Two constant words would have $a=b$.
In $Ax^\ell B$ and $Ax^{\ell+1}B$ each hit meets one end word and
only one. The list on the left stays fixed and the list on the right
moves one place. The gap between lists therefore gives consecutive
powers in one next-hit entry, say $F_{XY}$, each with coefficient at least
$\pi\PP(x)^{\ell+1}\ge\pi^3$. Pairing them in $F_{XY}(1)^2-|F_{XY}(z)|^2$
gives at least $\pi^6 \rho^2$, with all other pairs nonnegative. Hence
$1-\sigma_z\ge\pi^6\rho^2/4$, as required.

For $\pi<K^{-4}$ a prescribed continuation might cost too much.
Instead, insert a random letter in a long wait. From at least one
initial hit the gap $\Delta$ to the next hit satisfies $\PP(\Delta>3\ell)\ge1/(16\ell)$.
Otherwise, conditioning at successive hits, with probability at least
$1/2$ the next $8\ell$ gaps would all be at most $3\ell$.
The expected number of hits in the next $24\ell^2$ positions would be
at least $4\ell$. Yet at most $\ell-1$ positions overlap the initial
word. Each position allows at most one hit since the two words are
distinct and of equal length. Each later position has hit probability $2\pi$, giving at most
$\ell-1+48\ell^2\pi<4\ell$.

We now use this hit to show that $1-\sigma_z$ is not small.
Start at this hit and insert an independent letter in position $\ell+1$
of the continuation. Denote the two next gaps and hit types by
$(\Delta,\iota)$ and $(\Delta',\iota')$. The $\ell$ windows containing the inserted
letter lie wholly in the random continuation, so the probability of a
hit in any of them is at most $2\ell\pi$. For $\Delta\ge2\ell+1$ the original
hit window lies entirely after the insertion point. Barring a hit in
one of the new windows the first hit therefore moves one place without
changing type. Using the event $\Delta>3\ell$ gives probability at least
$1/(32\ell)$ that $\Delta'=\Delta+1$ and $\iota'=\iota$.
Let $\psi$ be the sum of the moduli in this row, and choose unit phases
$\alpha_j$ aligned with $\EE[z^\Delta\mathbf 1_{\iota=j}]$, arbitrarily at zero.
Both continuations have the same law, so
\[
 \EE|z^\Delta-\alpha_\iota|^2=\EE|z^{\Delta'}-\alpha_{\iota'}|^2=2(1-\psi).
\]
On the stated event the two squared distances sum to at least $\rho^2/2$.
Consequently $1-\sigma_z\ge(1-\psi)/2\ge \rho^2/(512\ell)$,
proving~\eqref{eq:changes-circle}. In particular $Q_+$ and $C_0+Q$
have no zero in the closed unit disc, including at $1$
by~\eqref{eq:changes-tau}.

\smallskip\noindent\emph{Why nearby singularities are real.}
We show that, under slope conditions verified afterwards, the
singularities near $1$ lie on the real axis, and we describe the cut.
In a disc centered at $1$ (or at $0$ and containing $1$), suppose
\begin{equation}\label{eq:changes-slope}
 \Re Q_+'< -1/2,\qquad \Re C_0'<-1/2,\qquad
 A_*(t)>0\quad\text{for real $t$ in the disc}.
\end{equation}
For the description of the cut alone, strict negativity of the two
real parts suffices. The numerical margin will control distances on
the outer circle.
Integration on vertical segments shows that $Q_+,C_0$ have negative
imaginary part in the upper half-disc. There $Q$ is the product of the
principal roots of $1-z$ and $Q_+$. Each root has argument between
$-\cpi/2$ and $0$, so $Q$ also has negative imaginary part.
This excludes nonreal zeros of $C_0+Q$ by conjugation.

On the real line $Q_+,C_0$ decrease. Cut from $1$ to the first zero of
$Q_+$ or the outer boundary, whichever comes first. On the open cut
$4SR=Q_++(t-1)A_*>0$ and $Q$ has the stated upper value.
Past a zero $b_0$ of $Q_+$ the branches join with
$Q=-\sqrt{(t-1)(-Q_+(t))}$. There $C_0+Q$ has negative derivative,
so it can vanish at most once, and only if $C_0(b_0)>0$.
If $C_0(b_0)=0$ instead, $\mathcal F$ grows at worst as
$|z-b_0|^{-1}$ since $Q_+$ has a simple zero. This proves the claims
about $c$ and the endpoints.

To verify~\eqref{eq:changes-slope} for $\pi<K^{-4}$ on
$|1-z|\le\delta$, we need to see why the negative term $-2uv$ in
$G$ does little harm. Fix $n<\ell$ with $m$ positive summands in
$\coef n(uv)$, $m\ge1$. Each puts $A,B,A$ at offsets $0,i,n$.
The middle word covers the intersection of the other two. Thus the
three words are windows of the same $n$-periodic sequence determined
by the first $n$ letters of $A$, say $Y$. Each summand is the weight
$\wt(Y)$. Thus $\coef n(uv)=m\wt(Y)$ and $\coef n a=\coef n b=\wt(Y)$.
Subtract the smallest $i$ from each of the others. The resulting
$m-1$ differences $j$ are distinct and lie in $[1,n-2]$.
Each $j$ is a period since
the two copies of $B$ match for a full period. So is $n-j$.
The $m-1$ pairs $(j,n-j)$ contribute $\wt(Y)$ each to $\coef n(ab)$,
since a block of length $j$ in a $j$-periodic string has the same
weight at every offset. Hence $\coef n G\ge0$. For $i+j\ge\ell$
the combined continuation contains a whole $A$, so $u_i v_j\le\pi$.
It follows that
\[
 G(1)\ge1-2\ell^2\pi,\qquad A_*(1)\ge1-4\ell^2\pi.
\]
On the disc both polynomials vary by at most $K^3\delta$.
The derivatives of $C_0,Q_+$ differ from $-G(1),-A_*(1)$ respectively
by at most $2K^3\delta+4\pi K^3<1/10$, proving~\eqref{eq:changes-slope}.

\smallskip\noindent\emph{Choosing a circle when $\pi\ge2^{-32\ell}$.}
We choose the radius $r$ and bound $|Q|$ and $|C_0+Q|$ from below on
$|z|=r$, first away from $1$ and then near $1$; this bounds
$|\mathcal F|$ on the circle.
Use $h_1=K^{-140}$ and $h_2=K^{-130}$. To avoid passing close to a
second branch point, take $r=1+h_1$ if $\tau\ge K^{-135}$ and
$r=1+h_2$ otherwise.

Away from $1$ we continue the bounds on the unit circle outwards.
Outside the disc $|1-z|\le\delta$, continue along radii from
unit-circle points at distance at least $\delta/2$ from $1$.
There~\eqref{eq:changes-circle} starts both denominators at modulus
at least $K^{-62}$. Over distance $h_2$, $Q^2,C_0$ change by at most
$K^{-127}$. Thus $Q$ changes by at most $K^{-65}$, using
$|\sqrt{1+\varepsilon}-1|\le |\varepsilon|$ for $|\varepsilon|<1$ on the branch near $1$.
Both moduli stay above $K^{-63}$. These radial segments and the disc
cover the annulus, and the continuations agree where they overlap.

Inside the disc, first let $\pi\ge K^{-4}$. Then $\tau\ge K^{-8}$.
The values of $Q_+,C_0$ are within $K^{-9}$ of $4\tau,2\tau$,
respectively. Hence $|Q|\le\sqrt{5\delta\tau}\le\tau/2$,
$|C_0+Q|\ge\tau$, and $R,C_0$ stay positive on the real interval
(use $R(1)\ge\pi$). Take the cut straight out to $r$, using the root
of $Q_+$ positive on the real interval. On the circle
$|Q|\ge\sqrt{3h_1\tau}$.

For $\pi<K^{-4}$ we have proved~\eqref{eq:changes-slope}.
On the circle inside the disc, if $|\Im z|\ge h_1$, then
$|\Im C_0|,|\Im Q_+|\ge h_1/2$. Thus $|Q|,|C_0+Q|\ge h_1/2$
by the matching imaginary signs. Otherwise $|z-r|\le2h_1$.
If $r=1+h_1$, then $Q_+,C_0$ are within $3K^3h_1$ of $4\tau,2\tau$,
where $\tau\ge K^{-135}$. So
$\sqrt{3h_1\tau}\le|Q|\le\sqrt{15h_1\tau}\le\tau/2$
and $|C_0+Q|\ge\tau$.
If $r=1+h_2$, both $Q_+(r)$ and $C_0(r)$ are at most
$4K^{-135}-h_2/2<-h_2/3$. Moving to $z$ costs at most $2K^3h_1$,
leaving both real parts below $-h_2/4$. Also $\Re(1-z)<0$.
The product of the two roots now has negative real part, since the
radicands have negative real parts and their imaginary parts have the
same sign. Hence $|C_0+Q|\ge h_2/4$ and $|Q|\ge h_2/2$.

In all cases both moduli are at least $h_1/4$ on the circle, giving
\[
 |\mathcal F|\le 2K^9(h_1/4)^{-2}=32K^{289}\le K^{400}\le M^{50}.
\]
The cut reaches at least
$1+h$ since $h\le K^{-512}$, $Q_+(1)\ge4M^{-2}$ and $|Q_+'|\le K^3$.

\smallskip\noindent\emph{A larger circle for rarer words.}
For $\pi<2^{-32\ell}$ the cut could get very short. To compensate we
push the error contour out to $r=\pi^{-1/(4\ell)}>256$.
This works because a short return would force the entire word to be
built from copies of its short suffix. Indeed for any nonzero $a_i$,
at most $\lceil\ell/i\rceil$ repeats of the last $i$ letters cover
$A$, giving $\pi\ge a_i^{\lceil\ell/i\rceil}$. Thus
\[
 a_i,b_i\le\pi^{i/(2\ell)},\qquad u_i v_j\le\pi^{(i+j)/(2\ell)}.
\]
For the last inequality, following $A$ by $B$ and then $A$ gives a
self-return if $i+j<\ell$, and otherwise appends a whole $A$.

For a polynomial $\Phi$ write $\|\Phi\|_r=\sum_i|\Phi_i|r^i$, and put $\omega=1/(r-1)$.
The weighted coefficients of $a,b$ are bounded by $r^{-i}$, and
those of $uv$ by the convolution of this bound with itself.
The crude estimate on individual overlaps gives
$\|SR\|_r\le5\pi r^{2\ell}=5r^{-2\ell}$. For $\Phi=A_*$ or $G$,
\[
 \|\Phi-1\|_r\le4\omega+8\omega^2,\qquad
 r\|\Phi'\|_r\le(4\omega+16\omega^2)(1+\omega),
\]
using $\sum_{i\ge1}i r^{-i}=\omega(1+\omega)$. Since $\deg(SR)<2\ell$,
for $\Phi=Q_+,C_0$ on $|z|\le r$ we obtain
\[
 |\Phi'(z)+1|\le4\omega+8\omega^2+(1+1/r)(4\omega+16\omega^2)(1+\omega)
                 +40\ell r^{-2\ell-1}<1/20.
\]
This proves~\eqref{eq:changes-slope} on the whole disc.
As $4\tau\le20r^{-2\ell}$, both $Q_+(2)$ and $C_0(2)$ are negative.
Thus $b_0$ and any exceptional point are below $2$, and
$b_0\ge1+h$ by~\eqref{eq:changes-tau} and the derivative bound.

On $|z|=r$, both $C_0/L$ and $Q_+/L$ differ from one by less than
$1/10$ by the same norm bounds. The ratio $Q/L$ has positive real
part, being the quotient of the principal roots of $Q_+$ and $L$
in either half-plane, positive also at the two real ends. Hence
$|Q|,|C_0+Q|\ge(r-1)/2$. Together with $\|d\|_r\le r^\ell$ and
$\|SR\|_r\le5r^{-2\ell}$ this proves the required bound on
$\mathcal F$ and completes the proof.
\end{proof}

\begin{remark}\label{rem:examples}
For the examples with five and six changes in Section~\ref{sec:changes} the method runs with explicit numbers. Up to $n=6000$ the leads are computed exactly. For $n\ge1000$ the lead is written, in the manner of \eqref{eq:changes-integral}, as an integral over a short real cut plus an error on the circle of radius $1.08$. One difference $f_{n+1}-f_n/x$ for each point $x$ of the cut where $(a-b)C_0$ changes sign makes the integrand nonnegative, and rational inequalities show that the integral beats the error for every $n\ge1000$. Undoing the differences as explained under \emph{Why count differences?}\ leaves at most two changes from $n=1000$ on for $p_0=6182/17929$, and both are seen (at $2216$ and $4778$). For $p_0=281/815$ there is one such point $x$, the differences $f_{n+1}-f_n/x$ are positive for $n\ge1000$, and $f_{1000}>0$, so there is no change from $n=1000$ on. The note with these inequalities and an exact rational script is in the repository.
\end{remark}

\subsection{Is there a bound for all lengths at once?}\label{sec:changes-unbounded}
Theorem~\ref{thm:changes-bound} does not depend on the alphabet, but it allows more changes for longer words. This cannot be avoided: no single number bounds the changes for all lengths. The following result and its proof are due to Joshua Ochotorena, who found them with Axiom, an OpenAI assistant in ChatGPT, and sent them to us after the second version of this paper. Independently, and also after the second version of this paper, Chen~\cite{Chen2} proved that for each fixed $\ell$ the number of changes is finite, uniformly over alphabets, letter laws and pairs of words \cite[Theorem~5.1]{Chen2}; Theorem~\ref{thm:changes-bound} gives an explicit such bound. Chen also found one law on four letters under which, for every $m$, two words of a suitable length have at least $m-1$ changes \cite[Theorem~1.2]{Chen2}. This too shows that no bound holds for all lengths at once. Words of length $2^{m+1}-1$, as in Proposition~\ref{prop:unbounded}, also appear in \cite[Theorem~3.1]{Chen2}, where the lead is prescribed at $m$ chosen lengths.

\begin{proposition}[J.~Ochotorena]\label{prop:unbounded}
For every even $m\ge2$ there are two words of length $\ell=2^{m+1}-1$ over $m+2$ letters, and a letter law with positive rational probabilities under which the two words are equally likely, such that $p_B(n)-p_A(n)$, with its zeros omitted, changes its sign at least $m$ times.
\end{proposition}

So for these lengths the largest number of changes is at least $\log_2(\ell+1)-1$. For example, $m=8$ gives eight changes for two words of length $511$ over ten letters.

\smallskip\noindent\emph{Why it is true.}
In the long run the lead has the sign of the first derivative of $a-b$ at $1$ that does not vanish (Theorem~\ref{thm:long}). Suppose that $a-b$ has a zero of order $r\ge1$ at $1$. A tiny change of the letter law can lower the order to $r-1$ and give the new derivative the opposite sign. Then the lead ends with the opposite sign. At the lengths we have looked at before nothing happens, because the lead at a fixed length depends continuously on the law. So the lead keeps the changes it had and makes one more, much later. A zero of order $m-1$ can be used up in $m-1$ such steps. So it is enough to find two words with $m$ self-overlaps each, whose weights can be moved independently. A coin has only one parameter, and this is why the construction takes many letters.

The smallest case is $m=2$, with $A=\bits{0102010}$ and $B=\bits{1213121}$. Here $a-b=\delta_1z^4+\delta_0z^6$. If $\delta_1=-\delta_0<0$, then Alice leads first, and Bob leads in the end, since $a-b$ vanishes at $1$ and its derivative there is $2\delta_0>0$. If we now make $\delta_1$ slightly smaller, then $a(1)-b(1)<0$, and Alice leads again at last.

\begin{proof}
\aim{The words.} The letters are the numbers $0,1,\dots,m+1$. Put $X_0=0$, $Y_0=1$ and
\[
 X_j=X_{j-1}\,j\,X_{j-1},\qquad Y_j=Y_{j-1}\,(j+1)\,Y_{j-1}\qquad(1\le j\le m),
\]
and let $A=X_m$, $B=Y_m$. These words differ in their first letter. The words $X_j$ and $Y_j$ have length $\ell_j=2^{j+1}-1$, so $\ell=\ell_m$.

We claim that the nonempty proper borders of $X_j$ are $X_0,\dots,X_{j-1}$. This is clear for $j=0$. Let $j\ge1$. The letter $j$ occurs in $X_j$ exactly once, at position $\ell_{j-1}+1$. Suppose that $X_j$ has a border of length $k$ with $\ell_{j-1}<k<\ell_j$. Read as a prefix, the border has the letter $j$ at position $\ell_{j-1}+1$. Read as a suffix, it has this letter at position $\ell_{j-1}+1-(\ell_j-k)$, which is smaller. This is impossible, since the border contains the letter only once. So a proper border has length at most $\ell_{j-1}$. It is then a prefix and a suffix of $X_{j-1}$, that is, $X_{j-1}$ itself or one of its proper borders, and the claim follows by induction. In the same way the nonempty proper borders of $Y_j$ are $Y_0,\dots,Y_{j-1}$.

Let $\PP(A)=\PP(B)=\pi$. The border $X_j$ of $A$ belongs to the shift
\[
 s_j=\ell-\ell_j=2^{m+1}-2^{j+1}\qquad(0\le j<m),
\]
and the last $s_j$ letters of $A$ have probability $\pi/\PP(X_j)$. Hence
\begin{equation}\label{eq:unb-diff}
 a-b=\sum_{j=0}^{m-1}\delta_jz^{s_j},\qquad
 \delta_j=\frac{\pi}{\PP(X_j)}-\frac{\pi}{\PP(Y_j)}.
\end{equation}

\aim{The weights can be moved independently.} Put $\rho_j=\PP(X_j)/\PP(Y_j)$ for $0\le j\le m$. The definition of the words gives
\[
 \rho_0=\frac{p_0}{p_1},\qquad \rho_j=\rho_{j-1}^2\,\frac{p_j}{p_{j+1}}\qquad(1\le j\le m).
\]
Let $\rho_0,\dots,\rho_{m-1}$ be any positive numbers and let $\rho_m=1$. These equations determine all ratios $p_j/p_{j+1}$, and with $\sum_jp_j=1$ they determine a positive letter law. It satisfies $\PP(A)=\PP(B)$ because $\rho_m=1$, it depends continuously on $\rho=(\rho_0,\dots,\rho_{m-1})$, and it is rational if $\rho$ is. The point $\rho=(1,\dots,1)$ gives the uniform law. By \eqref{eq:unb-diff},
\[
 \delta_j=\frac{\pi}{\PP(Y_j)}\Bigl(\frac1{\rho_j}-1\Bigr).
\]
So the $\delta_j$ are smooth functions of $\rho$. At $\rho=(1,\dots,1)$ they all vanish, and the matrix of the partial derivatives $\partial\delta_j/\partial\rho_i$ is diagonal with the nonzero entries $-\pi/\PP(Y_j)$. By the inverse function theorem there is an open neighborhood $\mathcal N$ of $0$ in $\mathbb R^m$ such that every $(\delta_0,\dots,\delta_{m-1})\in\mathcal N$ comes from a letter law of this family, and this law can be chosen to depend continuously on the $\delta_j$.

\aim{Polynomials with a prescribed zero at one.} Let $T$ be a set of $r\ge1$ of the shifts $s_0,\dots,s_{m-1}$, and put
\[
 f_T(z)=\sum_{s\in T}\Bigl(\prod_{s'\in T,\,s'\ne s}\frac1{s-s'}\Bigr)z^s .
\]
By Lagrange interpolation, replacing $z^s$ by $g(s)$ in this sum, for a polynomial $g$ of degree less than $r$, gives the coefficient of $x^{r-1}$ in $g(x)$. We take $g(x)=x(x-1)\cdots(x-i+1)$ and get $f_T^{(i)}(1)=0$ for $i<r-1$ and $f_T^{(r-1)}(1)=1$. So $f_T$ has a zero of order exactly $r-1$ at $1$.

\aim{The first change.} Let $T$ contain all $m$ shifts, and let $\varepsilon>0$ be so small that the coefficients of $\varepsilon f_T$ lie in $\mathcal N$. We choose the law with $a-b=\varepsilon f_T$. The smallest shift is $s_{m-1}$. Its coefficient is $\varepsilon$ divided by $m-1$ negative numbers, so it is negative, since $m$ is even. By Proposition~\ref{prop:first} the lead is negative at the length $N_0=\ell+s_{m-1}$. Since $a-b$ has a zero of order $m-1$ at $1$ and its derivative of that order is $\varepsilon>0$, the lead is positive at all large lengths, by Theorem~\ref{thm:long} for a zero of order $m-1$. Let $N_1>N_0$ be one of them.

\aim{One more change at a time.} We show for $r=m-1,m-2,\dots,0$ that there are a law with $(\delta_0,\dots,\delta_{m-1})\in\mathcal N$ and lengths $N_0<N_1<\dots<N_{m-r}$ with two properties. The difference $a-b$ has a zero of order exactly $r$ at $1$. The lead is not zero at these lengths, its signs alternate, and its sign at $N_{m-r}$ is the sign $\sigma$ of $(a-b)^{(r)}(1)$. For $r=m-1$ this has just been done. Suppose that it is true for some $r\ge1$. Let $T$ be a set of $r$ shifts, and pass to the law whose difference is
\[
 a-b-\eta\,\sigma f_T\qquad(\eta>0).
\]
For small $\eta$ its coefficients still lie in $\mathcal N$, and the law changes as little as we like. The lead at a fixed length is a polynomial in the letter probabilities. So for small $\eta$ the lead keeps its signs at $N_0,\dots,N_{m-r}$. The new difference has a zero of order exactly $r-1$ at $1$, and its derivative of that order is $-\eta\sigma$. By Theorem~\ref{thm:long}, now for a zero of order $r-1$, the lead has the sign $-\sigma$ at all large lengths, and we choose $N_{m-r+1}>N_{m-r}$ among them. This proves the statement for $r-1$.

For $r=0$ we have a law and $m+1$ lengths $N_0<\dots<N_m$ at which the signs of the lead alternate. So the lead changes its sign at least $m$ times.

\aim{A rational law.} The law just found belongs to some $\rho$. We replace $\rho$ by a rational point close to it. The new law is rational, it still satisfies $\PP(A)=\PP(B)$ exactly, and if the point is close enough, the lead keeps its signs at the finitely many lengths $N_0,\dots,N_m$.
\end{proof}

\section{Open questions}\label{sec:open}
For non-uniform letters, Theorem~\ref{thm:alllaws} and Section~\ref{sec:changes} settle whether both win probabilities stay below $\frac12$, and they bound how often the lead can change sign. For uniform letters one question remains.

For uniform letters Theorem~\ref{thm:main} implies that there are injections from the strings won by Alice into those won by Bob, and from the remaining strings won by Bob into the ties. Is there a direct combinatorial construction of such injections that proves the theorem, with the first one leaving exactly one string won by Bob unused at $n_0$ and at least one at every later length, and the second one leaving at least one tie unused? This would realize the interpretation in \cite[p.~979]{BHMS}. The circle formula of Section~\ref{sec:circle} gives the denominator a combinatorial meaning, but the numerators of the four signs are still signed.

\begin{remark}
We do not know the largest number of changes of the lead for words of length $\ell$. The examples of Section~\ref{sec:changes} give six changes for $\ell=12$, and Theorem~\ref{thm:changes-bound} gives an upper bound that is polynomial in $\ell$. For $\ell=2^{m+1}-1$ with $m$ even, Proposition~\ref{prop:unbounded} gives at least $m$ changes, which grows only like $\log_2\ell$ and uses $m+2$ letters. For a coin we do not know whether the lead can change more than six times.
\end{remark}

\section{Formalization}\label{sec:formal}
A proof assistant checks that a proof follows from the axioms. It does not check that the formal statement says what the author means. The formal statements are therefore kept apart from the proofs, in five short files that contain only definitions and statements. For uniform letters they speak about numbers of strings. For instance \texttt{wins X Y n} is the number of strings of length $n$ in which \texttt{X} occurs more often than \texttt{Y}. The part of Theorem~\ref{thm:main} on unequal autocorrelations is, for an alphabet with $q$ letters, the statement \texttt{FiniteHorizon}: if $[B\mid B]_q<[A\mid A]_q$ then
\begin{align*}
 \texttt{wins A B n}&=\texttt{wins B A n}\quad(n<n_0),&
 \texttt{wins A B n}&<\texttt{wins B A n}\quad(n\ge n_0),\\
 \texttt{wins B A}\ n_0&=\texttt{wins A B}\ n_0+1,&
 2\cdot\texttt{wins B A n}&<q^n<2\cdot\texttt{winsOrTies A B n}.
\end{align*}
The part on equal autocorrelations is the statement \texttt{Fair}. The following results have been proved in Lean~4 with the library Mathlib.
\begin{center}\small
\begin{tabular}{@{}ll@{}}
\toprule
Result & Formal theorem\\
\midrule
Theorem~\ref{thm:main}, unequal autocorrelations, $q=2$ & \texttt{litt\_coin}\\
Theorem~\ref{thm:main}, unequal autocorrelations, $q\ge3$ & \texttt{litt\_large\_alphabet}\\
Theorem~\ref{thm:main}, equal autocorrelations, $q\ge2$ & \texttt{litt\_fair}\\
Proposition~\ref{prop:exch} & \texttt{law\_exchangeable}\\
Proposition~\ref{prop:first} & \texttt{law\_fair}, \texttt{law\_first\_difference}\\
Theorem~\ref{thm:alllaws} when no letter has probability above $\frac13$ & \texttt{law\_half}\\
Theorem~\ref{thm:convex} & \texttt{law\_excess}, \texttt{law\_convex}\\
\bottomrule
\end{tabular}
\end{center}
For $\mathrm{HH}$ against $\mathrm{HT}$, Segert's theorem \cite{Segert} was formalized in Lean~4 by Google DeepMind \cite{DMSegert}. So Theorem~\ref{thm:main} is formalized completely, and with it the conjecture of \cite{BHMS}.

The repository contains two Lean derivations of Theorem~\ref{thm:main}, a case-by-case one and one that follows this paper. Both start from the same statement files. The theorems in the table belong to the \emph{case-by-case derivation}. Its proofs use the identities of Section~\ref{sec:renewal} and split into many cases. They do not use the circle formula. The second derivation follows the proof given in this paper. Its theorem \texttt{Litt.Unified.uniform} proves Theorem~\ref{thm:main}, the statement at $n_0$ and the bound one half included, for every finite alphabet. It formalizes the following parts of the proof, which the case-by-case derivation does not contain:
\begin{itemize}
 \item the circle formula of Theorem~\ref{thm:circle} for uniform letters, in the form of a logarithmic derivative and including periods shorter than $\ell$;
 \item the growth criterion of Lemma~\ref{lem:growth} and the comparison with avoiding subalphabets of size one and two in Section~\ref{sec:lead};
 \item both quotients $J/T$ and $J/Q$ of Proposition~\ref{prop:J}, and the strict positivity of $R/T$;
 \item the one-radius comparison of Lemma~\ref{lem:onerad}.
\end{itemize}
The two derivations share definitions and intermediate results: the score and renewal identities, numerical overlap bounds for $q\ge3$, and, for the fair coin, coefficient estimates for some shifts at which the overlaps do not match, for constant and short words, and for finitely many overlap classes. Neither derivation uses the final theorem of the other.

Theorem~\ref{thm:alllaws} beyond the case in the table, Corollary~\ref{cor:convex}, and the results of Sections~\ref{sec:long} and~\ref{sec:changes} are not formalized. In particular, the bounds and examples for the changes of the lead are not formalized.

Every theorem named in this section, \texttt{Litt.Unified.uniform} included, depends only on the axioms \texttt{propext}, \texttt{Classical.choice} and \texttt{Quot.sound}. No proof uses \texttt{sorry} or \texttt{native\_decide}. The compiled files of the case-by-case derivation were also replayed with \texttt{leanchecker} and checked with \texttt{nanoda}, an independent implementation of the kernel.

\clearpage
\appendix
\begingroup
\newcommand{\glstep}[1]{\par\addvspace{.55\baselineskip}\noindent\textbf{#1.}\enspace\ignorespaces}
\newcommand{\glcert}[1]{\glstep{Computer check \textnormal{(\texttt{#1})}}}
\newcommand{\glsec}[1]{\S\ref{gl:#1}}
\newcommand{\glp}[1]{\bigl(#1\bigr)_{[n]}}
\newcommand{\glco}[1]{[z^{#1}]}
\newcommand{\glnn}{\succeq 0}
\newcommand{\glpos}{\succ 0}
\newcommand{\glT}{\mathtt{T}}
\newcommand{\glW}[1]{\mathtt{#1}}
\newcommand{\glY}{\widehat Y}
\newcommand{\glt}{\widetilde T}
\newcommand{\glsmalltab}{\small\renewcommand{\arraystretch}{1.18}\setlength{\tabcolsep}{5pt}}
\newcommand{\glscript}[1]{\href{https://github.com/artnoage/litts-game-lean/blob/1eddaa800e0b31ff08e4342a7708b71ef774408e/general-laws/scripts/#1}{\texttt{#1}}}
\setlength{\emergencystretch}{1.4em}
\section{Proof of Theorem~\texorpdfstring{\ref*{thm:alllaws}}{25}}\label{gl:proof}

\subsection{The strict bound and the plan of proof}\label{gl:statement}
Let the letters be independent with a common law on a finite alphabet.
Every letter has positive probability. The weight $w(X)$ of a word is the
product of its letter probabilities. Let $A\ne B$ have length $\ell\ge2$ and
equal weight $\pi=w(A)=w(B)$. Write $N_A,N_B$ for their numbers of occurrences
in a string of length $n$, counting overlaps. We shall prove that for every $n\ge0$,
\begin{equation}\label{gl:goal}
 p_A(n)=\mathbb P(N_A>N_B)<\tfrac12,\qquad
 p_B(n)=\mathbb P(N_B>N_A)<\tfrac12 .
\end{equation}
We may merge all letters absent from both words into one letter.
The length restriction matters. For the one-letter words of a fair coin
each probability is $1/2$ at $n=1$.

The difficulty is already visible in a pair $\glT^iY,Y\glT^i$. After an
occurrence of the first word, the next $i$ letters complete the second
with probability $p_{\glT}^{\,i}$, which can be close to one. We shall
isolate such a transition before bounding the other overlaps.
Most pairs admit a direct comparison at one positive argument of the
generating functions. The exceptions require separate factorizations.

\begin{center}\glsmalltab
\begin{tabular}{@{}ll@{}}
\toprule
Where & Task\\
\midrule
\glsec{identities}--\glsec{tools} & Turn the two margins into coefficient inequalities.\\
\glsec{cover} & Decide which overlaps need separate treatment.\\
\glsec{constant}--\glsec{odd} & Remove long runs of a single letter.\\
\glsec{pure}--\glsec{impure} & Separate pure slides from other slides.\\
\glsec{ordinary} & Bound the remaining long words by one comparison.\\
\glsec{short} & Close the short cases by pattern and letter count.\\
\glsec{scripts}--\glsec{complete} & Locate the certificates and check that all pairs occur.\\
\bottomrule
\end{tabular}
\end{center}

\subsection{Generating functions and a test at one point}\label{gl:identities}
\subsubsection{Overlaps and hits}\label{gl:notation}
Use Section~\ref{sec:renewal} with $\gamma=1$. All series are formal unless evaluated
explicitly. Write $f\glnn$ for coefficientwise nonnegativity and $f\glpos$
when \emph{every} coefficient is positive.

For $1\le j<\ell$, the word $Y$ follows $X$ at shift $j$ if the suffix of
$X$ of length $\ell-j$ is the prefix of $Y$ of that length.
The shared part is the \emph{common word}, a border if $X=Y$.
The overlap polynomial $o_{XY}$ sums $w(Y')z^j$ over these shifts, where
$Y'$ consists of the last $j$ letters of $Y$. Put
\[
 a=o_{AA},\quad b=o_{BB},\quad u=o_{AB},\quad v=o_{BA},
 \qquad L=1-z,\quad S=\pi z^\ell .
\]
We use the polynomials
\begin{align*}
 R&=1+a+b-u-v, &J&=1-a+b, &J'&=1+a-b,\\
 P&=a+ab-uv, &P'&=b+ab-uv, &E&=1+a+b+ab-uv,\\
 G&=1+a+b+2ab-2uv, &D&=LE+S(1+R), &D_0&=L+2S .
\end{align*}
Thus $G=J+2P=J'+2P'$. After a hit of $A$ or $B$, let $U$ or $V$
count the next hit of the same word, respectively, and put $Z=F_{AB}F_{BA}$
for two changes of word. As in \eqref{eq:H}, set
\[
 H-1=ZH+UVH(H-1),\qquad H(0)=1,\qquad
 x=UH,\quad y=VH,\quad K_0=\frac H{1-xy}.
\]
All of $U,V,Z,H-1,x,y$ are nonnegative. Let $W_A,W_B$ generate the
strict win probabilities and put $M_X=1/L-2W_X$ for $X=A,B$. We use
\eqref{eq:du}, \eqref{eq:C}, \eqref{eq:order} and \eqref{eq:margin} in the form
\begin{align}
 DU&=LP+SR,\qquad D(U-V)=L(a-b), \label{gl:hit}\\
 C_0&=D(1+UV-Z)=LG+2SR,\qquad Q=C_0-2DUy,\qquad K_0=D/Q, \label{gl:den}\\
 W_B-W_A&=S\,\frac{a-b}{D}\,\frac RD K_0H,\label{gl:lead}\\
 M_B&=\frac G{C_0}+2S\,\frac R{C_0}\,\frac JQ\,y .\label{gl:margin}
\end{align}
The last identity uses $G\,DU-PC_0=SRJ$. The coefficient of $z^n$ in
$M_B$ is $1-2p_B(n)$. To obtain $M_A$, replace $J,y$ by $J',x$.
This exchange leaves $E,R,G,D,C_0,K_0$ unchanged.

For the short words we also need the refinement in Proposition~\ref{prop:refined}.
Denote its $T$ by $\glt$ to distinguish it from a letter. Set
\[
 \glt=D(1-Z-UV),\qquad F=\frac{G-2PV}{\glt},\qquad
 F_A=\frac{G-2P'U}{\glt}.
\]
Equations \eqref{eq:margin2}--\eqref{eq:DUF} and $C_0-\glt=2DUV$ yield
\begin{align}
 M_B&=F+2S\,\frac R{\glt}\frac JQ V(H-1),\label{gl:refinement}\\
 \frac R{\glt}&=\frac R{C_0}\left(1+\frac{2UV}{1-Z-UV}\right),
 & F&=\frac G{C_0}+2S\,\frac R{C_0}\frac J{\glt}V.\notag
\end{align}
Their derivation uses only the identities above, so it remains valid at
arbitrary letter probabilities. Exchanging the players replaces $F$ by $F_A$.

\subsubsection{From partial sums to coefficients}\label{gl:partial}
At a radius $r>1$ put $f_{[n]}=\sum_{j=0}^n f_jr^j$, with
$f_j=\glco{j}f$. A polynomial in a numerical bound denotes its value at
$r$ unless another argument is given. By \eqref{eq:prod},
\begin{equation}\label{gl:product}
 \glco n\frac f{1-z/r}=r^{-n}f_{[n]},\qquad
 (fh)_{[n]}=\sum_{m=0}^n f_m r^m h_{[n-m]}.
\end{equation}
In particular, multiplication by a nonnegative series preserves
nonnegative partial sums. The next comparison supplies the factor $1-z/r$.

\glstep{Root bound}
Let $c>0$ and $r>1$ satisfy $r\ge1+2\pi c r^\ell$. Then
\[
 \frac{1-z/r}{1-z+2\pi c z^\ell}\glpos .
\]
Indeed, if $e_n$ is the coefficient of the reciprocal of the denominator,
then $e_n=1$ for $0\le n<\ell$ and
$e_n=e_{n-1}-2\pi c e_{n-\ell}$ thereafter.
Inductively $e_n>e_{n-1}/r$ for $n\ge1$. The first $\ell-1$ comparisons
are strict since $r>1$, and the previous $\ell-1$ comparisons give
\[
 e_{n-\ell}<r^{\ell-1}e_{n-1},\qquad
 e_n>(1-2\pi c r^{\ell-1})e_{n-1}\ge e_{n-1}/r .
\]
The constant coefficient is one. This is the general-law version of
the argument in Lemma~\ref{lem:onerad}.

\glstep{Division bound (Lemma~\ref{lem:divide})}
Let $A_1,B_1\glnn$ be polynomials with zero constant terms and $B_1(r)<1$.
If $m\le F_{[n]}\le M$ for every $n$, $M\ge0$ and
$A_1(r)M\le m(1-B_1(r))$, then
\[
 0\le \glp{F/(1+A_1-B_1)}\le \frac M{1-B_1(r)} .
\]
In particular, take $F=1$, $N=1+X-Y$, $M_*=1/(1-Y(r))$,
with $X,Y$ as above. If $X(r)M_*\le1$, the same recurrence applied
to $1/N=1-X/N+Y/N$ gives
\begin{equation}\label{gl:division}
 1-X(r)M_*\le (1/N)_{[n]}\le M_* .
\end{equation}

\glstep{Lemma C (a criterion for division by $E$)}
Write $T_*=a+b+ab+uv$ at $r$ and assume $uv<1$.
For a polynomial $f$ with $f(0)=1$, let
$f^-=\sum_{f_j<0}|f_j|r^j$. If $T_*+f^-\le1$, then
$(f/E)_{[n]}\ge0$ for every $n$.
Indeed, \eqref{gl:division} for $X=a+b+ab$ and $Y=uv$ bounds
$e_n=(1/E)_{[n]}$ between $(1-T_*)/(1-uv)$ and $1/(1-uv)$.
By \eqref{gl:product}, the negative terms in $f$ can cost at most
$f^-/(1-uv)$, leaving
\[
 (f/E)_{[n]}\ge e_n-\frac{f^-}{1-uv}\ge\frac{1-T_*-f^-}{1-uv}\ge0 .
\]

\subsubsection{Transferring the estimates to both denominators}\label{gl:transfer}
The denominators $D$ and $C_0$ have different overlap terms. We compare
both with $D_0$, the denominator with all overlaps set to zero.

\glstep{Lemma T}
Let $E_i=1+a+b+iab-iuv$, so $E_1=E$ and $E_2=G$.
Suppose $r>1$, $D_0(r)\le0$ and, for all $n$,
\begin{equation}\label{gl:transferhyp}
 0\le \glp{(E_j-R)/E_i}\le1\quad(1\le i\le j\le2),
 \qquad (1/E)_{[n]}\ge0 .
\end{equation}
Then $R/D\glpos$, $G/C_0\glpos$, $R/C_0\glnn$.
Also $f/D\glnn$ whenever $f/E$ has nonnegative partial sums at $r$.

\begin{proof}
Expand
\[
 D=D_0 E-S(G-R+a+b),\qquad C_0=D_0G-2S(G-R).
\]
Thus $D=ED_0(1-\Gamma)$ and $C_0=GD_0(1-\Gamma')$, with
\[
 \Gamma=\frac{S(G-R+a+b)}{E D_0},\qquad
 \Gamma'=\frac{2S(G-R)}{G D_0}.
\]
The two quotients $(G-R)/E,(G-R)/G$ have nonnegative partial sums by
\eqref{gl:transferhyp}, and $(a+b)/E$ does by \eqref{gl:product}.
Division by $D_0$ turns each of these partial-sum bounds into a
coefficient bound by the root bound with $c=1$. Both $\Gamma$ and
$\Gamma'$ are therefore nonnegative with zero constant term.
Expand the remaining factors geometrically in
\[
 \frac fD=\frac{f/E}{D_0}\frac1{1-\Gamma},\qquad
 \frac G{C_0}=\frac1{D_0}\frac1{1-\Gamma'},\qquad
 \frac R{C_0}=\frac{R/G}{D_0}\frac1{1-\Gamma'} .
\]
The upper bounds in \eqref{gl:transferhyp} show that
$R/E=1-(E-R)/E$ and $R/G=1-(G-R)/G$ have nonnegative partial sums.
Their constant terms are one. Strict positivity where claimed follows
from the strict root bound.
\end{proof}

\glstep{The first two inequalities (Proposition~\ref{prop:test})}
At a point $r>1$ with $D_0(r)\le0$, define
$m(u,v)=2uv/(u+v)$, with $m(0,0)=0$. Then
\[
 u+v+2ab\le1,\qquad a+b+2ab+m(u,v)\le1
\]
imply \eqref{gl:transferhyp}. First, $u+v\le1$, so $uv\le1/4$ and
$uv\le m(u,v)$. Hence $T_*\le1$ and Lemma~C applies to $f=1$.

For $1\le i\le j\le2$, put $q_n=((E_j-R)/E_i)_{[n]}$ and
$\kappa_n=(u+v+jab)_{[n]}$. The latter increases weakly from zero
and is at most one. Since $E_j-R=u+v+jab-juv$, the product rule gives
\[
 q_n=\kappa_n-\sum_{m=1}^n [z^m](a+b+iab)\,r^m q_{n-m}
             -\sum_{m=1}^n [z^m](uv)\,r^m(j-iq_{n-m}).
\]
Assume inductively that $0\le q_k\le\kappa_k$ for $k<n$. Then
$i\le j$ gives $q_n\le\kappa_n$. For the reverse inequality,
$(uv)_{[n]}$ is bounded by both $u(r)v_{[n]}$ and $v(r)u_{[n]}$.
Average with weights $v(r),u(r)$, respectively, to get
\[
 (uv)_{[n]}\le\frac{u(r)v(r)}{u(r)+v(r)}(u+v)_{[n]}
               \le\tfrac12 m(u,v)\kappa_n ,
\]
where the zero case is immediate. Using $q_{n-m}\le\kappa_n$ now gives
$q_n\ge\kappa_n(1-a-b-iab-jm(u,v)/2)\ge0$. This also starts the induction.

\glstep{The one-point test}
In what follows a triple of test values always denotes, in order,
\begin{equation}\label{gl:testvalues}
 \mathcal T_1=u+v+2ab,\qquad
 \mathcal T_2=a+b+2ab+m(u,v),\qquad
 \mathcal T_3=a+b+ab+uv+\max(a,b).
\end{equation}
We ask for one $r>1$ with $1-r+2\pi r^\ell\le0$ at which all three
values are at most one. The third inequality applies Lemma~C to $J,J'$,
since each negative part costs at most $\max(a,b)$. By Lemma~T,
$J/D,J'/D\glnn$. The reduction below now proves \eqref{gl:goal}.
Every test quantity is nondecreasing in the four overlaps. In particular
one can insert upper bounds on the letter weights throughout.

\subsection{Four signs, two comparison lemmas and an overlap bound}\label{gl:tools}
\subsubsection{Reduction to a common denominator}\label{gl:reduction}
In \eqref{gl:margin}, the factor $y$ is nonnegative. For $J/Q$ we can
use either $J/D$ or $J/C_0$. Indeed,
\[
 \frac1Q=\frac{K_0}{D}=\frac{(1-Z+UV)K_0}{C_0},
 \qquad (1-Z+UV)K_0=\frac{1+UVH^2}{1-UVH^2}\glnn .
\]
The last equality follows from $(1-Z+UV)H=1+UVH^2$.
Consequently the four \emph{$C_0$ signs}
\begin{equation}\label{gl:signs}
 \frac G{C_0}\glpos,\qquad
 \frac R{C_0}\glnn,\qquad
 \frac J{C_0}\glnn,\qquad
 \frac{J'}{C_0}\glnn
\end{equation}
imply $M_A,M_B\succeq G/C_0\glpos$. The last two signs can equally well
be replaced by $J/D,J'/D\glnn$ or by bounds on $J/Q,J'/Q$ directly.
For a few short words we will use \eqref{gl:refinement} instead.

If $a=b$, Proposition~\ref{prop:exch} gives equal win probabilities. A tie has positive
probability at every length. A constant string avoids two nonconstant
words, while a string alternating their two letters avoids two distinct
constant words. A constant and a nonconstant word cannot have $a=b$,
since only the former has shift one. Henceforth suppose $a\ne b$.

\subsubsection{Lemma P. Recovering strict positivity}\label{gl:P}
If $R/C_0\glnn$, then $G/C_0\glnn$, and the latter is strictly positive
if $R/C_0$ has infinitely many positive coefficients.

\begin{proof}
The coefficients of $G/C_0$ can only decrease, since
\[
 (1-z)G/C_0=1-2S\,R/C_0,\qquad
 [z^n]G/C_0=1-2\pi\sum_{j=0}^{n-\ell}[z^j]R/C_0.
\]
We show that they tend to zero. By the weighted circle formula (Theorem~\ref{thm:circle}),
$1/D=\exp(\sum_{k\ge1}N_kz^k/k)$, with $N_k$ the weight of the $k$-periodic
strings avoiding both words. Testing disjoint length-$\ell$ blocks for $A$
gives $N_k\le(1-\pi)^{\lfloor k/\ell\rfloor}$. Thus $D$ has no zero on
$|z|\le1$. By Lemma~\ref{lem:one},
\[
 U(1)=V(1)=\theta=\pi R(1)/D(1)\in(0,1).
\]
Indeed, $\theta=0$ would force $U=V=0$ and then $a=b$ by \eqref{gl:hit}.
The identity $1+UV-Z-U-V=L/D$ gives $Z(1)=(1-\theta)^2$. Hence
\[
 |Z-UV|\le Z(1)+U(1)V(1)=(1-\theta)^2+\theta^2<1\qquad (|z|\le1).
\]
Now $C_0=D(1+UV-Z)$ has no zero on that disc. The rational function
$G/C_0$ has radius of convergence greater than one, as required.
A nonincreasing sequence tending to zero is nonnegative, and is positive
if it decreases strictly infinitely often.
\end{proof}
The exclusion $a=b$ matters here. For $\glT^{\ell-1}X,X\glT^{\ell-1}$
on two letters, successive hits alternate, $U=V=0$, $Z(1)=1$ and
$C_0(1)=0$.

\subsubsection{Lemma E. Adjusting the comparison radius}\label{gl:E}
The direct comparison uses $D_0=L+2S$. In the exceptional classes
we change the factor multiplying $S$ so that a single upper bound
on partial sums suffices.

Suppose $C_0=LG_0+2S\Psi$, $G_0(0)=1$, $\glY>0$,
$r>1$, $r\ge1+2\pi\glY r^\ell$ and $(\Psi/G_0)_{[n]}\le\glY$ for all $n$.
Then $(1-z/r)G_0/C_0\glnn$, and $f/C_0\glnn$ whenever $f/G_0$ has
nonnegative partial sums at $r$. If also $f(0)>0$, then $f/C_0\glpos$.

\begin{proof}
Put $D_{\glY}=L+2S\glY$. We have
\[
 C_0=G_0D_{\glY}(1-\Delta),\qquad
 \Delta=2S\,\frac{1-z/r}{D_{\glY}}\,
              \frac{\glY-\Psi/G_0}{1-z/r}\glnn
\]
by the root bound and \eqref{gl:product}. Since $\Delta(0)=0$,
\[
 \frac f{C_0}=\frac{f/G_0}{1-z/r}\,
              \frac{1-z/r}{D_{\glY}}\,\frac1{1-\Delta}.
\]
The middle factor is strictly positive and the final one has constant
term one. Taking $f=(1-z/r)G_0$ gives the first assertion.
\end{proof}
No lower bound on $(\Psi/G_0)_{[n]}$ enters. For $\Psi=R$, $G_0=G$ and
$\glY=1$ the comparison is that of Lemma~\ref{lem:onerad} in probability weights.

\subsubsection{Extension to unused letters}\label{gl:extension}
Suppose both words use letters in a set of total mass $s<1$.
Condition the law on that set and use $z'=sz$. In the new variable
every overlap polynomial and $S$ agree with those of the conditional
law. Only $L$ changes, from $1-z'$ to $(1-z')-(1/s-1)z'$.
Writing $C_0^{(s)}$ for the original denominator and $C_0$ for the
conditional one, we have
\[
 C_0^{(s)}=C_0-(1/s-1)z'G,\qquad
 \frac f{C_0^{(s)}}=\frac{f/C_0}{1-(1/s-1)z'G/C_0}.
\]
Once $G/C_0\glnn$, the last denominator has a nonnegative reciprocal
with constant term one. Thus all of \eqref{gl:signs} transfer, including
strictness. The one-point test also transfers by monotonicity at fixed
$r$, since all letter weights in the words decrease.

For two letters $x,y$ this reduces equal counts to a coin with bias
$p_x/s$. Unequal counts force $p_x=p_y$, so the conditional coin is fair.
This argument transfers the signs. The win probabilities themselves can change.

\subsubsection{The one-third bound and its refinements}\label{gl:third}
A new border is a border of the previous border. This makes the successive
overlap weights decrease geometrically, except when all the remaining
borders are constant. That whole tail can be bounded in one step.

\glstep{Lemma~\ref{lem:third} and the cross-overlap variant}
For a nonconstant $A$, $a(1)\le1/3$. In the class $\mathrm N_0$ of
\glsec{cover}, where no slide is possible and no letter occurs more than
$\ell-2$ times in either word, also $u(1),v(1)\le1/3$.

\begin{proof}
Let $d_1<d_2<\cdots$ be the self-overlap shifts of $A$ and $O_i$ the
border of length $\ell-d_i$. To pass to the next weight, multiply by
the weight of the last $d_{i+1}-d_i$ letters of $O_i$. If they are
all $y$, periodicity forces $O_i$ to be constant. The same argument
applies to $A$ at its first shift. Any string with two distinct letters
weighs at most $1/4$.

Suppose the constant borders are $y^m,\ldots,y$. Write $q=p_y$,
$\Gamma=1+q+\cdots+q^{m-1}$, and let $O$ be the preceding nonconstant
border or $A$ itself. It begins and ends in $y^m$, so $|O|\ge2m+1$.
The weight $W$ of the last $|O|-m$ letters contains $m$ factors of $q$
and a factor at most $1-q$. The entire tail therefore costs at most
\[
 W\Gamma\le q^m(1-q)\frac{1-q^m}{1-q}
          =q^m(1-q^m)\le\tfrac14 .
\]
Thus $a(1)\le\sum_{j\ge1}4^{-j}=1/3$.

For $u$, use the suffixes of $A$ that are prefixes of $B$. Each shorter
common word is a border of the longer one. At the first shift the new
letters in $B$ cannot all be equal because the pair has no slide.
Only the case in which \emph{all} common words are constant requires a
new bound. Write them as $y^m,\ldots,y$ and let $W$ be the weight of the
last $\ell-m$ letters of $B$. At least two of these letters differ from
$y$. If $y$ also occurs, then $W\le q(1-q)^2$. Otherwise there are two
distinct non-$y$ letters, so $W\le(1-q)^2/4$. In both cases
$u(1)=W\Gamma\le1/4$. Exchange $A,B$ for $v$.
\end{proof}

Three refinements will be useful.
\begin{enumerate}
\item A nonconstant word of length at least three has weight at most
$4/27$, and one of length at least four has weight at most $27/256$.
Indeed a length-$j$ word has maximum weight at the empirical letter
frequencies, and the largest nonconstant value occurs at counts $(j-1,1)$.
\item In $\mathrm N_0$ a nonalternating word has first shift at least
three, if any. If all its borders are constant, at least two letters
outside the leading run differ from $y$, giving
\[
 a(1)\le q^m(1-q^m)(1-q)\le x(1-x)^2\le4/27,\qquad x=q^m .
\]
\item At $r\ge1$, if the longest common word or border is nonconstant,
a first shift $j$ of weight $W_0$ gives the upper bound
$W_0r^j(1+r^{\ell-1-j}/3)$ by applying the tail bound to it.
For a constant longest word use $r^{\ell-1}$ times the sum at one.
\end{enumerate}

\subsection{Which pairs need a separate factorization?}\label{gl:cover}
First remove constant and nearly constant words, whose self-overlaps can
be large. For the other pairs we ask whether one word can follow the
other by repeating a single letter.

Call such a cross-overlap a \emph{slide}. Up to exchanging the words, it
has the form
\[
 A=X_0Y,\qquad B=Y\glT^i,\qquad |X_0|=i,\qquad
 w(X_0)=t^i,\quad t=p_{\glT}.
\]
The last equality uses $w(A)=w(B)$. A slide is \emph{pure} if $X_0=\glT^i$,
and \emph{impure} otherwise. In the latter case some other letter in $X_0$
has probability at least $t$, whence $t\le1/2$. For $i\ge2$ its weight is
at most $1/4$. For $i=1$ the first letter of $A$ and the last of $B$ are
distinct and equally likely. We call this a \emph{twin slide}.
If the words have identical letter counts, every slide is pure.

Take the first applicable row of the following table. This makes the
classes disjoint even for pairs with more than one cross-overlap.
\begin{center}\glsmalltab
\begin{tabular}{@{}l>{\raggedright\arraybackslash}p{.58\linewidth}l@{}}
\toprule
Class & Condition & Proof for $\ell\ge7$\\
\midrule
C & One word is constant. & \glsec{constant}\\
O & One word has $\ell-1$ copies of some letter. & \glsec{odd}\\
P & A pure slide occurs. & \glsec{pure}\\
I & There is a slide, and every slide is impure. & \glsec{impure}\\
$\mathrm N_0$ & There are no slides. & \glsec{ordinary}\\
\bottomrule
\end{tabular}
\end{center}
For P, $Y$ has at least two letters different from $\glT$, since
otherwise the pair belongs to C or O. At length three that would leave
$\glT XZ,XZ\glT$ with three different letters and $a=b=0$.
With a biased two-letter law equal weight forces equal counts, so class I
is empty. Section~\ref{gl:short} treats the short cases left over from
O and P. The full list by length is in \glsec{complete}.

\subsection{Class C. One constant word, length at least seven}\label{gl:constant}
Let $A=x^\ell$, $p=p_x$ and $\zeta=pz$. If $B=y^\ell$ then $p_y=p$
and $a=b$. Otherwise some letter of $B$ different from $x$ has probability
at least $p$. Hence $p\le1/2$, with equality only for the fair coin.
The large self-overlap of $A$ is a geometric sum. Multiplication by
$1-\zeta$ leaves just its endpoints.

Let $i,j$ be the lengths of the initial and final runs of $x$ in $B$,
and $e\le f$ the numbers $\ell-i,\ell-j$ in increasing order.
Since $i+j\le\ell-1$, we have $e+f\ge\ell+1$. Then
\[
 a=\sum_{d=1}^{\ell-1}\zeta^d,\qquad S=\zeta^\ell,\qquad
 \{u,v\}=\{g,h\},\quad
 g=\sum_{d=e}^{\ell-1}\zeta^d,\quad h=\sum_{d=f}^{\ell-1}\zeta^d .
\]
Indeed the overlap in $k$ letters $x$ weighs $w(B)/p^k=p^{\ell-k}$.
For $k\le\min(i,j)$ the word $x^k$ is a border of $B$, whence
$b\succeq h$. Also $a\succeq g$.

\subsubsection{Bob's factor}\label{gl:bob}
The identity $\zeta(1+a)=a+S$ gives
\[
 J-L(1+a+b)-2S=z(1+a+b)-2a-2S
       =(1/p-2)\zeta(1+a+b)+2\zeta b\glnn .
\]
By Corollary~\ref{cor:circle}, $1/D\glnn$. Now
$Q=L(1+a+b)+2S-2D(Z+UV(H-1))$ and $1/Q=K_0/D$, so
\begin{equation}\label{gl:JQ}
 \frac JQ
 =1+K_0\left(\frac{(1/p-2)\zeta(1+a+b)+2\zeta b}{D}
                +2(Z+UV(H-1))\right)\succeq1 .
\end{equation}
This holds at every length. By \glsec{reduction} only
$G/C_0\glpos$, $R/C_0\glnn$ and $J'/C_0\glnn$ remain.

\subsubsection{Choosing the radius and removing the long run}\label{gl:collapse}
Set $r=1+2.3\pi$ with $\pi=p^\ell\le2^{-\ell}$ and $\rho=pr$.
For $\ell\ge7$,
\[
 r^\ell\le1.15,\qquad r^{\ell-1}\le1.113,\qquad
 r^2\le1.0363,\qquad \rho\le .5090,\qquad S(r)\le .0089 .
\]
For instance, $(1+2.3\,2^{-\ell})^{\ell-1}$ decreases for $\ell\ge7$
by logarithmic differentiation, and the same holds with exponent $\ell$.
Thus $D_0(r)\le0$. Use Lemma~E with $G_0=G$, $\Psi=R$ and $\glY=1$.
It suffices to obtain nonnegative partial sums for
\begin{equation}\label{gl:three}
 1/G,\qquad R/G,\qquad J'/G .
\end{equation}
Indeed, the first also gives $(R/G)_{[n]}\le1$ because
$G-R=g+h+2(a-g)b+2g(b-h)\glnn$. Direct multiplication yields
\begin{align*}
 (1-\zeta)G&=1+(1+\zeta)b-Y,\qquad Y=S(1+2(b-h))+2\zeta^e h\glnn,\\
 (1-\zeta)R&=1-\zeta^e+(1-\zeta)(b-h),\\
 (1-\zeta)J'&=1-S-(1-\zeta)b .
\end{align*}
These identities let us apply \eqref{gl:division} to short numerators.

\subsubsection{A nonalternating opponent}\label{gl:nonaltC}
Here $\beta=b(r)\le .279$. If the longest border is nonconstant,
the first shift is at least three, so $b(1)\le(4/27)(4/3)$ by
\glsec{third}. Constant borders alone give $b(1)\le1/4$.
In either case $b(r)\le1.113/4$. Since $e+f\ge\ell+1$,
\[
 Y(r)\le S(r)(1+2\beta)+\frac{2\rho^{\ell+1}}{1-\rho}\le .0323,
 \qquad M=\frac1{1-Y(r)}\le1.034 .
\]
Apply \eqref{gl:division} to $(1-\zeta)G$. Subtract the negative
terms of each numerator at cost at most $M$ times its weight. This gives
\begin{align}
 (1/G)_{[n]} &\ge1-((1+\rho)\beta+\rho)M\ge .03,\notag\\
 (R/G)_{[n]} &\ge1-((1+\rho)\beta+\rho^2+\rho\beta)M\ge .14
                         \qquad(e\ge2),\label{gl:Clowers}\\
 (J'/G)_{[n]}&\ge1-((1+\rho)\beta+S(r)+\beta)M\ge .26.\notag
\end{align}
If $e=1$, then $B=x^{\ell-1}y$ or its reversal. Here $b=h=0$ and
$(R/G)_{[n]}\ge1-\rho M>0$.

\subsubsection{An alternating opponent}\label{gl:altC}
If $B$ alternates between $y$ and $y'$, let
$\zeta'=p_yp_{y'}z^2$ and $\sigma=\zeta'(r)\le .2591$.
Then $b=\zeta'+\cdots+(\zeta')^k$ for
$k=\lfloor(\ell-1)/2\rfloor\ge3$, and $e\ge\ell-1\ge6$.
In particular $h$ is either zero or the last monomial $\zeta^{\ell-1}$.
Remove this second geometric sum by writing
\[
 N=(1-\zeta)(1-\zeta')G=1+X-Y_1,\qquad
 X=\zeta\zeta'+\zeta'Y,\quad
 Y_1=(1+\zeta)(\zeta')^{k+1}+Y.
\]
We have
\[
 Y(r)\le S(r)\left(1+\frac{2\sigma}{1-\sigma}\right)+2\rho^{12}\le .0157,
 \quad Y_1(r)\le .0225,\quad \frac1{1-Y_1(r)}\le1.024 .
\]
Here and below the bounds follow by substituting $r\le1+2.3/128$,
$\rho\le r/2$, $\sigma\le r^2/4$, $S(r)\le(r/2)^7$ before rounding.
By \eqref{gl:division}, $(1/N)_{[n]}\in[.860,1.024]$ and $1/N$ agrees
with $1$ through degree two.

For $1/G$ the numerator is $1-\zeta-\zeta'+\zeta\zeta'$.
The first three partial sums are $1,1-\rho,1-\rho-\sigma$, all above
$.23$. From degree three the lower bound is
$.860(1+\rho\sigma)-1.024(\rho+\sigma)\ge .18$.
For the remaining two quotients the numerators are
\begin{align*}
 (1-\zeta)(1-\zeta')R
 &=1-\zeta\zeta'-\zeta^e(1-\zeta')-(1-\zeta)(\zeta')^{k+1}
                             -(1-\zeta)(1-\zeta')h,\\
 (1-\zeta)(1-\zeta')J'
 &=1-2\zeta'+\zeta\zeta'-S(1-\zeta')+(1-\zeta)(\zeta')^{k+1}.
\end{align*}
Bounding the negative terms as before gives
\[
 \begin{aligned}
 (R/G)_{[n]} &\ge .860-1.024\bigl(\rho\sigma+\rho^6+
                         \rho\sigma^4+(1+\rho\sigma)\rho^6\bigr)\ge .65,\\
 (J'/G)_{[n]}&\ge .860-1.024(2\sigma+S(r)+\rho\sigma^4)\ge .31 .
 \end{aligned}
\]
This completes \eqref{gl:three}, and hence the proof for C at length
at least seven.

\subsection{Class O. One exceptional letter}\label{gl:odd}
Write $A=\glT^i X\glT^m$, with $X\ne\glT$, $i,m\ge0$,
$\ell=i+m+1$. The nonconstant opponent $B$ falls into one of three
cases.
\begin{itemize}
\item O1 has $B=\glT^{i'}X\glT^{m'}$.
\item O2 has $B=\glT^{i'}X'\glT^{m'}$ with $X'\notin\{X,\glT\}$.
\item O3 has at least two letters different from $\glT$.
\end{itemize}
We treat O1 and O2 at every length and O3 for $\ell\ge7$.
For the first two, the overlap polynomials consist of blocks of powers
of $q=tz$. We choose a comparison ratio $\beta$ just large enough to
control these blocks. The last case will return to the one-point test.

Throughout \glsec{odd} put
\[
 \begin{gathered}
 t=p_{\glT},\qquad k=p_X,\qquad H_*=1-t,\qquad
 \kappa=k/H_*\in(0,1],\\
 h=H_*/t,\qquad e=k/t,\qquad \pi=kt^{\ell-1},\qquad S=e q^\ell,\qquad c=1/C_0 .
 \end{gathered}
\]
By Lemma~P and \eqref{gl:signs} it suffices to show
$Rc\glnn$ with infinitely many positive coefficients and
$(1\pm(a-b))c\glnn$.

\subsubsection{Choosing the comparison ratio}\label{gl:ratio}
Let $\beta=t+gH_*$, $0\le g<1$, and $\xi=t/\beta$.
Suppose
\[
 C_0=L(1+w)+2H_*z\Phi,\quad w\glnn,\quad w_0=w_1=\Phi_0=0 .
\]
Use partial sums at $r=1/\beta$. Writing $L=(1-\beta z)-(1-\beta)z$
gives $(1-\beta z)c=1/(1-\mathcal X)$, where $\mathcal X(0)=0$ and
\begin{equation}\label{gl:float}
 [z^{n+1}]\mathcal X
 =\beta^n\bigl((1-\beta)(1+w_{[n]})-2H_*\Phi_{[n]}\bigr)-w_{n+1}.
\end{equation}
If these coefficients are nonnegative then $(1-\beta z)c\glpos$, because
the first one is $1-\beta>0$. Consequently
\begin{equation}\label{gl:ratioest}
 c_{n-j}\le\beta^{-j}c_n\quad(0\le j\le n),\qquad
 [z^n](fc)\le f(1/\beta)c_n\quad(f\glnn).
\end{equation}
Also $fc\glnn$ if $f/(1-\beta' z)\glnn$ for some $\beta'\in[t,\beta]$,
since $(1-\beta'z)c=(1-\beta z)c+(\beta-\beta')zc\glpos$.

At $z=1/\beta$ a block $e(q^{N+1}+\cdots+q^{N+n})$ has value $en$
when $g=0$, and $\kappa\xi^N(1-\xi^n)/g$ when $g>0$.
For a positive integer $M$ use $g=0$ if $hM\le1$. Otherwise choose
$g\in(0,1)$ with
\[
 \xi^M=1-g,\qquad\text{equivalently}\qquad (1+gh)^M(1-g)=1 .
\]
The left side of the latter equation starts at one, has derivative
$hM-1>0$ at zero and vanishes at one.

\subsubsection{Ordering the positions}\label{gl:order}
If $i=i'$ in O2, then $a=b$. Otherwise swap the players to write
$i'=i-s$ and $m'=m+s$ with $s\ge1$.
Reversing both words and exchanging them sends
$(i,m;i',m')$ to $(m',i';m,i)$, preserving the problem.
If $i\le m$ or $m'\le i'$, choose the orientation with $i\le m$
(case I). Otherwise $m-s<i'<m+s$. At $i'=m$ the two self-overlaps
coincide (case II). By the same symmetry we may take
$i'=m+\lambda$, $1\le\lambda<s$, in all other cases (case III).

\subsubsection{O1, case I}\label{gl:O1I}
Here $1\le s\le i\le m$. Summing the runs on the two sides of $X$ gives
\[
 W=a-b=e\sum_{j=m+1}^{m+s}q^j,\qquad R=1-q^s,\qquad
 C_0=L(1+W)+2H_*zq^i W .
\]
Use $M=m$ in \glsec{ratio}. The first exponent of $\Phi=q^i W$
is greater than the last of $W$. Thus while the term $w_{n+1}$ in
\eqref{gl:float} is present, $\Phi_{[n]}=0$.

If $hm>1$, then $1-\beta=(1-g)H_*\ge k\xi^m$, which pays for
$w_{n+1}/\beta^n=k\xi^n$ throughout that block. Afterwards let
$x_*=\xi^s\ge1-g$ and $d=1-x_*\le g$. At $1/\beta$,
$W=\kappa(1-g)d/g$. Since $\xi^i\le x_*$, it suffices to show
\[
 (1-g)+(1-g-2x_*)W\ge0 .
\]
When $2x_*>1-g$, this follows from $(1+g-2d)d\le g$. For $g\le1/3$
the left side increases up to $(1-g)g$ on $[0,g]$, and for $g\ge1/3$
its maximum is at most $(1+g)^2/8\le g$.

If $hm\le1$, then $\beta=t$. The two checks reduce to
$1-\kappa\ge0$ and $1+es-2es\ge0$, true since $es\le hm\le1$.
Thus \eqref{gl:float} always gives $(1-\beta z)c\glpos$.
Now $R/(1-q)=1+\cdots+q^{s-1}$, so $Rc\glpos$.
In both regimes $W(1/\beta)\le1$. Equation~\eqref{gl:ratioest}
gives $(1\pm W)c\glnn$.

\subsubsection{O1, case III. The two signs involving the difference}\label{gl:O1III}
Now $i'=m+\lambda$, $1\le\lambda<s$ and $i=i'+s$. Directly from
the overlaps,
\begin{align*}
 a&=e\sum_{j=1}^m q^{\ell-j},&
 b&=a+W,\qquad W=e\sum_{j=m+s+1}^{i'+s}q^j,\\
 \epsilon&=e\sum_{j=i'+1}^{m+s}q^j,&
 R&=1-q^s-\epsilon .
\end{align*}
The denominator takes the form
\[
 C_0=L(1+W)+2H_*z\Phi,\qquad
 \Phi=q^{i'}W+a\epsilon+(1-\kappa)q^{i'+s}\epsilon .
\]
Take $M=m+s$. The first exponent of $\Phi$ is $\ell$ and the last of
$W$ is $i'+s<\ell$. Again the two terms in \eqref{gl:float} that could
make it negative enter at different stages.

If $hM>1$, the block of $W$ is covered by $1-\beta=(1-g)H_*\ge k\xi^M$.
For the subsequent terms put
\[
 A_*=\xi^m,\quad \Lambda=\xi^\lambda,\quad Y_*=\xi^s,\quad
 \alpha=1-A_*,\quad d=1-Y_*,\quad \eta=1-\Lambda\le d .
\]
Thus $1-g=A_*Y_*$, $g=\alpha+A_*d$. Write $\rho=\alpha/g$,
$\psi=1-\rho$ and $P_\kappa=\kappa(1-\kappa\psi)$.
Evaluating at $1/\beta$, we have
$W=\kappa A_*Y_*\eta/g$ and $\epsilon=\kappa A_*(d-\eta)/g$.
Substitution and division by $A_*^2Y_*/g$ turn
$(1-g)(1+W)\ge2\Phi$ into
\begin{equation}\label{gl:O1ineq}
 d+\alpha/A_*\ \ge\
 \kappa\eta(2\Lambda-Y_*)+2\Lambda(d-\eta)P_\kappa .
\end{equation}
For $P_\kappa\le1/2$, the right side is at most
$\eta(1+d-2\eta)+(1-\eta)(d-\eta)=d-\eta^2$.
For $P_\kappa>1/2$ we must have $\psi<1/2$, since otherwise
$\kappa(1-\kappa\psi)\le1/2$ on $[0,1]$. It follows that
$P_\kappa\le1-\psi=\rho$. The same estimate with the excess over
$1/2$ retained gives at most
\[
 d+2d(\rho-1/2)
 =d+d\,\frac{\alpha-A_*d}{\alpha+A_*d}
 \le d+\alpha/A_* .
\]

If $hM\le1$, take $\beta=t$. The block of $W$ costs at most $k\le H_*$.
Afterwards we need
\[
 e\lambda+2e(s-\lambda)(em+1-\kappa)\le1 .
\]
With $\mu=hm$ and $\sigma=hs$ we have $\mu+\sigma\le1$. The left
side is affine in $\lambda$ on $[0,s]$, so it is at most
$\max\{\kappa\sigma,2\kappa\sigma(1-\kappa\sigma)\}\le1$.
Finally $W(1/\beta)$ equals $\kappa(1-g)\eta/g\le1$ when $g>0$,
since $\eta\le d\le g$, and $e\lambda\le1$ otherwise.
This proves $(1\pm(a-b))c\glnn$.

\subsubsection{O1, case III. The sign of $R/C_0$}\label{gl:O1R}
The preceding comparison need not pay for both subtractions in $R$.
We use instead a factor common to $R$ and $C_0$ up to positive terms.
Write $\omega=1-\kappa$, $\delta=s-\lambda\ge1$ and define
\[
 F_*=(1-q)(1+W)-e q^{i'+1},\qquad
 N_*=1+W-2\Phi-\kappa q^{i'} .
\]
Since $L=1-q-hq$ and
$e q^{i'+1}(1+\cdots+q^{s-1})=\epsilon+W$,
\begin{equation}\label{gl:factorR}
 C_0=F_*-hqN_*,\qquad
 R=F_*(1+q+\cdots+q^{s-1})+q^sW .
\end{equation}
Moreover $F_*=(1-q)(1-\theta_*)$ with
\[
 \theta_*=e\left(\sum_{i'<j\le m+s}q^j+
                  \sum_{j>i'+s}q^j\right)\glnn ,
\]
so $1/F_*\glnn$. It remains to control $N_*/F_*$.

\glstep{Claim}
Write $N_*/F_*=\sum_{n\ge0}g_nq^n$. Then $g_n=1$ for $n<i'$, and
\[
 g_{i'+y}\ge\omega+e\min(y,m)\quad(y\ge0),\qquad
 g_{i'+y}=\omega+ey\quad(0\le y\le i').
\]

\begin{proof}
Put $G_*(n)=\sum_{0\le j\le n}g_j$ (zero for $n<0$) and
$\Phi'_n=\sum_{0\le j\le n}[q^j]\Phi$. Multiplying
$N_*/F_*=N_* /(1-q)+\theta_* N_*/F_*$ out first gives
$g_n=1$ for $n<i'$. For $n=i'+y$ it gives
\begin{equation}\label{gl:induction}
 \begin{aligned}
 g_n={}&\omega+e\min\{\lambda,(y-\delta)_+\}-2\Phi'_n\\
       &+e\bigl(G_*(y-1)-G_*(y-\delta-1)\bigr)+eG_*(y-s-1).
 \end{aligned}
\end{equation}
Here $x_+=\max(x,0)$ and $\Phi'_n=0$ for $y\le m+s$.
Induct on $y$.

\emph{For $y\le i'$}, the sums use only the initial ones. The three
multipliers of $e$ add to $y$, according as $y\le\delta$,
$\delta<y\le s$ or $s<y$.

\emph{For $i'<y\le m+s$}, those multipliers add to at least $m$.
If $y\le\delta$, then $G_*(y-1)\ge i'$. Otherwise the first and last
multipliers together give $y-\delta$, since $y-s-1<i'$.
If this falls short of $m$, the middle difference contains the
$i'-(y-\delta)$ ones with indices from $y-\delta$ to $i'-1$.

\emph{For $y=m+s+\tau$, $1\le\tau\le\lambda$}, we have
$\Phi'_n=e\tau$, $G_*(y-s-1)=m+\tau$.
Dropping the nonnegative middle difference gives
$g_n\ge\omega+e(\lambda-\tau+m)\ge\omega+em$.

\emph{For $\tau=\lambda+\rho$, $\rho\ge1$}, put
$\Phi_2=\sum_{b=1}^{\delta}\min\{m,(\rho-b)_+\}$. Summing the three
parts of $\Phi$ gives
\[
 \Phi'_n=e\lambda+e^2\Phi_2+\omega e\min(\delta,\rho),\qquad
 G_*(y-s-1)=i'+\sum_{0\le x<\rho} g_{i'+x}.
\]
Thus \eqref{gl:induction} becomes
\[
 g_n=\omega+em+
 e\left(\sum_{x=0}^{\rho-1}g_{i'+x}
   +\sum_{j=0}^{\delta-1}g_{i'+\lambda+\rho+j}
   -2\omega\min(\delta,\rho)-2e\Phi_2\right).
\]
All indices on the right are below $n$. By induction the parenthesis
is bounded below by
\[
 \omega|\rho-\delta|
 +e\left(\sum_{b=1}^{\rho}\min(\rho-b,m)
  +\sum_{j=0}^{\delta-1}\min(\lambda+\rho+j,m)-2\Phi_2\right)\ge0,
\]
because each sum dominates $\Phi_2$ term by term, with zero padding.
\end{proof}
Since $g_0=1$, the identity $F_*c=1/(1-hqN_*/F_*)$ gives $F_*c\glpos$.
Also $c=(F_*c)/F_*\glnn$. Equation~\eqref{gl:factorR} now gives
$Rc\glpos$ for all $h,\kappa,m$, completing O1.

\subsubsection{O2. Two different exceptional letters}\label{gl:O2}
Here $p_X=p_{X'}=k$ and $2\kappa\le1$. With
$f_j=e\sum_{d=\ell-j}^{\ell-1}q^d$, the four overlaps are
\[
 a=f_{\min(i,m)},\quad b=f_{\min(i',m')},\quad
 u=f_{\min(m,i')},\quad v=f_{\min(m',i)}.
\]

\emph{Case I.} We have $a=f_i$, $b=f_{i'}$, $u=b$, $v=a$,
so $R=1$ and $C_0=L(1+a+b)+2H_*z\kappa q^{\ell-1}$.
Take $M=m$. In the overlapping blocks of $a,b$ the term to subtract
in \eqref{gl:float}, after division by $\beta^n$, costs at most
$2k\xi^n\le H_*\xi^m\le(1-g)H_*$. At the end,
$2\kappa\xi^{\ell-1}\le1-g$. Also $a-b=f_i-f_{i'}$ has value
$\kappa\xi^m(1-\xi^s)/g\le\kappa$ if $g>0$, or $es\le1$ otherwise.
This proves the required signs.

\emph{Case III.} We have
\[
 a=u=f_m,\quad b=f_{i'},\quad v=f_{m+s},\quad
 R=1-\epsilon,\quad \epsilon=f_{m+s}-f_{i'} .
\]
Use $M=m+s$, $w=a+b$ and
$\Phi=\kappa q^{\ell-1}+a\epsilon-\kappa q^{\ell-m-1}\epsilon$.
The last term can only help in \eqref{gl:float}. As in case I, the
blocks cost at most $2k\xi^M$. With the notation of \glsec{O1III},
if $g>0$, then
\[
 2\kappa\xi^{\ell-1}\le(1-g)\xi^{i'},\qquad
 \epsilon=\kappa A_*(d-\eta)/g\le1/2,\qquad
 2a\epsilon\le a=\kappa(1-g)\Lambda\alpha/g
\]
at $1/\beta$. Here $b=\kappa(1-g)(1-\xi^{i'})/g$, and hence
\[
 (1-g)(w+1-\xi^{i'})
 \ge(1-g)(1-\xi^{i'})(1+\kappa(1-g)/g)
 \ge(1-g)\alpha\kappa/g\ge a .
\]
If $g=0$, use $2\kappa\le1$ and $2a\epsilon\le em\le w$,
since $e(s-\lambda)\le\kappa\le1/2$.
Thus $(1-\beta z)c\glpos$. Since $\epsilon(1/\beta)\le1/2$
and $(b-a)(1/\beta)\le\kappa$ in both regimes,
\eqref{gl:ratioest} gives $Rc\succeq c/2\glpos$ and both remaining signs.

\subsubsection{O3. Other opponents at length at least seven}\label{gl:O3}
The word $B$ has at least two letters different from $\glT$.
The weight of a cross-overlap with common word $O$ is $\pi/w(O)$
in either direction. We record the estimates needed in \eqref{gl:testvalues}.

\glstep{The word weight and the self-overlaps}
If each letter in $B$ occurs at most $\ell-2$ times, the bound
$\pi\le\pi_\ell$ of \glsec{ordinaryradius} applies. If $B$ also has
one exceptional letter, its repeated letter differs from $\glT$.
One of the two repeated letters then has probability at most $1/2$,
so $\pi\le2^{-\ell}$. In all cases $\kappa\le\min(1,(1-t)/t)$.
Indeed, for $t\ge1/2$, if $B$ has $N\ge2$ non-$\glT$ letters,
then $kt^{N-1}\le(1-t)^N$.

Put $j_0=\min(i,m)$, $E_*=\ell-1-j_0\ge\max(3,j_0)$.
Then $a(1)=\kappa t^{E_*}(1-t^{j_0})\le1/8$.
For $t\le1/2$ this follows from $E_*\ge3$. For $t\ge1/2$ the bound
is at most $(1-t)t^2(1-t^3)\le .114$ if $E_*=3$ and
$(1-t)t^3\le .106$ if $E_*\ge4$. The same estimate applies to $b$
if $B$ also has one exceptional letter.

\glstep{Cross-overlaps containing $X$}
The remaining part of $B$ has weight $t^n$ if its length is $n$.
It cannot consist entirely of $\glT$, so some other letter has probability
at least $t$. Hence $t\le1/2$. For the longest such common word,
the first shift weighs $t^n$. All shorter common words are borders of
this word and are runs of $\glT$ if present. The tail estimate of
\glsec{third} bounds the sum at one by $t^n(1+1/4)$.

If $n=1$, reverse as necessary to write
$B=y\glT^i X\glT^{m-1}$ with $y\ne\glT$. An overlap in the opposite
direction must start at $X$ in $A$. It requires $y=X$ and $i\ge m$,
and then weighs $t^i$ with $i\ge3$. This $B$ cannot alternate.

\glstep{Cross-overlaps consisting of $\glT$}
If the longest common word is $\glT^c$ then $c\le\ell-2$.
The sum at one equals $\kappa t^{E_*}(1-t^c)$ for $E_*=\ell-1-c\ge1$.
It is at most $1/2$ for $E_*=1$ and $1/4$ otherwise, using the bound
on $\kappa$. For $E_*=1$, write $B=yy'\glT^{\ell-2}$ with
$y,y'\ne\glT$ after reversal if necessary. The opposite sum is either
zero or $t^{\ell-1}$, and is zero for $t>1/2$.
If $B$ alternates, every common word has length at most three. In that case
each cross sum at the radii below is at most $.09$. Indeed the first
kind has $n\ge4$ and $t\le1/2$, and a run in an alternating word
has length at most one.

\glstep{Substitution in the one-point test}
For $t\le1/2$, $\pi\le(1-t)t^{\ell-1}\le2^{-\ell}$.
Use $r=1+2.3\pi$ as in \glsec{collapse}. Then
$a\le .1391$, and $b\le .2113$ if $B$ does not alternate or $.3498$
if it does, by \glsec{third} and the geometric sum for shift two.
For $t>1/2$, only runs of $\glT$ occur as common words.
Use $r=1+2.66\pi$, bounded above by the radius in
\glsec{ordinaryradius}. Now $a\le .1585$, $b\le .2296$ or $.3712$,
and $r^{\ell-1}\le1.2682$.

The table gives upper bounds at $r$. Interchange $u,v$ if necessary.
Where $B$ alternates in an ordinary row, use the smaller bounds
$u,v\le .09$ for the third test.
\begin{center}\glsmalltab
\begin{tabular}{@{}llccccc@{}}
\toprule
$t$ & Case & $u$ & $v$ & $\mathcal T_1$ & $\mathcal T_2$ & $\mathcal T_3$\\
\midrule
$\le1/2$ & $n=1$                     & .651 & .132 & .85 & .63 & .68\\
         & $E_*=1$                   & .557 & .020 & .68 & .63 & .91\\
         & Other, nonalternating     & .331 & .331 & .76 & .92 & .71\\
         & Other, alternating        & .090 & .090 & .76 & .92 & .90\\
\midrule
$>1/2$  & $E_*=1$                    & .635 & 0    & .76 & .65 & .97\\
         & Other, nonalternating     & .318 & .318 & .76 & .97 & .76\\
         & Other, alternating        & .090 & .090 & .76 & .97 & .97\\
\bottomrule
\end{tabular}
\end{center}
For example, the first row uses
$\tfrac12 r+\tfrac18r^{\ell-1}$ and $r^3/8$.
For $n\ge2$, $r^2/4+r^{\ell-1}/16\le .331$ in the first regime.
In the second the two relevant upper bounds are
$r^{\ell-1}/2$ and $r^{\ell-1}/4$. All three tests are strict.
This proves \eqref{gl:goal} for O3 in the stated range.

\subsection{Class P. Pure slides of length at least four}\label{gl:pure}
Suppose $A=\glT^iY$ and $B=Y\glT^i$, with $i\ge1$ and at least two
letters of $Y$ different from $\glT$. The shift $i$ has weight $t^i$
where $t=p_{\glT}$. When $t$ approaches one there is almost no room
to subtract that weight. We keep the factor $1-t^i$ in the comparison.
The reduction and the structural estimates are analytic. The last
inequalities in the single variable $h=1-t$ are certified on intervals.

\subsubsection{The slide identity}\label{gl:slide}
Write $Y=\glT^{\alpha_0}Y_0\glT^{\beta_0}$, where $Y_0$ starts and
ends with a letter different from $\glT$. Set
\[
 q=tz,\quad w=q^i,\quad \sigma=1+q+\cdots+q^{i-1},\quad
 n_0=|Y_0|,\quad \mu=\max(\alpha_0,\beta_0),\quad e=\min(\alpha_0,\beta_0).
\]
Here $w$ without an argument denotes the monomial, and $w(Y_0)$ the
weight of the core. Shift a second copy of $Y_0$ by $d$, $1\le d<\ell$.
When the copies overlap they must agree on their intersection.
Let $c_d$ be the weight of the last $d$ letters of the core for $d<n_0$,
and $w(Y_0)t^{d-n_0}$ for $d\ge n_0$, when the gap is filled with $\glT$.
Let $\lambda_d$ be the run length of $\glT$ immediately before the
second core and $\nu_d$ that immediately after the first. For a gap both
lengths equal $d-n_0$. Define
\[
 P_d=\begin{cases}
 0&\lambda_d<\alpha_0,\\
 1&\alpha_0\le\lambda_d<\alpha_0+i,\\
 2&\lambda_d\ge\alpha_0+i .
 \end{cases}
\]
Define $Q_d$ by replacing $(\lambda_d,\alpha_0)$ with $(\nu_d,\beta_0)$.
Let $x_{jk}$ sum $c_dz^d$ over shifts of type $(j,k)$ for $j,k\ge1$,
and put $X=x_{11}+x_{12}+x_{21}+x_{22}$. Then
\begin{equation}\label{gl:slideoverlap}
 \begin{aligned}
 a&=x_{21}+x_{22},& b&=x_{12}+x_{22},\\
 u&=w(1+X)-S\sigma,& wv&=x_{22}+S\sigma .
 \end{aligned}
\end{equation}
Indeed, $AA$ needs the longer left run and $BB$ the longer right run.
The transition $AB$ uses the two weaker requirements with word shift
$d+i$, while $BA$ uses both stronger ones with word shift $d-i$.
The aligned cores give $w$ in $u$. The gap shifts $\ell-i\le d<\ell$
are missing in $u$, and $\ell\le d<\ell+i$ occur in $v$. These account
for the two terms $S\sigma$.

Put $s=hz\sigma$, $\Lambda=1+X-v$ and define
\[
 G_0=1+x_{12}+x_{21}+2x_{12}x_{21}-2x_{11}x_{22}.
\]
Substitute \eqref{gl:slideoverlap} and use
$1-w=(1-q)\sigma=(L+hz)\sigma$. The terms linear in $x_{22}$ and
the terms quadratic in $S$ cancel in the denominator, leaving
\begin{equation}\label{gl:slideid}
 \begin{aligned}
 C_0&=LG_0+2S\Psi,& \Psi&=s\Lambda-x_{11},\\
 R&=(1-w)\Lambda-x_{11},& G&=G_0-2S\sigma\Lambda .
 \end{aligned}
\end{equation}
Equivalently,
$\Lambda=1+x_{11}+x_{12}+x_{21}-w^{-1}(1-w)x_{22}-w^{-1}S\sigma$,
so there is no negative power of $z$. In particular,
\begin{equation}\label{gl:lambda}
 \Lambda-G_0=x_{11}+x_{22}+2x_{11}x_{22}-v-2x_{12}x_{21}.
\end{equation}
The small factor is now explicit, since $s(1)=1-t^i$.

\subsubsection{Sufficient inequalities at a radius}\label{gl:slidecriteria}
Choose $\glY>0$ and use a solution $r>1$ of $r=1+2\pi\glY r^\ell$.
An upper bound $\bar r>1$ satisfying $\bar r\ge1+2\pi\glY\bar r^\ell$
guarantees such a solution in $(1,\bar r]$ by continuity.
All bounds below may be evaluated with an upper bound for $r$.
We shall have $\omega=(tr)^i\le1$.

\glstep{Division by $G_0$}
Set $p_*=2x_{12}x_{21}$, $b_*=2x_{11}x_{22}$ as polynomials.
In the following bounds evaluate the right sides at $r$ and put
\[
 \alpha=x_{12}+x_{21}+p_*,\quad \beta=b_*,\quad
 M=\frac1{1-\beta},\quad C=\frac1{1-\beta-\alpha^2 M},
 \quad K=\alpha C M .
\]
Require $\beta<1$, $1-\beta-\alpha^2M>0$ and $\alpha M\le1$.
Then, for every $n$,
\begin{align}
 1-\alpha M&\le(1/G_0)_{[n]}\le M,\label{gl:D1}\\
 -K g_*&\le(g/G_0)_{[n]}\le C g_*
            \quad\text{if }0\le g_{[j]}\le g_*\text{ for all }j.\label{gl:D2}
\end{align}
The first bound is \eqref{gl:division}. For the second, induct in
$G_0(g/G_0)=g$ using the product rule. The lower cost is
$\alpha C+\beta K=K$ and the upper cost is $1+\alpha K+\beta C=C$.

\glstep{The four tests}
Put $\eta=\max(0,r^i(1-t^i)-1)$, so $s(r)\le1+\eta$.
With values at $r$ understood, the following suffice.
\begin{align}
 (1+\eta)\bigl(1+K(v+p_*)+C\beta\bigr)
         +K(1+\eta)x_{11}+\eta Cx_{11}&\le\glY, \tag{Y}\label{gl:Y}\\
 M(\alpha+x_{12}+x_{21})&\le1, \tag{J}\label{gl:J}\\
 2\pi r^\ell\sigma(r)\bigl(1+C(x_{11}+x_{22}+\beta)
                         +K(v+p_*)\bigr)&<1, \tag{G}\label{gl:G}\\
 B_*:=C(v+p_*)+Kx_{22}(1+2x_{11})&\le1
                                     \quad(n<i), \tag{$\mathrm R_{<}$}\label{gl:Rsmall}\\
 B_*+C\omega x_{11}&\le1-\omega
                                     \quad(n\ge i). \tag{R}\label{gl:R}
\end{align}

To see \eqref{gl:Y}, write
\[
 \Psi=sG_0+s(\Lambda-G_0-x_{11})-(1-s)x_{11}.
\]
Since $wv=x_{22}+S\sigma$ and $\omega\le1$,
$0\le(v-x_{22})_{[n]}\le v(r)$. Use \eqref{gl:D2} on this difference,
$p_*$ and $b_*$. The partial sums of $(1-s)x_{11}$ lie between
$-\eta x_{11}(r)$ and $x_{11}(r)$. Adding $\eta x_{11}$ to that
polynomial before applying \eqref{gl:D2} bounds its contribution from
above after the minus sign by $K(1+\eta)x_{11}+\eta Cx_{11}$.
This proves $(\Psi/G_0)_{[n]}\le\glY$. When available one may replace
the first $1+\eta$ by the sharper upper bound for $s(r)$.

For \eqref{gl:J}, apply \eqref{gl:D1} to $1\pm(x_{21}-x_{12})$.
Only the subtracted part costs anything, so $\max(x_{12},x_{21})$
can replace their sum. For \eqref{gl:G}, apply \eqref{gl:D2} to
\eqref{gl:lambda} and then use \eqref{gl:slideid}.
Again one may group $v-x_{22}$, allowing the omission of $x_{22}$
from the positive term in \eqref{gl:G}, as in the programs.

Finally,
\[
 \frac R{G_0}
 =1-w+\frac{(1-w)(x_{22}+b_*)-(1-w)(v+p_*)-wx_{11}}{G_0}.
\]
For $f\glnn$ the partial sums of $(1-w)f$ lie in $[0,f(r)]$.
The subtracted term $wx_{11}$ enters only beyond degree $i$.
This gives \eqref{gl:Rsmall} and \eqref{gl:R}. Lemma~E now gives
\eqref{gl:signs}. In fact $(R/G_0)(0)=1$, so $R/C_0\glpos$ and
Lemma~P can replace test~\eqref{gl:G}.

Normalize \eqref{gl:R} by $1-t^i$. Since $ih t^i\le t(1-t^i)$,
\begin{equation}\label{gl:loss}
 1-(tr)^i\ge(1-t^i)(1-d_*),\qquad
 d_*=\frac{t(r-1)r^{\ell-1}}h
     =2\glY\,\frac\pi h\,t r^\ell r^{\ell-1}.
\end{equation}
The bound $d_*<1$ implies $tr<1$. To estimate the test terms, it
suffices to bound $v,x_{jk}$ at one, then multiply by $r^{\ell-1}$
for each polynomial. We also use
$\theta=\sup_{n\ge1}(x_{11})_{[n]}/s_{[n]}$ at radius one.
It controls $x_{11}(1)/(1-t^i)$ since $s(1)=1-t^i$.

\subsubsection{Which shifts can contribute?}\label{gl:shiftstructure}
All sums in the structural estimates are at $z=1$. Distinguish the
overlap shifts $d<n_0$ of the core from the gap shifts $d=n_0+j$.
Count a shift only if $P_d,Q_d\ge1$.

\glstep{Gap shifts}
Let $\kappa=w(Y_0)$ and $k=\kappa t^\mu/h$. A gap contributes
$\kappa t^j$ for $j\ge\mu$. The part of $v$ from gaps has value
\[
 v_{\rm gap}=\frac{\kappa}{h}(t^\mu-t^{\mu+e+i}),\quad
 \frac{v_{\rm gap}}{1-t^i}\le k(1+e/i)\le\frac{\kappa}{h^2} .
\]
The two mixed types $(1,2),(2,1)$ can receive gap terms on only one
side. Together they contribute at most
$(\kappa/h)t^{\max(\mu,e+i)}$, and zero when $\mu=e$.
The gap contribution to $x_{22}$ is at most $kt^i$, while that to
$x_{11}$ is bounded by the shifted block in the identity
\begin{equation}\label{gl:gap}
 v_{\rm gap}(z)-x_{22,{\rm gap}}(z)=kz^{n_0+\mu-1}s(z),\qquad
 x_{11,{\rm gap}}(z)\preceq kz^{n_0+\mu-1}s(z).
\end{equation}
In particular the gap contribution to $\theta$ is at most $k$.

\glstep{Overlap shifts}
The ratio between consecutive weights is the weight of the last
letters of a border of $Y_0$. As in \glsec{third}, this is at most
$1/4$ until a constant border occurs. The whole constant tail costs
at most $1/4$ relative to the preceding nonconstant word.
If its longest border is $X^m$, all shorter ones $X^b$ have both
adjacent runs of $\glT$ empty. They can be counted only if
$\alpha_0=\beta_0=0$, and are then of type $(1,1)$.

For type $(1,2)$, $(2,1)$ or $(2,2)$ the period contains a run
$\glT^i$. In the reverse direction $v$ there is no shift whose new
letters are all equal. A new run of $\glT$ would misalign the first
non-$\glT$ letter of the core. A run $X^j$ for $X\ne\glT$ would make
both words windows in the repetition of $\glT^i X^j$.
Indeed a pure forward shift and such a reverse shift concatenate to a
period $i+j$. The initial $\glT^i$ and final $X^j$ of $A$ put both cuts at a
boundary from $X$ to $\glT$, so $A=(\glT^iX^j)^m$ and
$B=(X^j\glT^i)^m$ for some $m$. Reversal then gives $a=b$.

\glstep{Cores of type S}
If an overlap period contains just one non-$\glT$ letter, then
$Y_0=X(\glT^gX)^{k'}$, $k'\ge1$. Conversely these cores have overlap
weights $(p_X t^g)^j$, $1\le j\le k'$, all of a single type.
Here $\alpha_0=\beta_0$ would give $a=b$ by reversal, so $e<\mu$.
The four possibilities are
\[
 \begin{array}{ll}
 \mathrm{S0}: g<\mu                     &\text{no counted overlap},\\
 \mathrm{S11}: \mu\le g<e+i             &\text{type }(1,1),\ g\ge1,\ i\ge2,\\
 \mathrm{S12}: \max(\mu,e+i)\le g<\mu+i &\text{one mixed type},\\
 \mathrm{S22}: g\ge\mu+i                &\text{type }(2,2),\ g\ge2 .
 \end{array}
\]
For S11 and S12 suffixes $.1$ and $.2$ distinguish $k'=1$ and
$k'\ge2$ in the certificates.

\glstep{Other cores, of type N}
Every overlap period now contains at least two non-$\glT$ letters.
The local names N0 and N2 below label pure slides, independently of
the class $\mathrm N_0$ of \glsec{cover}.
A core with just two non-$\glT$ letters has the form $X\glT^jZ$,
$X\ne Z$, and is called N2. Otherwise use the following list.
\begin{center}\glsmalltab
\begin{tabular}{@{}l>{\raggedright\arraybackslash}p{.76\linewidth}@{}}
\toprule
Name & Counted overlap shifts of $Y_0$\\
\midrule
N0 & None.\\
N1x, N1a & No $(2,2)$ shift. The first is $(1,1)$ or mixed, respectively.\\
N1t & The constant-tail case without $(2,2)$, where all borders are
constant and the longest is $X^m$, $m\ge2$.\\
N2a, N2at & The first shift is $(2,2)$. The suffix t covers a first
constant border $X^m$, $m\ge2$.\\
N2bx, N2ba & A $(2,2)$ shift comes later. The first shift is $(1,1)$
or mixed, respectively.\\
\bottomrule
\end{tabular}
\end{center}
Use a tail row when its condition holds. The first counted shift,
the presence of $(2,2)$ and the constant tail thus account for every core.

\subsubsection{Bounds used for the fifteen classes}\label{gl:classbounds}
We give the component estimates first, then the numerical inputs they
produce. In this subsection a count of letters \emph{outside the run}
means a count of occurrences of letters different from $\glT$, including
repetitions. Write
\[
 D_*=\max(h^2t,h^2/4),\qquad D_3=\max(h^3t,4h^3/27),\qquad
 W_*=\max\left(\tfrac43\max(t,h/4),\,\frac2{3\sqrt3}\right).
\]
A non-S overlap period of at least two outside letters has weight at
most $D_*$. If it contains $\glT$, use $h^2t$.
If there is no $\glT$, the outside letters cannot all coincide, and
two different ones cost at most $h^2/4$. The corresponding estimate
for at least three outside letters is $D_3$.

\glstep{The two runs in a type $(2,2)$ period}
In the cyclic period, the maximal $\glT$ runs before and after the
aligned cores are disjoint or identical. If disjoint, their combined
length is at least $\alpha_0+\beta_0+2i$. Thus division of $c_d$ by
$t^i$ leaves at least $i$ factors of $t$. If identical, the run has
length at least $\mu+i$, leaving at least $\mu$ such factors, in
addition to any other runs. When $\mu=0$ and there is no other run,
a block consisting of $X^j\glT^k$ alone would put equal end blocks of
$X$ on the core, making it a palindrome and giving $a=b$.
Indeed a cut inside the $X$ run has an empty adjacent $\glT$ run,
contrary to type $(2,2)$. In the remaining one-run case two outside
letters must differ. Consequently $c_d/t^i\le D_*$ for at least two
outside letters and $\le D_3$ for at least three.

\glstep{P0 and P1. Geometric sums}
For $m\ge1$,
\[
 (m+1)ht^m\le h(1+\cdots+t^m)\le1,\qquad
 mht^m\le\left(\frac m{m+1}\right)^{m+1}<1/\mathrm e .
\]
Similarly $mht^{2m}<1/(2\mathrm e)$ and
$\tfrac12(m+1)ht^{2m}\le4/27$, with the largest maximum at $m=1$.
These follow by maximizing $(1-t)t^j$ at $j/(j+1)$.
For the gap terms, sum the ranges of $j$ cut out by
$\mu,e+i,\mu+i$ to get \eqref{gl:gap}. The ratio
$(1-t^{e+i})/(1-t^i)\le1+e/i$ follows by averaging the decreasing
terms of the two geometric sums. Use $(1+\mu)ht^\mu\le1$ for the
last bound on $v_{\rm gap}/(1-t^i)$.

\glstep{P2. Decay of the border weights}
For consecutive borders $O,O'$ of decreasing lengths the ratio is the
weight of the last $|O|-|O'|$ letters of $O$. Unless $O$ is constant
these include either $\glT$ and another letter or two different outside
letters. Thus the ratio is at most $h\max(t,h/4)$ as well as $1/4$.
For a constant tail starting at $X^m$, put $p=p_X$. The entire tail
after a nonconstant border has relative weight at most
$p^m(1-p^m)\le1/4$. Divided by $h$, this is at most
\[
 p^{m-1}(1-p^m)\le\frac2{3\sqrt3}\qquad(m\ge2),
\]
by maximizing $x^{1-1/m}(1-x)$ with $x=p^m$.
Thus the total is at most $4/3$ times the first weight, and the rest
at most one third of it, provided the first border is nonconstant or
only a single constant border is counted. Dividing the rest by $h$
gives at most $W_*$ times the first weight. This follows by bounding
the first ordinary ratio by $h\max(t,h/4)$ and the subsequent sum
by $4/3$, or using the constant-tail estimate immediately. If $X^m$
is the first counted border but follows an uncounted nonconstant $O$,
its weight is at most $c_O p^m(1-p)$, where $c_O$ is the weight at $O$.

\glstep{P3. The product of mixed types}
The gap terms occur on one side only. If the first overlap has type
$(1,1)$, the remaining mass is at most $D_*/3$, so the contribution
from two overlaps to $p_*=2x_{12}x_{21}$ is at most $2(D_*/6)^2$.
If the first is mixed with weight $c$, the product is at most
$2(c+x)(c/3-x)\le2c^2/3$ for $0\le x\le c/3$.
Add at most twice the product of the mixed overlap and gap bounds.

\glstep{P4. The repeating core}
In S0, $\mu\ge1$, $e\le\mu-1$ and $\kappa/h\le h$.
A nonzero $x_{11}$ requires $i>\mu-e$, hence $i\ge2$.
For S12, $g\ge\mu$ gives $k\le ht^{g+\mu}$.
In S11, $i>g-e$ gives $i\ge\mu-e+1\ge2$ and
$1+e/i\le(\mu+1)/2$. At the first overlap degree $g+1\ge2$
the partial sum of $s$ already contains $h(1+t)$.
If $k'\ge2$, then $\kappa/h\le h^2t^{2g}$.
Thus for S11 the overlap contribution to $\theta$ is at most
$t/((1-ht)(1+t))$, and for $k'=1$ we may drop $1/(1-ht)$.

\glstep{P5. A type $(2,2)$ shift with at least four outside letters in the core}
This covers N2b and the indicated part of N2a and N2at.
In N2b the earlier period already contains two outside letters.
Increasing the shift to the $(2,2)$ period adds at least one more,
by the border argument of P2. There is also an outside letter in the
remaining border. Thus the bound $D_3$ applies to the first reverse
overlap in N2b. In each of these classes a run of length at least
$\mu+i$ gives $\kappa\le h^4t^{i+\mu}$, so $k\le h^3t$ and
\[
 \frac{v_{\rm gap}}{1-t^i}
 \le h^3 t^{i+2\mu}(1+e/i)
 \le h^2t(1+\mu)ht^{2\mu}
 \le\max(h^3t,8h^2t/27).
\]
For N2a the first weight $c_1$ satisfies $c_1/t^i\le D_*$ by the
two-run argument. The $(2,2)$ contribution to $x_{22}$ is at most
$4D_*t^i/3$. For $\theta$, the rest estimate in P2 and the gap term
give $c_1W_*+h^3t\le tD_*W_*+h^3t$.

\glstep{P6. N2a with three outside letters}
Here $Y_0=X\glT^{j_1}Z\glT^{j_2}X$ and the only border is $X$.
Both interior runs meet the two $(2,2)$ requirements. Equal exterior
runs would leave $x_{12}=x_{21}=0$, so $\mu\ge e+1$. The weight
bound in this case is $\kappa\le h^3t^{2i+\mu+e}$.
The overlap plus the geometric gap sum gives
\begin{align*}
 v&\le h^2t^{i+\mu+e}\bigl(1+t^{i+\mu}(1-t^{e+i})\bigr)
             \le\tfrac54 h^2t,\\
 x_{12}+x_{21}&\le h^2t^{4j}(1-t^j)\le\tfrac4{27}h^2t^2,
                     \qquad j=\min(i,\mu-e),\\
 v/(1-t^i)&\le ht+h^2t^{3e+4}(1+e)\le\tfrac76 ht,\qquad
 \theta\le h^2t^4.
\end{align*}
For the second inequality the mixed gap interval has length $j$,
and $4j\ge2j+2$. For the third, use P0 on
$(1+e)ht^{3(e+1)}$. Bound $x_{11}$ by $\theta$ here. The smaller
expression $htD_*W_*+h^3t$ for $x_{11}$ need not hold in this case.

\glstep{P7. The constant border case N2at}
If $\alpha_0=\beta_0=0$, the shorter constant borders have type $(1,1)$
and the gap terms are symmetric, so $a=b$. Otherwise $X^{m-1},\ldots,X$
cannot be counted. The first reverse weight is at most $p^2p_y$ for
$p=p_X$ and some $y\ne X$, possibly $\glT$. This is at most $4/27$,
and division by $h$ gives at most $1/4$ since $p\le h$.

\glstep{The inputs to the interval computations}
For clarity the next two tables give the bounds used by
\glscript{uniform.py} for the fourteen ordinary rows. Each row
bounds, at one, the entries
\[
 v,\quad v_s=\frac v{1-t^i},\quad x_\Sigma=x_{12}+x_{21},
 \quad p_*=2x_{12}x_{21},\quad x_{11},\quad x_{22},\quad
 x_w=\frac{t^i x_{11}}{1-t^i}.
\]
The remaining row S22 is treated separately in \glsec{S22}.
In the S rows set $A_1=ht^2$, $A_2=h^2t^3$, $B=ht/(1-ht)$,
$T_1=t/(1+t)+A_1$ and $T_2=t/((1-ht)(1+t))+A_2$.
\begin{center}\glsmalltab
\begin{tabular}{@{}lccccccc@{}}
\toprule
& $v$ & $v_s$ & $x_\Sigma$ & $p_*$ & $x_{11}$ & $x_{22}$ & $x_w$\\
\midrule
S0 & $ht$ & $1/\mathrm e$ & $ht$ & $0$ & $ht$ & $ht^2$ & $ht^3$\\
S12.1 & $A_1$ & $1/(2\mathrm e)$ & $ht+A_1$ & $0$ & $A_1$ & $tA_1$ & $tA_1$\\
S12.2 & $A_2$ & $1/(2\mathrm e)$ & $B+A_2$ & $0$ & $A_2$ & $tA_2$ & $tA_2$\\
S11.1 & $A_1$ & $4/27$ & $tA_1$ & $0$ & $ht+A_1$ & $t^2 A_1$ & $t^2T_1$\\
S11.2 & $A_2$ & $4ht/27$ & $tA_2$ & $0$ & $B+A_2$ & $t^2 A_2$ & $t^2T_2$\\
\bottomrule
\end{tabular}
\end{center}
For example, the S0 bound for $v_s$ uses
$1+e/i\le\mu$ and $\mu ht^\mu\le1/\mathrm e$. In S12 the gap
and any mixed overlap are on the same side. For S11 use P4 and P0.
The code uses upper bounds $.36788,.18394,.38491,.14816$ for
$1/\mathrm e$, $1/(2\mathrm e)$, $2/(3\sqrt3)$ and $4/27$ where needed.

For the N rows abbreviate $D=D_*$, $W=W_*$ locally, and write
\[
 \begin{gathered}
 f=4/3,\quad B=h^2t,\quad K_3=D_3/h,\quad K_4=h^3t,\\
 K_t=\max(K_4,27h^3/256),\qquad K_v=\max(K_4,8B/27),\\
 V_a=fD+K_4,\qquad V_t=4/27+K_4,\qquad V_b=fD_3+K_4,\qquad
 T_a=tDW+K_4 .
 \end{gathered}
\]
For the constant-tail row N1t let $T_c$ be the smaller of $2/(3\sqrt3)$
and the maximum, over $2\le m\le(\ell-2)/2$, of
\[
 (1+h+\cdots+h^{m-1})
 \max\left(th^{m-1},\,h^m\frac{m^m}{(m+1)^{m+1}}\right).
\]
Use just $2/(3\sqrt3)$ for the infinite range of lengths. Indeed,
$|Y_0|\ge2m+1$, and the portion following the first $X^m$ contains
another $X^m$ and either a $\glT$ or a different outside letter.
Maximizing their joint weight gives the two displayed terms after
division by $h$.
\begin{center}\glsmalltab
\setlength{\tabcolsep}{4pt}
\begin{tabular}{@{}lcccccc@{}}
\toprule
& $v$ & $v_s$ & $x_\Sigma$ & $x_{11}$ & $x_{22}$ & $x_w$\\
\midrule
N2   & $h/4$ & $1/4$ & $ht/4$ & $h/4$ & $ht/4$ & $th/4$\\
N0   & $K_3$ & $K_3/h$ & $K_3t$ & $K_3$ & $K_3t$ & $tK_3$\\
N1x  & $K_3$ & $K_3/h$ & $D/3+K_3t$ & $fD+K_3$ & $K_3t$ & $t(fD/h+K_3)$\\
N1a  & $K_3$ & $K_3/h$ & $fB+K_3t$ & $hBW+K_3$ & $K_3t$ & $t(BW+K_3)$\\
N1t  & $K_t$ & $K_t/h$ & $B+tK_t$ & $hT_c+K_t$ & $tK_t$ & $t(T_c+K_t)$\\
N2a  & $V_a$ & $fD/h+K_v$ & $tD/3+K_4t$ & $T_a$ & $tV_a$ & $tT_a$\\
N2at & $V_t$ & $1/4+K_v$ & $K_4t$ & $K_4$ & $tV_t$ & $tK_4$\\
N2bx & $V_b$ & $fK_3+K_v$ & $D/3+K_4t$ & $fD+K_4$ & $tV_b$ & $t(fD/h+K_4)$\\
N2ba & $V_b$ & $fK_3+K_v$ & $fB+K_4t$ & $hBW+K_4$ & $tV_b$ & $t(BW+K_4)$\\
\bottomrule
\end{tabular}
\end{center}
For N2, N0 and N2at take $p_*=0$. For N1x and N2bx use
$D^2/18+2(D/3)K_jt$, and for N1a and N2ba use
$2B^2/3+2fBK_jt$, with $j=3$ for N1 and $j=4$ for N2b.
The bounds for N1t and N2a are $2BtK_t$ and
$(tD/3)^2/2+2(tD/3)K_4t$, respectively.
These follow from P3. In N1x, for example,
$\theta\le(4/3)\max(ht,h/4)+\kappa/h$ by P2 and P1.
The N2a row also covers P6, since $T_a\ge h^2t^4$.
Expressions such as $K_3/h$ are simplified before evaluating at the
endpoints of an interval.

\subsubsection{S22. Retaining cancellation in the reverse shift}\label{gl:S22}
Here $g\ge\mu+i$, $\mu\ge1$. The first reverse term has weight at $r$
\[
 v_1=p_Xt^{g-i}r^{g+1-i},\qquad \omega=(tr)^i,\qquad o=\omega v_1.
\]
At $i=1$ the difference $1-\omega-v_1$ can be of order $h^2$.
Bounding the terms separately in \eqref{gl:R} loses this margin.
Instead retain the square in $F_*=(1-w)^2 v_{\rm ov}$, where
$v_{\rm ov}$ is the overlap part of $v$.

\glstep{P8. The partial sums of the square}
At $r$, group $j$ contributes the successive cumulative values
\[
 o^{j-1}v_1\bigl(1,\ 1-2\omega,\ (1-\omega)^2\bigr),
 \qquad 1\le j\le k'.
\]
Successive groups start $g+1>i$ degrees apart. At most one group
can be at its middle value, and replacing that value by the final one
can only increase the sum. Provided $0\le\omega,v_1\le1$,
$(1-\omega)^2+o\le1$. Thus the lower bound is $-v_1$ and the upper
bound is $v_1$. From degree $g+1$ on, the upper bound improves to
\[
 (F_*)_{[n]}\le v_1\bigl((1-\omega)^2+o\bigr).
\]
Indeed the successive upper bounds, divided by $v_1$, are
$(1-\omega)^2(1+\cdots+o^{j-2})+o^{j-1}$, decreasing with $j$.
When $k'=1$ only the first group occurs, so the term $o$ can be
omitted in this improved bound.

Let $H_*=F_*/G_0$. Induction in $G_0H_*=F_*$ gives
\[
 |(H_*)_{[n]}|\le\frac{v_1}{1-\alpha-\beta},\qquad
 (H_*)_{[n]}\le(F_*)_{[n]}+
             \frac{\alpha+\beta}{1-\alpha-\beta}v_1 .
\]
Here $\alpha+\beta<1$ by the strict denominator condition in
\glsec{slidecriteria}. In S22 the mixed types come only from gaps,
so $p_*=0$. By \eqref{gl:gap}, with $N=n_0+\mu$,
\begin{equation}\label{gl:S22R}
 \frac R{G_0}=(1-w)-H_*-
       \frac{(1-w)kz^{N-1}s}{G_0}
       +\frac{(1-w)b_*}{G_0}-\frac{wx_{11}}{G_0}.
\end{equation}

\glstep{Before degree $N$}
The mixed terms, $x_{11}$ and $v_{\rm gap}$ start no earlier than
$N>g+1$, so $G_0$ agrees with one below $N$. It suffices that
$v_1\le1-\omega$ for $n\ge i$, and $v_1\le1$ earlier.
Write $y_*=r^{\ell-1}$ and $\tau=1-t^i$. For $i\ge2$,
$v_1/\tau\le t y_* /(1+t)$ because $\tau\ge h(1+t)$.
Compare this bound with $1-d_*$ from \eqref{gl:loss}.

For $i=1$, $x_{11}=\beta=0$. Take $\glY=ch$, where the long-word
program uses $c=6/5$ and the short-word program uses its lower
multiple of $2^{-64}$. In both cases $\Psi=hz\Lambda$ and the program
checks $r(1+Kv)\le c$ using upper bounds. Since $g\ge2$,
\[
 h(1-t^{g-1})\ge h^2,\qquad
 ht^{g-1}(r^g-1)\le(r-1)r^{g-1}
\]
by $ght^{g-1}\le1$. Thus $1-tr\ge v_1$ follows from
\begin{equation}\label{gl:S22small}
 2c\,(\pi/h)\, r^\ell (t+r^{g-1})\le1.
\end{equation}
The long-word check uses $y_*$ in place of $r^{g-1}$.
These comparisons also establish $tr\le1$ in the cases in which
the separate check on $d_*$ is omitted.

\glstep{From degree $N$ onwards}
Put $E_*=ty_* /(1+t)$ for $i\ge2$.
Normalize \eqref{gl:S22R} by $\tau$ and use the improved bound on
$F_*$. Since $g\ge3$, $k\le ht^4$ and $v_{\rm ov}(1)\le ht/(1-ht^3)$.
The tests for $i\ge2$ compare
\[
 hty_*+ht^3y_*E_*+
 \frac{\alpha+\beta}{1-\alpha-\beta} E_*+
 Cky_*+K\beta+Ct^2y_*^2 k
\]
with $1-d_*$. The first two terms bound $v_1(1-\omega)^2/\tau$
and $ov_1/\tau$ respectively. The last three follow from
\eqref{gl:D2} and \eqref{gl:gap}. In particular the term involving
$\beta$ in the estimate of $H_*$ must be retained.

For $i=1$, $k\le ht^3$ and $v_{\rm ov}(1)\le ht/(1-ht^2)$.
Write $b=t^{g-1}r^g$, so $v_1\le hb$. The corresponding upper
bound on the subtractions in \eqref{gl:S22R}, divided by $h$, is
\begin{equation}\label{gl:S22late}
 h^2b+h t^{2g-1}r^{2g+1}+\frac{\alpha}{1-\alpha}b+Cky_* .
\end{equation}
Here $1-tr\le h$ and we need the bound to be at most
$1-t(r-1)/h$. The long-word program bounds $b$ by $ty_*$ and
$t^{2g-1}r^{2g+1}$ by $t^3y_*^2$, and uses $1-d_*$.

\glstep{The short S22 comparison}
The special branch of \glscript{short.py} applies only for $i=k'=1$.
It retains the second term $B_*=ht^{2g-1}r^{2g+1}$ in
\eqref{gl:S22late} and compares the sum with $1-d_{\rm code}$, where
$d_{\rm code}=2ch\pi r^\ell t r^{\ell-1}$ before rounding upwards.
The actual loss in the comparison is
$d_{\rm act}=t(r-1)/h=2c\pi r^\ell t$.
Here P8 allows us to drop $B_*$ because only one group occurs.
It covers the difference between the two losses. Indeed
$\ell=g+\mu+e+3\le8$, $\mu\ge1$, so $j=\mu+e+4-g\ge1$.
Since $t^jr^{j-2}=t(tr)^{j-1}/r\le t$ and $\pi\le h^2t^{g+\mu+e+1}$, we get
\[
 \frac{d_{\rm act}-d_{\rm code}}{B_*}
 \le\frac{2c\pi r^\ell t^2}{B_*}
 \le2cht^j r^{j-2}
 \le2cht\le\tfrac35 .
\]
Thus the comparison checked by the program suffices also in this
branch. All these estimates are at the actual root $r$. The computed
upper bounds for $r$ increase the positive terms in the comparisons.

The divisions in this branch have positive denominators. In fact the
cells have width at most $1/40$, so their upper endpoints satisfy
$h_++t_+\le41/40$. Here $6\le\ell\le8$ and
\[
 2c h_+^3t_+^{\ell-2}\le
 \tfrac{12}5(41/40)^7(3/7)^3(4/7)^4<.024 .
\]
Thus even using $.025$ after rounding, the radius iteration starting
at one stays below $1.04$, since $1+.025(1.04)^8<1.035$.
The enlarged radius is below $1.041$. Hence
$\alpha\le h_+t_+^3(1.041)^7<.16$ and the upper bound for
$d_{\rm code}$ is below $.025(1.041)^{15}<.05$, with room for
the $2^{-64}$ rounding.

\subsubsection{The radius and the two interval verifications}\label{gl:slidecomputations}
If there are $j$ outside letters, then $2\le j\le\ell-1$ and
$\pi\le t^{\ell-j}h^j$. When $j=\ell-1$, those letters cannot all
coincide, since otherwise the two words are reversals and $a=b$.
Their maximum weight therefore includes the factor
$z_\ell=(\ell-2)^{\ell-2}/(\ell-1)^{\ell-1}$.
Taking the endpoints of the remaining geometric progression gives
\[
 \pi/h\le\max\{ht^{\ell-2},\ h^{\ell-3}t^2,\ z_\ell h^{\ell-2}t\}.
\]
In each cell $h\in[a_0,b_0]$ take upper bounds $b_0$ for $h$ and
$1-a_0$ for $t$ in expressions increasing separately in them.
For $1-t^i$ use the lower endpoint $1-b_0$ of $t$ when an upper
bound is needed.

For a fixed length the computation finds a candidate $\bar r$ and
verifies $\bar r\ge1+2\pi\glY\bar r^\ell$ with outward rounding.
Only the verified inequality enters the proof. For all $\ell\ge L_*=41$
at once, use the displayed bound on $\pi/h$ at $L_*$.
For $\ell\pi$ maximize the first two alternatives using the ratio
of successive terms of $\ell x^{\ell-2}$, or maximize first in $t$
with $h=1-t$. In the latter bounds,
\[
 \ell ht^{\ell-2},\ \ell th^{\ell-2},\ \ell z_\ell
 \ \le\ \frac{L_*}{L_*-1}
           \left(\frac{L_*-2}{L_*-1}\right)^{L_*-2},\qquad
 \ell h^{\ell-2}t^2\le\frac4{L_*}\left(\frac{L_*-2}{L_*}\right)^{L_*-2}.
\]
The right sides at length $\ell$ decrease with $\ell$.
With such a bound the program certifies $y\ge\exp(2\ell\pi\glY y)$.
Indeed for $\bar r=1+2\pi\glY y$ this gives
$\bar r^\ell\le\exp(2\ell\pi\glY y)\le y$.
The exponential is bounded from above on $[0,1)$ by its sum through
degree $23$ plus twice the last term.

\glcert{uniform.py}
For each of the fifteen rows at $\ell=9,\ldots,40$ and in the single
range $\ell\ge41$, the program starts with $100$ intervals partitioning
$[0,1]$ in $h$ and bisects when needed. It verifies the denominator
conditions, \eqref{gl:Y}, \eqref{gl:J}, \eqref{gl:Rsmall},
\eqref{gl:R} and \eqref{gl:G} with the refinements above, using
\glsec{S22} for S22. The endpoint cells give bounds throughout the open
interval. Arithmetic uses rationals and outward bounds on the grid
$2^{-70}$. All $49\,622$ accepted cells together cover every row and
length. The largest ratios, rounded for display, were $.9804$ for
\eqref{gl:J} in S12.1, $.9984$ for \eqref{gl:R} in S0, and $.9899$
for the $i=1$ comparison of $\Psi/G_0$ in S22, all at $\ell=9$.
The S22 late comparison for $i\ge2$ reached $.6562$.

\glcert{short.py}
For $4\le\ell\le8$ enumerate the cores up to renaming the outside
letters. Compare the two words directly to find the $x_{jk}$ of
\eqref{gl:slideoverlap}. A product with $m$ outside letters of
multiplicities $m_j$ is at most $h^m\prod_j(m_j/m)^{m_j}$.
The tests above use integers scaled by $2^{64}$ with products and
quotients rounded outwards. The program starts with $40$ intervals
in $h$ per class. It uses the special S22 comparison only in the
single-group case just proved.
\begin{center}\glsmalltab
\begin{tabular}{@{}rrrrrrr@{}}
\toprule
$\ell$ & 4 & 5 & 6 & 7 & 8 & Total\\
\midrule
Classes with $a\ne b$ & 4 & 22 & 70 & 206 & 536 & 838\\
Certified cells & 170 & 888 & 2\,800 & 8\,240 & 21\,440 & 33\,538\\
\bottomrule
\end{tabular}
\end{center}
Every class covers $(0,1)$. This proves \eqref{gl:goal} for pure slides
in the required range.

\subsection{Class I. Impure slides and twins at length at least seven}\label{gl:impure}
Assume no letter occurs more than $\ell-2$ times in either word, that
a slide occurs and that none is pure. Equality of weights allows
$A=X_0Y$, $B=Y\glT^i$ with $w(X_0)=t^i$ even though $X_0\ne\glT^i$.
The simplest example replaces a letter by a different letter of the
same probability. In every impure slide $t\le1/2$ by \glsec{cover}.
This bound makes the longer slides as light as ordinary overlaps.

\subsubsection{No cross-overlap of shift one}\label{gl:impurelong}
At shifts $i\ge2$ an impure slide weighs at most $1/4$.
For $i\ge3$ use $1/8\le4/27$, and for $i\ge4$ use $1/16\le27/256$.
These are the estimates needed in \glsec{third}, except possibly
when all common words are constant. If the first overlap there is
a slide, then $B=y^m\glT^{\ell-m}$ with $q=p_y$ and the sum at one is
\[
 t^{\ell-m}\frac{1-q^m}{1-q}.
\]
It is at most $t^2\le1/4$ when $\ell-m\ge3$, since $1-q\ge t$.
For $\ell-m=2$, neither letter of $X_0$ can be $y$, by the multiplicity
restriction on $A$. At least one letter distinct from $y,\glT$ then
has probability at least $t$. Hence $1-q\ge2t$ and the sum is at most
$t/2\le1/4$. The argument of \glsec{ordinary} now applies unchanged.

\subsubsection{A twin slide}\label{gl:twin}
Orient the pair as $A=yY$, $B=Y\glT$, $p_y=p_{\glT}=t$, $y\ne\glT$.
Let $m$ count the occurrences of $y$ and $\glT$ together in $A$.
For $m\ge2$, maximizing their common weight and then the remaining
weights gives
\[
 \pi\le\frac{2^{-m}m^m(\ell-m)^{\ell-m}}{\ell^\ell}
 \le\max\left(2^{-\ell},\frac{(\ell-2)^{\ell-2}}{\ell^\ell}\right).
\]
The logarithm of the first numerator is convex in $m$, so its maximum
on $[2,\ell]$ is at an endpoint, with $0^0=1$.
For $m=1$ the remaining $\ell-1$ letters cannot all coincide.
Their bound gains the factor $(\ell-2)^{\ell-2}/(\ell-1)^{\ell-1}$,
giving at most $(\ell-2)^{\ell-2}/(2\ell^\ell)$.

Use $r=1+2.3\pi$. For $7\le\ell<200$ the rational check below gives
$\pi\le1/128$, $(\ell-1)\pi\le6/128$, $\ell\pi\le7/128$.
For $\ell\ge200$ both alternatives above are at most $1/\ell^2$,
which suffices as well. Hence
\[
 r^2\le1.0366,\quad r^3\le1.0554,\quad r^{\ell-1}\le1.1139,\quad
 r^\ell\le1.15,\quad D_0(r)\le0 .
\]
Let $d_1$ be the least period of $Y$, possibly $|Y|$.
The multiplicity bound excludes $d_1=1$. If there is a cross-overlap
in the reverse direction, let $j$ be the first such shift and
$d=1+j$. The words are then windows of a $d$-periodic sequence, since
the forward shift one followed by $j$ returns to $A$. For $d=2$
the words alternate and $a=b$. Use $u$ for the forward sum.

\glstep{Case (a). The core alternates}
If $d_1=2$, every reverse common word starts with $y$ and ends with
$\glT$. It has length at least two. Matching the two alternating
pieces forces both words to alternate on the same pair, giving $a=b$.
Thus $v=0$ and at most one word alternates. By \glsec{third},
$u\le tr+tr^{\ell-1}/3$.

\glstep{Case (b). A longer return}
Suppose $d_1\ge3$ and either $d\ge4$ or no reverse overlap occurs.
The first border ratio after the forward shift one is at most $4/27$
if the longest border of $Y$ is nonconstant. With its successors this
costs at most $(4/27)(4/3)<1/4$. A constant tail costs at most $1/4$.
Therefore $u\le tr+tr^{\ell-1}/4$. The reverse common words start
with $y$ and end with $\glT$, so they are nonconstant, with first
shift at least three. Neither whole word alternates. This gives
$v,a,b\le .2145$ by \glsec{third}.

\glstep{Case (c). A return of period three}
Let $d=3$. A period contains both $y$ and $\glT$, and its weight
$\Pi$ is at most $1/8$. Indeed a repeated one of these letters gives
$t^3$, and a third letter gives at most $t^2(1-2t)$. Agreement
in two successive positions of two translates of this nonconstant
period fixes the phase. Thus the shifts fall in fixed residue classes
modulo three, except possibly at $\ell-1$, whose weight is at most
$\Pi^2$. The self-overlaps can differ only there. Summing gives
\[
 u\le\frac{tr}{1-\Pi r^3}+\frac{r^{\ell-1}}{64},\quad
 v\le\frac{r^2/4}{1-\Pi r^3}+\frac{r^{\ell-1}}{64},\quad
 a,b\le\frac{\Pi r^3}{1-\Pi r^3}+\frac{r^{\ell-1}}{64}.
\]
These estimates for twins use only the indicated periods and
letter weights.

\glcert{implib.py}
The exact rational calculation uses $r^m\le\exp(2.3m\pi)$ and bounds
$\exp(x)$ on $[0,1]$ by its sum through degree five plus $x^6$.
Substitution before rounding gives the following upper bounds.
\begin{center}\glsmalltab
\begin{tabular}{@{}lccc@{}}
\toprule
Case & $\mathcal T_1$ & $\mathcal T_2$ & $\mathcal T_3$\\
\midrule
(a) Alternating core & .845 & .715 & .989\\
(b) Longer or absent return & .955 & .843 & .829\\
(c) Period three & .978 & .811 & .728\\
\bottomrule
\end{tabular}
\end{center}
This proves \eqref{gl:goal} for all twins in the stated range.

\subsection{Class \texorpdfstring{$\mathrm N_0$}{N0}. Long words without a slide}\label{gl:ordinary}
Let $\ell\ge7$. No letter occurs more than $\ell-2$ times in either
word and there are no slides. The same proof covers \glsec{impurelong}
by its estimates. The multiplicity constraint makes $\pi$ small, so
we can take $r$ close to one. The one-third bound then leaves room
in the test except for an alternating word. There we remove the
geometric progression of its self-overlaps.

\subsubsection{The radii}\label{gl:ordinaryradius}
For multiplicities $m_j$, maximize $\prod p_j^{m_j}$ at
$p_j=m_j/\ell$. Convexity of $x\log x$ puts as much multiplicity as
possible into one letter. Under our restriction this gives counts
$(\ell-2,2)$, so
\[
 \pi\le\pi_\ell=\frac4{\ell^2}(1-2/\ell)^{\ell-2},\qquad
 \pi_7\le .015183,\qquad \pi_8\le .011124 .
\]
Take $r=1+2.66\pi_\ell$. At $\ell=7$,
\[
 r^2\le1.0825,\quad r^3\le1.1262,\quad r^4\le1.1716,\quad
 r^6\le1.2682,\quad r^7\le1.3194 .
\]
For $\ell\ge8$, $(\ell-j)\pi_\ell$ is nonincreasing for
$j=0,1,3,4$, since its logarithmic derivative is
$1/(\ell-j)+\log(1-2/\ell)\le0$.
Using $r^{\ell-j}\le\exp(2.66(\ell-j)\pi_\ell)$ gives
\[
 r^{\ell-4}\le1.1262,\quad r^{\ell-3}\le1.1716,\quad
 r^{\ell-1}\le1.2682,\quad r^\ell\le1.33 .
\]
Thus $1-r+2\pi r^\ell\le0$.

If one word alternates, its two counts differ by at most one.
The same maximization gives $\pi\le .008394$ at $\ell=7$ and
$\pi\le \exp(1/\ell)2^{-\ell}$ for $\ell\ge8$, using
$\log(1+x)\le x$ on the two factors $1\pm1/\ell$ for odd $\ell$.
Now take $r=1+2.3\pi$. The bounds are
\[
 r^2\le1.0390,\quad r^3,\ r^{\ell-4}\le1.0592,\quad
 r^4,\ r^{\ell-3}\le1.0797,\quad r^{\ell-1}\le1.1217,\quad
 r^\ell\le1.15 .
\]
Again $D_0(r)\le0$.

\subsubsection{Neither word alternates}\label{gl:ordinarynonalt}
At the first radius, \glsec{third} gives $a,b\le .2296$.
The alternatives of first shift three, first shift at least four, and
constant borders alone give respectively
\[
 \frac4{27}(1.1262)(1+1.1262/3),\quad
 \frac{27}{256}\frac43(1.2682),\quad \frac4{27}(1.2682).
\]
For $u,v$ the first shift can be two, giving
$(1.0825/4)(1+1.1716/3)$. A constant common word alone gives at most
$1.2682/4$, and a later first shift obeys the preceding bounds.
Thus $u,v\le .3767$ and
\[
 \mathcal T_1\le .860,\qquad \mathcal T_2\le .942,\qquad
 \mathcal T_3\le .884 .
\]

\subsubsection{An alternating word}\label{gl:ordinaryalt}
Use the second radius. Two distinct words alternating on the same pair
would have a shift-one cross-overlap, which is excluded.

\glstep{Only $A$ alternates}
Put $c=p_xp_y$ for its letters $x,y$. The shift-two geometric sum gives
$a\le .2598/.7402\le .3510$ and the other word has $b\le .2124$.
Neither cross sum has shift one. They cannot both have shift two,
because copies $A,B,A$ at positions $0,2,4$ would force $B$ to alternate.
A constant common word has length at most one. For a first shift two
the bound is $(1.0390/4)(1+1.0797/3)$ and for a later nonconstant
common word use $(4/27)(1.0592)(1+1.0592/3)$ or the shorter tail bound.
Thus up to interchange, $u\le .3533$, $v\le .2124$, whence
\[
 \mathcal T_1\le .715,\qquad \mathcal T_2\le .978,\qquad
 a+b+ab+uv+b\le .926 .
\]
The last expression gives $(J'/E)_{[n]}\ge0$ by Lemma~C.
For $J/E$, set $\zeta=cz^2$. Since
$a=\zeta+\cdots+\zeta^k$, $k\ge3$, multiplication by $1-\zeta$ gives
\[
 \frac{1-a+b}{E}
 =\frac{1-2\zeta+\zeta^{k+1}+(1-\zeta)b}
        {1+(b+\zeta uv)-(uv+\zeta^{k+1}(1+b))}.
\]
The partial sums of the numerator lie in $[.480,1.2124]$.
Indeed $(1-\zeta)b$ has nonnegative partial sums, and
$\zeta^{k+1}$ never outweighs the preceding subtraction.
At $r$, $uv+\zeta^{k+1}(1+b)\le .081$ and
\[
 1.2124(b+\zeta uv)\le .282< .441\le .480(1-.081).
\]
The division bound of Lemma~\ref{lem:divide} proves $(J/E)_{[n]}\ge0$.

\glstep{Both words alternate on different pairs}
If $c_A,c_B$ are the two period weights, $c_A+c_B\le1/4$.
For a shared letter this follows by grouping the other letters together.
For disjoint pairs, group one letter of each pair on each side.
The geometric sums give $a+b\le .3510$ and $ab\le .023$.
Any common word has length at most one, so
$u,v\le(27/256)(1.1217)\le .119$. All three test values are below $.75$.

\glstep{Conclusion for long words}
In each case the first two inequalities in \eqref{gl:testvalues} hold
and the partial sums of $J/E,J'/E$ are nonnegative. Lemma~T gives
$R/D\glpos$, $G/C_0\glpos$, $R/C_0\glnn$ and $J/D,J'/D\glnn$.
Use $J/Q=(J/D)K_0$, the corresponding identity with $J'$ and
\eqref{gl:margin} to get both strict bounds.
In particular this covers all biased-coin pairs with equal counts
and no slide at $\ell\ge7$. A pair with the same single exceptional
letter at different positions always has a slide.

\subsection{Short words, lengths two through six}\label{gl:short}
For two letters, \glsec{extension} transfers the four signs in
\eqref{gl:signs} or the one-point test. Some coin calculations give
only the two probability bounds and need a separate argument.

\subsubsection{The coin with equal counts and no slide}\label{gl:coin}
Put $p_0=h$, $p_1=1-h$, $0<h<1$. Assume $\ell\in\{4,5,6\}$ and
that $A,B$ are distinct nonconstant binary words with the same letter
counts, $a\ne b$ and no slide. For a biased coin equality of the word
weights forces this equality of counts. Theorem~\ref{thm:main} already covers the
fair coin itself.

\glcert{cert56.py}
On $h\in[h_-,h_+]$ use $h_+$ for $p_0$ and $1-h_-$ for $p_1$ in
all monomials. Apply \eqref{gl:testvalues} and $D_0(r)\le0$ at the
radii $1.01,1.02,\ldots,1.59$ with exact fractions, bisecting down
to width $2^{-11}$ if needed. At length six all $274$ pairs in $225$
classes pass. Only six of $54$ pairs at length five and all nine at
length four leave intervals. Up to reversal, exchange and complement
($h\mapsto1-h$), the middle column encloses these intervals in units
of $1/2048$. The last column covers them without rounding.
\begin{center}\glsmalltab
\begin{tabular}{@{}lcc@{}}
\toprule
$A$ and $B$ & Remaining range of $2048h$ & Interval used for $h$ below\\
\midrule
$\glW{0011},\glW{0101}$   & $[730,1318]$ & $[.35,.65]$\\
$\glW{0011},\glW{1010}$   & $[730,1318]$ & $[.35,.65]$\\
$\glW{0101},\glW{0110}$   & $[642,1336]$ & $[.31,.66]$\\
$\glW{0101},\glW{1001}$   & $[712,1406]$ & $[.34,.69]$\\
$\glW{0110},\glW{1001}$   & $[721,1327]$ & $[.35,.65]$\\
$\glW{01001},\glW{01010}$ & $[912,1417]$ & $[.44,.70]$\\
$\glW{01010},\glW{10001}$ & $[1072,1312]$ & $[.52,.65]$\\
$\glW{01010},\glW{10010}$ & $[912,1417]$ & $[.44,.70]$\\
\bottomrule
\end{tabular}
\end{center}

\glstep{How a root certificate controls all coefficients}
For a quotient $N/M$ with a positive root $r_*$ of $M$,
write $M(r_*z)=(1-z)E_*(z)$ and $N_*(z)=N(r_*z)$.
Then
\[
 [z^n]N/M=r_*^{-n}\sum_{j=0}^n [z^j](N_*/E_*).
\]
Choose a polynomial $Q_*$ of degree at most $90$ approximating
$1/E_*$. With $\|f\|_1=\sum_j|f_j|$, set
$\tau=\|E_*Q_*-1\|_1$ and $P_*=N_*Q_*$. If $\tau<1$, expansion of
the reciprocal of $E_*Q_*$ gives
\[
 \left\|\frac{N_*}{E_*}-P_*\right\|_1
 \le\|P_*\|_1\,\frac{\tau}{1-\tau}.
\]
It suffices that every partial sum of $P_*$ exceed this bound.
Those sums are constant beyond its degree.

\glcert{tmcert.py, tmrun.py}
For a bias interval of centre $h_0$ and half-width $b$, the code
encloses a quantity by $c_0+c_1x+[-\epsilon,\epsilon]$,
$x=(h-h_0)/b\in[-1,1]$. At a point interval set $x=0$.
It uses integers scaled by $2^{150}$ and includes the quadratic
remainder and rounding errors in $\epsilon$. A numerical search suggests a root bracket.
The signs of $M$ at its ends are checked to be opposite throughout the
bias interval. Every accepted bracket lies above one. In \glscript{tmcert.py}
the additional test \verb|if rr.lo() <= ONE: return False| immediately after
\verb|rr=T(R0,r1,rho)| leaves all results unchanged. The approximate inverse is tested
by its residual as above, with the stricter requirement $\tau<1/2$.

For each of the eight rows and its final interval, the five series are
\[
 F,\qquad F_A,\qquad R/\glt,\qquad J/D,\qquad J'/D .
\]
They are constructed in \glscript{ivcert.py}. In particular the
numerator for $F_A$ after clearing $D$ is $GD-2P'DU$.
The computation reports $17\,317$ certified boxes and $636$ open boxes,
all the latter in the last two series for $\glW{0011},\glW{0101}$
within $|h-1/2|<.013$. For the other series the lower bounds are
strict. The positive $F,F_A$ and nonnegative remaining quotients give
\eqref{gl:goal} by \eqref{gl:refinement} and $1/Q=K_0/D$, once the two
open quotients are treated.

\glstep{An exact factorization for $\glW{0011},\glW{0101}$}
Put $c=h(1-h)$. The word $\glW{0101}$ has self-overlap $cz^2$.
The other self-overlap and both cross-overlaps vanish, and $S=c^2z^4$.
Set $x_*=z(1+cz^2)$. Direct multiplication gives
\[
 D=(1-hx_*)(1-(1-h)x_*),\qquad
 \frac1D=\sum_{n\ge0}e_nx_*^n,\qquad
 e_n=\sum_{i+j=n} h^i(1-h)^j .
\]
Since $e_{n+2}\ge ce_n$ and $x_*^2\succeq z^2$, the term
$e_{n+2}x_*^{n+2}$ covers $cz^2e_nx_*^n$ coefficient by coefficient.
Thus $(1-cz^2)/D\glnn$ and $(1+cz^2)/D\glnn$. This covers both
quotients on the entire interval, including the double root at $h=1/2$.
In the counting normalization the latter is the exceptional pair of
Section~\ref{sec:short} and \eqref{eq:last}, with $D=(1-z-z^3)^2$.

\subsubsection{Extending the equal-count calculation}\label{gl:equalcounts}
Suppose only letters $0,1$ occur in the two words, but their total
mass $s=p_0+p_1$ may be below one. At lengths two and three we have
$a=b$ for $\glW{01},\glW{10}$ or a pair in O1. A slide for equal counts
must be pure. The cases with a single exceptional letter are in O1,
and the remaining slides are in \glsec{pure}. Without a slide, the
preceding coin argument applies when $s=1$, and the one-point test
transfers wherever it held for the conditional coin with $h=p_0/s$.

\glcert{c0run.py}
For $s<1$ on the ranges left over by the test, use all rows of the
preceding table except the first. On the final interval of each row
the root certificate checks all four quotients \eqref{gl:signs},
using $64$ boxes per quotient, with none left open.
Reversal preserves the two self-overlaps and interchanges the cross
terms because the words have equal weight. Exchange of players swaps
$J,J'$. Thus the same signs hold throughout each symmetry class and
transfer by \glsec{extension}.

For $\glW{0011},\glW{0101}$ the four overlaps and $S$ depend only on
$c=p_0p_1\le1/4$. Choose a coin with bias $h$ such that $h(1-h)=c$.
The generating functions then coincide with those already treated in
\glsec{coin}, even if $s<1$.

\subsubsection{Two letters with different counts}\label{gl:diffcounts}
Equal word weights now give $p_x=p_y=p\le1/2$. When the words use all
the mass this is the fair coin. With unused letters, write $q=1/p$
and rescale $z$ so that the two letters have weight one, $L=1-qz$ and
$S=z^\ell$. This change multiplies coefficients by positive numbers.
The other letters have total weight $q-2$, which need not be an integer.

\glstep{One constant word}
Take $A=x^\ell$, $B$ nonconstant. As in Lemmas~\ref{lem:overlaps} and~\ref{lem:Dstar},
let $g,h$ be the longer and shorter cross-overlap sums, respectively,
and put $W=1+a+b$ with $a=z+\cdots+z^{\ell-1}$.
Then $a-z-b,a-g,b-h\glnn$ by comparing supports. Thus
\[
 R-1=(a-g)+(b-h)\glnn,\qquad
 P-z=(a-z)+(a-g)b+g(b-h)\glnn .
\]
The weighted circle formula gives $1/D\glpos$, since the constant
sequence in the weight-one letter $y$ avoids both words and supplies
the factor $1/(1-z)$. Directly as in Proposition~\ref{prop:J},
\[
 J/\glt-1=\frac{(q-2)zW/D+2zb/D+2Z}{1-Z-UV}\glnn .
\]
The cumulative sums at one of $z(1-z)-DU$ are nonnegative.
To see this, expand
\begin{align*}
 z(1-z)-DU
 &=z(a-z-b)+(zb-S)(a-g)+zg(b-h)\\
 &\hspace{12mm}{}+Sh+(1-z)gh+(q-2)zP .
\end{align*}
For $b\ne0$, choose any term $z^j$ of $b$. Then
$zb-S=z(b-z^j)+(z^{j+1}-z^\ell)$ has nonnegative cumulative sums.
Multiplication by a nonnegative series preserves this property,
and the remaining terms have it as well. If $b=0$, then $h=0$,
$P=a$ and the expansion becomes
\[
 (z^2-S)(a-z^{\ell-1})+S(g-z^{\ell-1})+(q-2)za .
\]
The end letters of $B$ must differ because $b=0$. One is therefore
$x$, giving $g\succeq z^{\ell-1}$ for every real $q\ge2$.
The cumulative sums are again nonnegative.

Put $D_*=DU/z$. It has constant term one and
$\psi=1-D_* /(1-z)\glnn$ has constant term zero. Consequently
\[
 \frac1{D_*}=\frac1{1-z}\frac1{1-\psi}\glpos,\qquad
 F=\frac1{D_*}\left(\frac Pz+z^{\ell-1}R\,\frac J{\glt}\right)\glpos ,
\]
where the second identity is \eqref{eq:DUF}. Also $R/\glt\glpos$ and
$J/Q\succeq1$ by \eqref{gl:JQ}, so \eqref{gl:refinement} gives
$M_B\glpos$. Since $a-b\glnn$,
\[
 M_A-M_B=2(W_B-W_A)=2S\,\frac RD(a-b)\frac HQ\glnn
\]
by \eqref{gl:lead}. This proves both inequalities at every length.
In particular it covers the pairs $\glW{000}$ against
$\glW{011},\glW{110}$ and $\glW{0000}$ against $\glW{0111},\glW{1110}$,
and their complements, where the four signs can fail.

\glcert{fairC0.py}
For nonconstant pairs return to probability weights for the conditional
coin. At $h=1/2$, the root certificate gives the four signs for all
different-count nonconstant pairs through length six, except for
$\glW{001},\glW{101}$ and $\glW{010}$ against $\glW{011},\glW{110}$
up to symmetry. The enumeration contains $1\,210$ pairs up to complement,
including constant-word pairs. A floating-point check through degree
$60$ only flags candidates. The positive assertions use the root
certificate with outward rounding.

For each of the three exceptional pairs one self-overlap is $z^2/4$,
the other vanishes, and one cross-overlap vanishes. Directly
$C_0=(1-z/2)^2$, $G=1+z^2/4$ and $R=1$. The last two quotients
are, in one order,
\[
 \frac{1+z/2}{1-z/2},\qquad \frac{1+z^2/4}{(1-z/2)^2}.
\]
All four are strictly positive. Section~\ref{gl:extension} now covers
all $s\le1$, including twin slides on two equally likely letters.

\subsubsection{One constant word and at least two other distinct letters}\label{gl:shortC}
Let $A=x^\ell$, $p=p_x$, and suppose that after removing the $x$'s
from $B$ there are $j\ge2$ letters left, not all the same.
Their product equals $p^j$, so
\[
 p^j\le(1-p)^j\frac{(j-1)^{j-1}}{j^j},\qquad
 \frac p{1-p}\le
 \left(\frac{(\ell-1)^{\ell-1}}{\ell^\ell}\right)^{1/\ell}.
\]
The last step uses that $((j-1)^{j-1}/j^j)^{1/j}$ increases in $j$,
as is seen by differentiating its logarithm.

For $\ell=2$ we have $p\le1/3$, $B=yz$ with two different letters,
$b=g=h=0$, $R=G=J'$ and $C_0=G(L+2S)$ in the notation of
\glsec{constant}. As $8\pi\le8/9<1$, the reciprocal of
$1-z+2\pi z^2$ is strictly positive by the root bound at $r=2$.
This proves Alice's bound, and Bob's follows from \eqref{gl:JQ}.

For $\ell=3,\ldots,6$, use \glsec{nonaltC} with the radii below.
A shift one would force $B$ to be constant, so at length three
$b(1)\le1/4$. At length four either the first shift is three or
$B$ alternates. In the latter case the period has weight $p^2\le .133$
by equality of the word probabilities. Thus $b(1)\le4/27$ in
both cases. At lengths five and six use $b(1)\le1/3$ by Lemma~\ref{lem:third}.
Set $\rho=pr$, take $\beta$ equal to the respective upper bound on
$b(1)$ times $r^{\ell-1}$ and put
\[
 Y_*=\rho^\ell(1+2\beta)+\frac{2\rho^{\ell+1}}{1-\rho},
 \qquad M=\frac1{1-Y_*}.
\]
The shorter shift $e=1$ of \glsec{constant} would require a single
exceptional letter in $B$, excluded here.

\glcert{constshort.py}
The rational check verifies the stated upper bounds on $p$, the
condition $D_0(r)\le0$ and the division bound. The last three
columns are lower bounds from \eqref{gl:Clowers}, rounded down.
\begin{center}\glsmalltab
\begin{tabular}{@{}rccccc@{}}
\toprule
$\ell$ & Upper bound on $p$ & $r$ & $(1/G)_{[n]}$ & $(R/G)_{[n]}$ & $(J'/G)_{[n]}$\\
\midrule
3 & .3464 & 1.12 & .0092 & .1486 & .0284\\
4 & .3635 & 1.05 & .3455 & .5259 & .5454\\
5 & .3777 & 1.02 & .0920 & .1923 & .1083\\
6 & .3895 & 1.01 & .1085 & .2104 & .1483\\
\bottomrule
\end{tabular}
\end{center}
All bounds are positive. Lemma~E and \eqref{gl:JQ} finish these cases.

\subsubsection{The remaining patterns on at least three letters}\label{gl:boxes}
\glcert{bb.c}
For $\ell=3,\ldots,6$, encode the concatenation $AB$ as a
restricted-growth string on at most $2\ell$ names. The first new
letter has name zero and each subsequent new letter receives the
next unused name. This enumerates the words up to simultaneous
renaming. Retain distinct words using at least three letters.
Omit constant words, pairs sharing a letter of multiplicity
$\ell-1$ in each word (O1 or O2), and pairs whose self-overlap
polynomials agree identically in the letter weights. For $\ell\ge4$
also omit pure slides, covered by \glsec{pure}. This retains the
remaining O3 and $\mathrm N_0$ cases and all remaining impure and
twin slides.

For every pattern the program first tries the one-point test using
upper bounds independent of the law. If that fails it subdivides the
box of letter probabilities. Unused letters need no variable, since
the probabilities of the letters in $A,B$ may sum to less than one.
The following rules keep the bounds valid throughout each box.
\begin{enumerate}
\item For a block of length $m$ with multiplicities $m_j$, use the
smaller of the product of the upper endpoints and
$\prod_{m_j>0}(m_j/m)^{m_j}$. For $\pi$ use the smaller of the two
word bounds.
\item Discard a box if the lower endpoints sum to more than one.
Cut each upper endpoint down to one minus the sum of the other lower
endpoints. Cancel common letter factors in $w(A)=w(B)$ and discard
the box if the two remaining product intervals are disjoint.
\item Try radii $r=1+k/400$, $1\le k\le320$.
Require $2\pi r^\ell\le r-1$ and all three bounds
\eqref{gl:testvalues}. The fixed-point unit is $2^{-44}$.
Upper products and the increasing function $2uv/(u+v)$ round upwards,
lower products and the bound on $r-1$ downwards. A zero denominator
in the overlap mean gives the value zero.
\item If no tested radius suffices, bisect the widest coordinate,
to depth at most $60$. Success on both closed halves covers the box.
\end{enumerate}
The following are the recorded counts. The last column gives the
largest accepted test value in the initial check, rounded for display.
\begin{center}\glsmalltab
\begin{tabular}{@{}rrrrrrr@{}}
\toprule
$\ell$ & Patterns & Impure & Initial check & Subdivided & Boxes & Largest\\
\midrule
3 & 46 & 6 & 22 & 24 & 583 & .6050\\
4 & 1\,568 & 64 & 1\,326 & 242 & 4\,962 & .6352\\
5 & 42\,281 & 430 & 41\,686 & 595 & 4\,794 & .9929\\
6 & 1\,415\,458 & 2\,702 & 1\,412\,631 & 2\,827 & 17\,963 & .9867\\
\bottomrule
\end{tabular}
\end{center}
All patterns passed. The impure slides counted here include twins.

\subsubsection{Length two}\label{gl:two}
Two nonconstant words have $a=b=0$, and two constant words of equal
weight have $a=b$. For one constant word see \glsec{diffcounts}
or \glsec{shortC}. This exhausts the short lengths.

\subsection{Certificates and reproduction}\label{gl:scripts}
The programs and stored outputs are in the
\href{https://github.com/artnoage/litts-game-lean/tree/1eddaa800e0b31ff08e4342a7708b71ef774408e/general-laws/scripts}{certificate directory}
of \texttt{litts-game-lean} at commit
\texttt{1eddaa800e0b31ff08e4342a7708b71ef774408e}. The analytic reductions
above specify what each finite verification must establish.
The only numerical assertions used from the programs are the verified
inequalities and coverage of the indicated intervals and pattern classes.
Searches for examples play no role.

\begin{center}\glsmalltab
\begin{tabular}{@{}l>{\raggedright\arraybackslash}p{.46\linewidth}l@{}}
\toprule
Program & Mathematical task & Arithmetic\\
\midrule
\glscript{uniform.py} & Fifteen classes for $\ell\ge9$, \glsec{slidecomputations} &
rational, grid $2^{-70}$\\
\glscript{short.py} & All pure slide patterns, $4\le\ell\le8$,
\glsec{slidecomputations} & grid $2^{-64}$\\
\glscript{implib.py} & Bounds for twins, \glsec{twin} & exact fractions\\
\glscript{cert56.py} & Coin intervals remaining after the one-point test,
\glsec{coin} & exact fractions\\
\glscript{tmcert.py} & Taylor model and residual bound, \glsec{coin} &
grid $2^{-150}$\\
\glscript{ivcert.py} & Series construction and interval routines,
\glsec{coin} & integers, grid $2^{-160}$\\
\glscript{tmrun.py} & Five quotients on eight intervals, \glsec{coin} &
via \texttt{tmcert}\\
\glscript{c0run.py} & Four signs on seven intervals, \glsec{equalcounts} &
via \texttt{tmcert}\\
\glscript{fairC0.py} & Different counts at $h=1/2$, \glsec{diffcounts} &
via \texttt{tmcert}\\
\glscript{constshort.py} & Short constant-word estimates, \glsec{shortC} &
exact fractions\\
\glscript{bb.c} & Remaining patterns on at least three letters,
\glsec{boxes} & grid $2^{-44}$\\
\bottomrule
\end{tabular}
\end{center}

\glstep{Commands}
Run from \texttt{general-laws/scripts} in a working copy of the
revision above. The two libraries are imported by the drivers.
The redirections use the recorded output names.
\begingroup\small
\begin{verbatim}
python3 uniform.py 9 40 100 > uniform.out
python3 short.py 4,5,6,7 > short4-7.out
python3 short.py 8 > short8.out
gcc -O2 bb.c -o bb && ./bb 3 > bb_3.txt
./bb 4 > bb_4.txt
./bb 5 > bb_5.txt
./bb 6 > bb_6.txt
python3 cert56.py > cert56_final.out
python3 tmrun.py > tmrun_final.out
python3 c0run.py > c0run.out
python3 fairC0.py > fairC0.txt
python3 constshort.py
python3 implib.py
\end{verbatim}
\endgroup

\glstep{Source checksums}
These are the SHA-256 digests of the eleven source files in the
18 December 2026 certificate manifest.
\begin{center}
\footnotesize\ttfamily
\renewcommand{\arraystretch}{1.2}
\begin{tabular}{@{}ll@{}}
\toprule
uniform.py     & 884454005a53e04837f066eef428e7e515e242f91c37686253c9008104d6cd1d\\
short.py       & 81b4fb653bc809bee6547e3ff2cc183e642dda6487ad7587981c2976576e063e\\
bb.c           & 0e1309fdf89f24af9fd13011ef987caf70c37573d18450880ccd1833cfee50dd\\
cert56.py      & 481d1ef9daca6e8694d7a510cf26c8dc0fb89a0f3c430575f00bb3533dd4fc5e\\
tmcert.py      & 2a6c99101c2b469e4c4d1fa5f35c04169dda73f60575d0c706d177c381c3d50d\\
ivcert.py      & e991fd34256f68c4d130a9a72977d0fd7ab6ea03d74a9932ff5103bb84dcdc3b\\
tmrun.py       & 583fb6f5d10099614fd63005822b4bc32bb3841f346bfe695730c4bfcd4d69c1\\
c0run.py       & b0444f69987c87bc91c2857b039f444a565f1705be9b95a606a15e2cc5b2be3e\\
fairC0.py      & 5d4db206be03a4368ae0d95cb2fbd8a75bf50b08dd6372f30686e323e73ec6c2\\
constshort.py  & 1a6ee82ca0d1873ebf7062d1fd660e69f09fbad4b674cfd3a78abfc2a17f2730\\
implib.py      & bcad9a9d96e28d8b6ce3fe5ce9c0b13c04ca0014c64cec883b41154f9b7f75a9\\
\bottomrule
\end{tabular}
\end{center}

\par\ifdim\dimexpr\pagegoal-\pagetotal\relax<26\baselineskip\newpage\fi
\subsection{Exhaustion of the cases}\label{gl:complete}
The following tables give a route through the proof for any input
pair. Use the first applicable row. In the short table the number of
letters refers to the union of the letters in $A,B$, regardless of
the size of the ambient alphabet.

\begin{center}\glsmalltab
\begin{tabular}{@{}>{\raggedright\arraybackslash}p{.63\linewidth}l@{}}
\toprule
$2\le\ell\le6$ & Where proved\\
\midrule
$a=b$, including two nonconstant words of length two & \glsec{reduction}\\
One constant word, two letters in total & \glsec{diffcounts}\\
One constant word, at least three letters & \glsec{shortC}\\
One exceptional letter in each word, same repeated letter &
\glsec{O1I}--\glsec{O2}\\
Two letters, equal counts, $\ell\le3$ & \glsec{equalcounts}\\
Two letters, equal counts, pure slide, $\ell\ge4$ & \glsec{pure}\\
Two letters, equal counts, no slide, $4\le\ell\le6$ &
\glsec{coin}--\glsec{equalcounts}\\
Two letters, different counts, both nonconstant & \glsec{diffcounts}\\
At least three letters, pure slide, $\ell\ge4$ & \glsec{pure}\\
At least three letters, all other patterns & \glsec{boxes}\\
\bottomrule
\end{tabular}

\medskip
\begin{tabular}{@{}>{\raggedright\arraybackslash}p{.63\linewidth}l@{}}
\toprule
$\ell\ge7$ & Where proved\\
\midrule
$a=b$ & \glsec{reduction}\\
One constant word & \glsec{constant}\\
One exceptional letter in at least one word & \glsec{odd}\\
Pure slide, at least two non-$\glT$ letters in the core & \glsec{pure}\\
Slides, none pure, including twins & \glsec{impure}\\
No slide and no letter occurring more than $\ell-2$ times &
\glsec{ordinary}\\
\bottomrule
\end{tabular}
\end{center}
Thus in every case the two margins have strictly positive coefficients,
or the players are equally likely to win and a tie has positive
probability. Either conclusion gives \eqref{gl:goal} for every
$n\ge0$, proving Theorem~\ref{thm:alllaws}.\hfill$\square$
\par
\endgroup

\section*{Acknowledgements}
The author thanks Joshua Ochotorena for sending Proposition~\ref{prop:unbounded} and its proof after the second version of this paper.

\section*{AI Disclosure}
Under the author's direction, Codex, Gemini, Claude and DeepSeek assisted with the proofs, the Lean formalization and the writing of this paper, and Codex adapted the proof of Theorem~\ref{thm:alllaws} for Appendix~\ref{gl:proof}.

\end{document}